\documentclass[a4paper]{amsart}
\pdfoutput=1
\usepackage{mathtools}
\usepackage{amssymb}
\usepackage{enumerate}
\usepackage{xcolor}
\definecolor{darkgreen}{rgb}{0,0.45,0}
\usepackage{graphicx}
\usepackage{tikz}
\usepackage{pdflscape}
\usepackage{comment}
\usepackage{soul}
\usepackage{afterpage}
\makeatletter
\newcommand{\centerfloatpage}{\setlength{\@fptop}{0pt plus 1fil}\setlength{\@fpbot}{0pt plus 1fil}}
\makeatother
\usepackage{microtype}
\usepackage[margin=1in]{geometry}
\usepackage[utf8]{inputenc}
\usepackage[pagebackref, bookmarks=true, colorlinks=true, linkcolor=blue, citecolor=blue, urlcolor=blue]{hyperref}
\usepackage{cleveref}
\usepackage{etoolbox}
\makeatletter
\patchcmd{\SOUL@doword}{\everypar{}}{\everypar{}\let\par\@@@par\let\@@par\@@@par}{}%
  {\PackageWarning{main}{soul/lineno patch failed}}
\makeatother

\usepackage{aliascnt}
\numberwithin{equation}{section}
\newtheorem{theorem}{Theorem}[section]
\crefname{theorem}{Theorem}{Theorems}\Crefname{theorem}{Theorem}{Theorems}
\crefname{section}{Section}{Sections}\crefname{subsection}{Section}{Sections}
\crefname{figure}{Figure}{Figures}\Crefname{figure}{Figure}{Figures}
\newcommand{\newsharedtheorem}[2]{%
  \newaliascnt{#1}{theorem}\newtheorem{#1}[#1]{#2}\aliascntresetthe{#1}%
  \crefname{#1}{#2}{#2s}\Crefname{#1}{#2}{#2s}}
\newsharedtheorem{proposition}{Proposition}
\newsharedtheorem{corollary}{Corollary}
\newsharedtheorem{lemma}{Lemma}
\newsharedtheorem{conjecture}{Conjecture}
\theoremstyle{definition}
\newsharedtheorem{definition}{Definition}
\newsharedtheorem{example}{Example}
\theoremstyle{remark}
\newsharedtheorem{remark}{Remark}

\newcommand{\bbC}{\mathbb{C}}
\newcommand{\bbZ}{\mathbb{Z}}
\newcommand{\mfh}{\mathfrak{h}}
\newcommand{\mfg}{\mathfrak{g}}
\newcommand{\mfn}{\mathfrak{n}}
\newcommand{\mfb}{\mathfrak{b}}
\newcommand{\mcG}{\mathcal{G}}
\newcommand{\mcH}{\mathcal{H}}
\newcommand{\mcN}{\mathcal{N}}
\newcommand{\mcB}{\mathcal{B}}
\newcommand{\mcC}{\mathcal{C}}
\newcommand{\mcS}{\mathcal{S}}
\newcommand{\mcL}{\mathcal{L}}

\newcommand{\mcV}{\mathcal{V}}
\newcommand{\mcR}{\mathcal{R}}
\newcommand{\mcF}{\mathcal{F}}
\newcommand{\mcI}{\mathcal{I}}
\newcommand{\mcP}{\mathcal{P}}
\newcommand{\oA}{\overline{\mathcal{A}}}
\newcommand{\bfi}{\mathbf{i}}
\newcommand{\bfj}{\mathbf{j}}
\newcommand{\bx}{\mathbf{x}}
\newcommand{\by}{\mathbf{y}}
\newcommand{\bb}{\mathbf{b}}
\newcommand{\bg}{\mathbf{g}}
\newcommand{\bd}{\mathbf{d}}
\newcommand{\be}{\mathbf{e}}
\newcommand{\bv}{\mathbf{v}}
\newcommand{\bone}{\mathbf{1}}
\newcommand{\tB}{\widetilde{B}}
\newcommand{\Kil}[2]{\langle #1, #2\rangle}
\newcommand{\rr}{{\rm r}}
\newcommand{\cc}{{\rm c}}
\newcommand{\ex}{{\rm ex}}
\newcommand{\fr}{{\rm fr}}
\newcommand{\iT}{{\iota T}}
\newcommand{\Lie}{\mathsf{L}}
\newcommand{\len}{\operatorname{len}}
\newcommand{\newword}[1]{\textbf{\emph{#1}}}

\newcommand{\expM}{Q}
\newcommand{\dipMat}{D}
\newcommand{\intM}{E}
\newcommand{\wtM}{P}
\newcommand{\Cas}{\mathsf t}
\newcommand{\bchi}{\bb^\chi}
\newcommand{\toric}{\Pi}
\newcommand{\stdOm}{\Omega^{\mathrm{std}}}
\newcommand{\zeroOm}{\Omega^{\mathrm{std},0}}

\begin{document}
\title{Cluster structures for simple Belavin--Drinfeld pairs}
\author{Salvatore Stella}
\address{Universit\`a degli Studi dell'Aquila, Dipartimento di Ingegneria e Scienze dell'Informazione e Matematica, Via Vetoio, 67100 L'Aquila, Italy}
\email{salvatore.stella@univaq.it}
\thanks{Salvatore Stella was partially supported by PRIN 20223FEA2E. Both authors are members of INdAM/GNSAGA}
\email{margherita.zannoni@graduate.univaq.it}
\author{Margherita Zannoni}
\date{\today}

\begin{abstract}
  We prove the aperiodic version of the conjecture of Gekhtman, Shapiro and Vainshtein for the simple Belavin--Drinfeld pairs of any simply connected simple complex algebraic group, with its uniqueness part in a refined form.
  For these pairs the change of coordinates of Gekhtman, Shapiro and Vainshtein is explicit and admits a choice of one of two sides for each arrow of the pair.
  For every choice of sides and every double reduced word for $w_0$ we give a seed of the resulting cluster structure; moves of words act on these seeds as on the seeds of Berenstein, Fomin and Zelevinsky, and changing the side of an arrow is a mutation exactly when the word is adapted to the arrow.
  Every aperiodic pair of type $F_4$ is simple, hence we positively solve the conjecture for $F_4$.
\end{abstract}
\maketitle

\section{Introduction}
\label{sec: intro}

Let $\mcG$ be a simply connected simple complex algebraic group of rank $r$.
Belavin and Drinfeld \cite{BD82} classified the quasitriangular solutions of the classical Yang--Baxter equation on $\mfg=\mathrm{Lie}(\mcG)$ in terms of combinatorial data known as Belavin--Drinfeld (BD) triples; following \cite{ES}, we encode them as \emph{BD maps} $\gamma_\bullet:\Gamma_\bullet\to\Gamma$ between subsets of simple roots.
A \emph{BD pair} $\gamma=(\gamma_{\rr},\gamma_{\cc})$ of BD maps, together with some Cartan component $s\in\mcS(\gamma)$, determines a Poisson bracket $\{\cdot,\cdot\}_{\gamma,s}$ on $\mcG$, where $\gamma_{\rr}$ and $\gamma_{\cc}$ govern the behavior under left and right multiplication, respectively.
A natural question is whether these Poisson structures admit \emph{compatible} cluster structures on $\mcG$.
Here, compatibility means that every extended cluster is log-canonical with respect to the Poisson bracket.
In particular, the standard Poisson--Lie structure, corresponding to the trivial BD data ($\gamma=(0,0)$, $s=0$), is compatible with the cluster structure of Berenstein, Fomin and Zelevinsky \cite{BFZ05}.

The relationship between the Belavin--Drinfeld classification and cluster structures was formulated by Gekhtman, Shapiro and Vainshtein in \cite{GSV11}.
They conjectured that the classification of regular cluster structures on a simple complex Lie group should parallel the Belavin--Drinfeld classification.
In our setting of pairs (that is, the setting of \cite{GSV19}), every \emph{aperiodic} pair $\gamma$ (\cref{def: aperiodic}) should admit a cluster structure $\mcC_\gamma$ on $\mcG$ with the following properties.
\begin{enumerate}[(i)]
  \item The number of frozen variables is $2r-|\Gamma_{\rr}|-|\Gamma_{\cc}|$, and the exchange matrices have full rank.
  \item $\mcC_\gamma$ is regular and its upper cluster algebra is $\bbC[\mcG]$.
  \item The global toric action on $\mcC_\gamma$ is generated by the action of $\mcH_{\gamma_{\rr}}\times\mcH_{\gamma_{\cc}}$ by left and right multiplication.
    Here $\mcH_{\gamma_\bullet}$ is the identity component of the subgroup of the maximal torus on which the characters $\alpha$ and $\gamma_\bullet(\alpha)$ agree for every $\alpha\in\Gamma_\bullet$.
  \item $\mcC_\gamma$ is compatible with $\{\cdot,\cdot\}_{\gamma,s}$ for every $s\in\mcS(\gamma)$.
  \item The Poisson brackets compatible with $\mcC_\gamma$ are exactly the brackets $q\{\cdot,\cdot\}_{\gamma,s}+\toric_\Xi$, where $q\in\bbC$, $s\in\mcS(\gamma)$, and $\toric_\Xi$ is a bivector field built from the infinitesimal action of $\mcH_{\gamma_{\rr}}\times\mcH_{\gamma_{\cc}}$.
\end{enumerate}
Property (v) extends \cite[Conjecture~3.2(v)]{GSV11}, which concerns Poisson--Lie brackets only, to all Poisson brackets.
For Poisson--Lie brackets, (v) gives the conclusion of \cite[Conjecture~3.2(v)]{GSV11} when $q\neq0$, while for $q=0$ some toric brackets are also Poisson--Lie \cite[Remark~9.3]{ES}.
For $\mcG=SL_N$, cluster structures with (i)--(iv) are constructed in \cite[Theorem~3.3]{GSV19} for aperiodic oriented pairs, and cluster structures with (i), (ii) and (iv) in \cite{GSV23} for all aperiodic pairs; the latter also have (iii) and (v) by \cite{ES}, where the conjecture is proved for $Sp_{2n}$.
For the standard pair, completeness in (ii) is proved in \cite{Oya25} for all types except $F_4$, the remaining case following from the generation of $\bbC[F_4]$ by generalized minors \cite{DD26}, and in general in \cite[Theorem~B.1]{QY25}.
In this paper, we prove the conjecture for the class of \emph{simple} pairs (\cref{def: simple}): the domains $\Gamma_{\rr}$, $\Gamma_{\cc}$ consist of pairwise orthogonal roots, they are disjoint from their images, and the alternating map of $\gamma$ has empty domain.
In particular, this positively solves the conjecture for every aperiodic pair of type $F_4$, since all such pairs are simple.

The construction is based on the cluster structures of Berenstein, Fomin and Zelevinsky associated with double Bruhat cells.
Let $\bfi$ be a double reduced word for $w_0$, that is, an arbitrary shuffle of two reduced words for $w_0$, one written with negative letters.
Let $\Sigma(\bfi)$ denote the corresponding BFZ seed (\cite[Theorem~2.10]{BFZ05}), whose cluster variables are generalized minors indexed by the chambers of $\bfi$.
For an aperiodic BD pair $\gamma$, a seed $\Sigma^\Phi_\gamma(\bfi)$ is constructed in \cite{ES} by modifying the BFZ seed: certain end chambers are thawed, the exchange matrix is modified by contributions from virtual letters and dipoles, and the cluster variables are multiplied by suitable monomials in generalized minors.
Composing the functions of this seed with the inverse of the rational map associated with $\gamma$, that is the rational map $h_\gamma$ of \cite{GSV23}, gives a seed $\Sigma_\gamma(\bfi)$ on the group $\mcG$, whenever that map is birational.

For simple pairs, the construction is explicit and admits an additional choice.
We regard the elements of the graphs of $\gamma_{\rr}$ and $\gamma_{\cc}$ as arrows of $\gamma$.
Each arrow $a:\alpha_i\longrightarrow\alpha_j$ has two distinguished sides, denoted by $\sigma$ (for the \emph{source}) and $\tau$ (for the \emph{target}).
To each side $\rho\in\{\sigma,\tau\}$ we associate a generalized minor~$\Delta_a^\rho$, its derivative~$\nabla_a^\rho$ along a suitable root vector, and a corresponding root vector $\xi_a^\rho$ (\cref{sec: arrows}).
A choice of a side for every arrow, encoded by a side function, that is, a map $\chi$ from the set of arrows of $\gamma$ to~$\{\sigma,\tau\}$, defines a birational map
\[
  h_{\gamma,\chi}(U)=\Big(\prod_{a\text{ row}}\exp\big(\tfrac{\nabla^{\chi(a)}_a}{\Delta^{\chi(a)}_a}(U)\,\xi^{\chi(a)}_a\big)\Big)\,U\,\Big(\prod_{a\text{ column}}\exp\big(\tfrac{\nabla^{\chi(a)}_a}{\Delta^{\chi(a)}_a}(U)\,\xi^{\chi(a)}_a\big)\Big),
\]
from $\mcG$ to itself.
This map is Poisson from the standard bracket $\{\cdot,\cdot\}_{(0,0),s}$ to $\{\cdot,\cdot\}_{\gamma,s}$ for every $s\in\mcS(\gamma)$ (\cref{thm: h Poisson}); for $\chi\equiv\sigma$ it is exactly $h_\gamma$.
The resulting BD word seed $\Sigma_{\gamma,\chi}(\bfi)$ of \cref{def: model seed} is obtained by thawing the chamber associated with $\Delta_a^{\chi(a)}$ for every arrow $a$, and composing the functions of the modified BFZ seed with $h_{\gamma,\chi}^{-1}$; for $\chi\equiv\sigma$ it is $\Sigma_\gamma(\bfi)$.

When arrows belonging to the same BD map are assigned different sides, their thawed chambers interact through an additional contribution to the exchange matrix.
The two sides of an arrow are related by the function
\[
  \mcF_a=\Delta_a^\sigma\Delta_a^\tau
  -\nabla_a^\sigma\nabla_a^\tau,
\]
which is the frozen variable at the end chamber of the side not chosen for $a$.
A double reduced word is said to be \emph{adapted} to an arrow if the monomial factors associated with that arrow are trivial outside its two distinguished end chambers (\cref{def: adapted}).
This condition determines precisely when changing the side of an arrow can be realized by a single cluster mutation.

Our main results can be summarized in the following theorem.

\begin{theorem}
  \label{thm: main}
  Let $\gamma$ be a simple BD pair of $\mcG$.
  \begin{enumerate}[(a)]
    \item The BD word seeds $\Sigma_{\gamma,\chi}(\bfi)$, for all double reduced words $\bfi$ and all side functions $\chi$, are seeds of a single cluster structure $\mcC_\gamma$ on $\mcG$ (\cref{thm: all seeds}), which satisfies (i)--(v) (\cref{thm: compatible,thm: complete,thm: uniqueness}).
    \item Moves of words act on the seeds $\Sigma_{\gamma,\chi}(\bfi)$ by the same mutations as on the seeds $\Sigma(\bfi)$ (\cref{thm: moves chi}).
      The mutation at the thawed chamber of an arrow $a$, followed by the swap of the labels of its two special chambers, changes the side of $a$ if and only if $\bfi$ is adapted to $a$; in that case its exchange relation is~$\Delta^\sigma_a\Delta^\tau_a=\mcF_a+\nabla^\sigma_a\nabla^\tau_a$ (\cref{thm: tail mutation}).
  \end{enumerate}
\end{theorem}

Every aperiodic BD pair of type $F_4$ is simple (\cref{prop: F4 pairs}); there are $35$ of them.

\begin{corollary}
  \label{cor: F4}
  The conjecture of Gekhtman, Shapiro and Vainshtein holds in type $F_4$: every aperiodic~BD pair of type $F_4$ has a cluster structure with the properties (i)--(v).
\end{corollary}

The proof combines several ingredients.
We compute the Poisson brackets of generalized minors using an intrinsic partial order on the chambers of a double reduced word (\cref{lem: BFZ omega}).
These computations yield the compatibility of the BD word seeds with all brackets $\{\cdot,\cdot\}_{\gamma,s}$.
We observe that two symmetries reduce the cases to one, simplifying the computations.
The transposition exchanges row and column arrows, as in \cite{ES}.
The automorphism $U\mapsto U^\iT$ of $\mcG$ which exchanges the positive and negative Chevalley generators exchanges the two sides and replaces $\gamma$ by its inverse; on words it reverses the order of the letters and replaces each level $x$ by $x^*$, keeping the signs (\cref{lem: star,prop: symmetries}).
This reduces the proof that $h_{\gamma,\chi}$ is Poisson to one side (\cref{lem: iota Poisson}).
The mutation equivalence of the seeds is established by studying the action of moves of double reduced words: for $\chi=\sigma$ (and, by the symmetries, for $\chi=\tau$) the action of moves is a theorem of \cite{ES}, while for arbitrary $\chi$ we analyze the effect of changing the side of an arrow as the monomial factors of different arrows mutate independently of each other (\cref{prop: monomial mutation}).
The exchange matrices are then determined by compatibility (\cref{cor: unique matrix}).
Finally, regularity and completeness are obtained by transporting the corresponding properties of the standard BFZ cluster structure \cite{QY25} through the maps $h_{\gamma,\chi}$, using adapted words and the factoriality of $\mathbb C[\mcG]$.
The classification of compatible Poisson brackets follows from a general result of \cite{ES}, once the required hypotheses on the seed and its exchange matrix have been verified.

The paper is organized as follows.
\Cref{sec: conventions} recalls the required preliminaries on cluster algebras, Lie algebras, and BD maps and fixes notation.
\Cref{sec: pairs} defines simple pairs and the maps $h_{\gamma,\chi}$, proving that they are Poisson.
\Cref{sec: BFZ} recalls the BFZ seeds $\Sigma(\bfi)$ in the conventions of \cite{ES} and computes the brackets of their minors.
\Cref{sec: model} defines the BD word seeds and proves that they are compatible.
\Cref{sec: structure} proves that they are mutation equivalent, after introducing the notion of adapted words.
\Cref{sec: regular complete} proves regularity and completeness of $\mcC_\gamma$.
\Cref{sec: uniqueness} proves property (v): the Poisson brackets compatible with $\mcC_\gamma$ are classified by \cite[Theorem~9.1]{ES}.
\Cref{sec: F4 application} treats type $F_4$.

\section{Conventions}
\label{sec: conventions}

We use the conventions and notation of \cite[Section~2]{ES}, which we recall.
For all integers $m\le n$ we write $[m,n]:=\{m,\dots,n\}$; for $v\in\bbZ$, $[v]_+:=\max(v,0)$; and for a statement $\mathsf P$, $[\mathsf P]$ is $1$ if $\mathsf P$ holds and $0$ otherwise.

\subsection{Cluster algebras}
\label{sec: cluster conventions}
We follow \cite{BFZ05}.
In particular, we use \emph{tall} exchange matrices: these are the negative transposes of the \emph{wide} matrices used in \cite{GSV10,GSV19,GSV23}.
The resulting exchange relations are identical in both conventions.
A \newword{seed} is a pair $(\bx,\tB)$.
The first component, $\bx=(x_k)_{k\in \mcI}$, is an extended cluster of algebraically independent generators of a field; it is indexed by a finite set $\mcI=\mcI_\ex\sqcup \mcI_\fr$, with the two subsets indexing, respectively, the exchangeable and frozen variables.
The second one is an integer matrix $\tB=(b_{k\ell})_{k\in \mcI,\ell\in \mcI_\ex}$ with skew-symmetrizable principal part $B=(b_{k\ell})_{k,\ell\in \mcI_\ex}$.
We say that a matrix $B$ is \newword{block-indecomposable} when it cannot be made block diagonal by permuting the elements of $\mcI_\ex$.
Equivalently, the graph whose vertex set is $\mcI_\ex$ and whose edges are the pairs $\{k,\ell\}$ for which $b_{k\ell}\neq0$ is connected.
Since mutation preserves block decompositions, this property is invariant under mutation.
For $k\in\mcI_\ex$, mutation in direction $k$ produces a new extended cluster $\mu_k(\bx)$ and a new exchange matrix $\mu_k(\tB)$.
Explicitly, the variable $x_k$ is replaced by $x'_k$, where
\begin{equation}
  \label{eq: exchange}
  x_k x'_k=\prod_{\ell\in \mcI}x_\ell^{[b_{\ell k}]_+}+\prod_{\ell\in \mcI}x_\ell^{[-b_{\ell k}]_+},
\end{equation}
while the entries of the mutated matrix are given by
\[
  b'_{\ell,m}=\begin{cases}
    -b_{\ell m} & \text{if } \ell=k \text{ or } m=k,\\
    b_{\ell m}+[b_{\ell k}]_+[b_{k m}]_+-[-b_{\ell k}]_+[-b_{k m}]_+ & \text{if } \ell\neq k \text{ and } m\neq k.
  \end{cases}
\]

We denote the mutated seed by $\mu_k(\bx,\tB)=(\mu_k(\bx),\mu_k(\tB))$.
If $\by$ is an extended cluster, we write $\mcL(\by)$ for the ring of Laurent polynomials in its exchangeable variables whose coefficients are polynomials in the frozen variables.
In particular, frozen variables are not inverted.
The \newword{upper cluster algebra} associated with a seed is $\oA:=\oA(\bx)$; it is defined as the intersection of $\mcL(\by)$ over all extended clusters $\by$ that are mutation equivalent to $\bx$.
Thus, $\oA$ depends only on the cluster structure determined by $(\bx,\tB)$.
By a \newword{cluster structure} on an irreducible variety $X$ we mean a mutation class of seeds in the field $\bbC(X)$.
Such a structure is called \newword{regular} when every cluster variable is a regular function on $X$; it is called \newword{complete} if moreover $\oA=\bbC[X]$.
A fundamental result is that, if $\tB$ has full rank, then the upper cluster algebra equals the \newword{upper bound}, namely $\mcL(\bx)\cap\bigcap_{k\in \mcI_\ex}\mcL(\mu_k(\bx))$ \cite[Theorem~3.11]{GSV18dd}.
The cited statement is formulated for generalized cluster structures over a ground ring where the frozen variables are not necessarily inverted.
Ordinary cluster structures correspond to the case of trivial strings; see also \cite[Theorem~3.21 and Section~3.4]{GSV10}.

A Poisson bracket $\{\cdot,\cdot\}$ on the field containing $\bx$ is said to be \newword{log-canonical} in this extended cluster if there are constants $\omega_{k\ell}\in\bbC$ such that $\{x_k,x_\ell\}=\omega_{k\ell}x_kx_\ell$; in such case we write $\Omega=(\omega_{k\ell})$.
The bracket is \newword{compatible} with a cluster structure if it is log-canonical in every extended cluster.
Assume that the bracket is log-canonical with respect to $\bx$ and that $\tB$ has full rank.
By \cite[Proposition~2.2]{GSV11}, compatibility is then equivalent to the existence of constants $\kappa_\ell\in\bbC$ satisfying
\begin{equation}
  \label{eq: compatibility}
  \sum_{m\in \mcI}b_{m\ell}\,\omega_{mk}=\delta_{k\ell}\,\kappa_\ell
  \qquad(k\in \mcI,\ \ell\in \mcI_\ex);
\end{equation}
see also \cite[Theorem~4.5]{GSV10}, where the statement is given using the wide matrix $-\tB^T$.
There is no requirement that every $\kappa_\ell$ be non-zero; for instance, they all vanish for the zero bracket.
Conversely, if \eqref{eq: compatibility} holds with $\kappa_\ell\neq0$ for every $\ell$, then both compatibility and the full-rank condition on $\tB$ follow from \cite[Proposition~2.5]{GSV18dd}.
Furthermore, these same constants $\kappa_\ell$ work in every extended cluster \cite[proof of Proposition~3.4]{BZ05}.
The skew-symmetry of $\Omega$ implies that $\tB^T\Omega\tB$ is skew-symmetric as well.
By \eqref{eq: compatibility}, its $(\ell,m)$-entry, for $\ell,m\in\mcI_\ex$, is $\kappa_\ell b_{\ell m}$.
The constants $\kappa_\ell$ are not required to be positive.

An integer matrix $\wtM=(\wtM_{kj})$, with rows indexed by $\mcI$ and columns by $[1,q]$ defines an action of the torus $(\bbC^*)^q$ on the field generated by $\bx$, given by $x_k\mapsto x_k\prod_jt_j^{\wtM_{kj}}$, where $(t_1,\dots,t_q)\in(\bbC^*)^q$.
We call this a \newword{local toric action}.
The \newword{rank} of this action means the rank of $\wtM$, or, equivalently, the dimension of the image of $(\bbC^*)^q$ in the automorphism group of the field.
The action is \newword{global toric} when every cluster variable in every seed mutation equivalent to $(\bx,\tB)$ is homogeneous under it; in other words, the action rescales all cluster variables.
By \cite[Lemma~5.3]{GSV10}, this happens exactly when $\tB^T\wtM=0$, which means the two monomials appearing in each exchange relation have equal weight.
If $\tB$ has full rank, then $\ker\tB^T$ has dimension $|\mcI_\fr|$.
Consequently, every global toric action has rank at most $|\mcI_\fr|$ \cite[Section~2.2]{GSV11}.
For a seed $(\bx,\tB)$ and an exchangeable index $k\in\mcI_\ex$, we set $\hat y_k:=\prod_\ell x_\ell^{b_{\ell k}}$.

\subsection{Lie theory}
\label{sec: Lie}

Let $\mcG$ be a simply connected simple complex algebraic group of rank $r$, and $\mfg$ its Lie algebra.
Choose a maximal torus $\mcH$ of $\mcG$, and write $\mfh$ for its Lie algebra.
Let $\Gamma=\{\alpha_i\}_{i\in[1,r]}$ denote a choice of simple roots.
Denote by $\alpha_i^\vee$ their simple coroots and by $E_i,F_i$ the Chevalley generators satisfying $[E_i,F_i]=\alpha_i^\vee$.
For $\lambda\in\mfh^*$ and $\zeta\in\mfh$, we denote their natural pairing by $\lambda(\zeta)$.
We use $\varpi_i$ for the fundamental weights and write $a_{ij}=\alpha_j(\alpha_i^\vee)$ for the entries of the Cartan matrix.

Let $\mfn_+$ and $\mfn_-$ be the nilpotent subalgebras generated by the positive and negative root vectors, respectively.
Their exponentials $\mcN_\pm=\exp\mfn_\pm$ are the corresponding maximal unipotent subgroups.
Denote by $\mfb_\pm:=\mfh\oplus\mfn_\pm$ and $\mcB_\pm:=\mcH\mcN_\pm$ the two opposite Borel subalgebras and subgroups, respectively.
For any subset $K\subseteq\Gamma$, the associated Levi subgroup $\mcG^K$ is generated by $\mcH$ together with the one-parameter subgroups $\exp(tE_i)$ and $\exp(tF_i)$ for $\alpha_i\in K$; we write $\mcN_\pm^K:=\mcN_\pm\cap\mcG^K$ and $\mcB_\pm^K:=\mcB_\pm\cap\mcG^K$.

Let $W:=N_\mcG(\mcH)/\mcH$ be the Weyl group.
It is generated by the simple reflections $s_i$ and is equipped with the length function $\len$; its longest element is denoted by $w_0$.
For an element $w\in W$, a \newword{reduced word} is a sequence $(j_1,\dots,j_m)$ such that $w=s_{j_1}\cdots s_{j_m}$ and $m=\len(w)$.
For $w\in W$, let $\overline w\in\mcG$ be the representative of \cite[Section~1.4]{FZ99} determined by $\overline{s_i}:=\exp(-E_i)\exp(F_i)\exp(-E_i)$ and by the multiplicativity rule $\overline{uv}=\overline u\,\overline v$ whenever $\len(uv)=\len(u)+\len(v)$.
For $K\subseteq\Gamma$, the Weyl group of $\mcG^K$ is the parabolic subgroup $W_K$ generated by the reflections $s_i$ with $\alpha_i\in K$.
We denote its longest element by $w_0^K$.
The involution $i\mapsto i^*$ on $[1,r]$ is defined through the identity $w_0(\alpha_i)=-\alpha_{i^*}$; so it follows that
\[
  w_0(\alpha_i^\vee)=-\alpha_{i^*}^\vee, \quad w_0\varpi_i=-\varpi_{i^*}, \quad \text{and} \quad a_{i^*j^*}=a_{ij}.
\]
If $(j_1,\dots,j_m)$ is a reduced word for $w\in W$, the roots $s_{j_1}\cdots s_{j_{p-1}}(\alpha_{j_p})$, for $p\in[1,m]$, are positive and pairwise different; they are precisely the positive roots $\beta$ such that $w^{-1}\beta<0$ \cite[Chapter~VI, Section~1.6, Corollary~2 of Proposition~17]{Bou02}, applied to $w^{-1}$.
In the special case $w=w_0$, this list contains each positive root once and only once.

We fix the non-degenerate, invariant, symmetric bilinear form $\Kil{\cdot}{\cdot}$ on $\mfg$, normalized so that every long root has squared length $2$.
We use the same notation for the forms it induces on $\mfh$ and $\mfh^*$.
For each $\lambda\in\mfh^*$, let $t_\lambda\in\mfh$ be characterized by $\Kil{t_\lambda}{\zeta}=\lambda(\zeta)$ for all $\zeta\in\mfh$.
Set $d_i:=\frac12\Kil{\alpha_i}{\alpha_i}$.
With these conventions, we have $t_{\alpha_i}=d_i\alpha_i^\vee$, $d_{i^*}=d_i$, $\Kil{\alpha_i}{\varpi_j}=d_i\delta_{ij}$, and $d_ia_{ij}=\Kil{\alpha_i}{\alpha_j}=d_ja_{ji}$.
The Casimir element $\Cas\in\mfg\otimes\mfg$ admits the decomposition
\[
  \Cas=\Cas_0+\Cas_{-+}+\Cas_{+-},\quad \text{where} \quad \Cas_0\in\mfh\otimes\mfh, \quad \Cas_{-+}\in\mfn_-\otimes\mfn_+,\quad \text{and}\quad \Cas_{+-}=\Cas_{-+}^{21},
\]
where $\Psi^{21}$ denotes $\Psi\in\mfg\otimes\mfg$ with its two tensor factors interchanged.
If $e_\beta$, for $\beta$ a root, are root vectors such that $\Kil{e_\beta}{e_{-\beta}}=1$, then the negative-positive component of the Casimir is $\Cas_{-+}=\sum_{\beta>0}e_{-\beta}\otimes e_\beta$.
We write $\xi\wedge\eta:=\xi\otimes\eta-\eta\otimes\xi$.
In addition, $\lambda\otimes1:\mfh\otimes\mfh\to\mfh$ denotes the map sending $\zeta\otimes\zeta'$ to $\lambda(\zeta)\zeta'$, while $(\lambda\otimes\lambda')(\Psi)$ denotes the full contraction of $\Psi\in\mfh\otimes\mfh$ with $\lambda$ and $\lambda'$.

Multiplication $\mcN_-\times\mcH\times\mcN_+\longrightarrow\mcG$ is an isomorphism onto an open dense subset $\mcN_-\mcH\mcN_+$, which is called the \newword{big cell}.
Every element $U$ of this subset has a unique factorization $U=U_-U_0U_+$ that is called the \newword{Gauss factorization}, with $U_\pm\in\mcN_\pm$ and $U_0\in\mcH$.
Following \cite{FZ99}, let $\Delta_{\varpi_i,\varpi_i}$ be the regular function on $\mcG$ given by $\Delta_{\varpi_i,\varpi_i}(U)=U_0^{\varpi_i}$ on the big cell.
For $u,v\in W$, the corresponding \newword{generalized minor} is the function $\Delta_{u\varpi_i,v\varpi_i}$ that sends $U$ to $\Delta_{\varpi_i,\varpi_i}(\overline{u}^{\,-1}U\overline v)$.
Its definition depends only on the two weights $u\varpi_i$ and $v\varpi_i$, rather than on the choices of $u$ and $v$ themselves.
Given a function $f$ on $\mcG$, we say it is \newword{$\mcH$-homogeneous of bidegree} $(\lambda^\rr,\lambda^\cc)$ if, for all $y_\rr,y_\cc\in\mcH$, it satisfies $f(y_\rr Uy_\cc)=y_\rr^{\lambda^\rr}y_\cc^{\lambda^\cc}f(U)$.
In particular, the generalized minor $\Delta_{u\varpi_i,v\varpi_i}$ has bidegree $(u\varpi_i,v\varpi_i)$.

Consider first the anti-involution $U\mapsto U^T$ of $\mcG$, whose differential $\xi\mapsto\xi^T$ swaps $E_i$ with $F_i$ and acts trivially on $\mfh$.
The representatives of Weyl group elements satisfy $\overline{w}^{\,T}=\overline{w}^{\,-1}$, so generalized minors transform under this anti-involution according to $\Delta_{u\varpi_i,v\varpi_i}(U^T)=\Delta_{v\varpi_i,u\varpi_i}(U)$.
We will also consider the anti-involution $U\mapsto U^\iota$ of $\mcG$, whose differential is the identity on the generators $E_i,F_i$ and equals $-1$ on $\mfh$ \cite[(2.2)]{FZ99}.
These two anti-involutions commute.
Therefore their composition $U\mapsto U^\iT:=(U^\iota)^T$ is an involutive automorphism of $\mcG$.
Its differential $\xi\mapsto\xi^\iT$ exchanges $E_i$ and $F_i$ and acts as $-1$ on $\mfh$.
By \cite[Proposition~2.7]{FZ99}, we have $\Delta_{u\varpi_i,v\varpi_i}(U^\iota)=\Delta_{vw_0\varpi_{i^*},uw_0\varpi_{i^*}}(U)$.
Since $w_0\varpi_{i^*}=-\varpi_i$, it follows that, for any extremal weights $\lambda^\rr,\lambda^\cc$ in a fundamental representation,
\begin{equation}
  \label{eq: iota minors}
  \Delta_{\lambda^\rr,\lambda^\cc}(U^T)=\Delta_{\lambda^\cc,\lambda^\rr}(U),
  \qquad
  \Delta_{\lambda^\rr,\lambda^\cc}(U^\iT)=\Delta_{-\lambda^\rr,-\lambda^\cc}(U).
\end{equation}
For a function $f$ on $\mcG$, we set $f^T(U):=f(U^T)$ and $f^\iT(U):=f(U^\iT)$.

Given $\xi\in\mfg$ and a function $f$ on $\mcG$, define the left and right derivations by
\[
  \partial^\rr_\xi f(U):=\tfrac{d}{dt}f(\exp(t\xi)U)|_{t=0},
  \qquad
  \partial^\cc_\xi f(U):=\tfrac{d}{dt}f(U\exp(t\xi))|_{t=0}.
\]
For a tensor $\Psi=\sum_u\xi_u\otimes\eta_u\in\mfg\otimes\mfg$, we set $\Psi(f,g)^\rr:=\sum_u\partial^\rr_{\xi_u}f\,\partial^\rr_{\eta_u}g$; we define $\Psi(f,g)^\cc$ in the same way, using the derivations $\partial^\cc$ instead.
The identity $\partial^\cc_\xi f(U)=\partial^\rr_{\mathrm{Ad}_U\xi}f(U)$, together with the invariance of $\Cas$, gives $\Cas(f,g)^\rr=\Cas(f,g)^\cc$.
The transpose also relates the two types of derivations in the following way: $\partial^\cc_\xi(f^T)=(\partial^\rr_{\xi^T}f)^T$ and $\partial^\rr_\xi(f^T)=(\partial^\cc_{\xi^T}f)^T$.
Both $\partial^\rr_\xi$ and $\partial^\cc_\xi$ act as derivations on $\bbC[\mcG]$, and their commutators are
\begin{equation}
  \label{eq: commutators}
  [\partial^\rr_\xi,\partial^\rr_\eta]=\partial^\rr_{[\eta,\xi]},
  \qquad
  [\partial^\cc_\xi,\partial^\cc_\eta]=\partial^\cc_{[\xi,\eta]},
  \qquad
  [\partial^\rr_\xi,\partial^\cc_\eta]=0.
\end{equation}

Every irreducible representation $V$ of $\mcG$ is equipped with a contravariant form, that is, a non-degenerate symmetric bilinear form satisfying $(Uv,w)=(v,U^Tw)$, with respect to which weight spaces of different weights are orthogonal.
In the fundamental representation $V(\varpi_i)$, choose a highest weight vector $v_{\varpi_i}$ such that $(v_{\varpi_i},v_{\varpi_i})=1$.
For $w\in W$, put $v_{w\varpi_i}:=\overline wv_{\varpi_i}$; it only depends on the weight $w\varpi_i$.
Then, we have $\Delta_{\lambda^\rr,\lambda^\cc}(U)=(v_{\lambda^\rr},Uv_{\lambda^\cc})$ \cite[Section~1.4]{FZ99} and, in particular, their derivatives are given by
\begin{equation}
  \label{eq: derivatives of minors}
  \partial^\rr_\xi\Delta_{\lambda^\rr,\lambda^\cc}(U)=(\xi^Tv_{\lambda^\rr},Uv_{\lambda^\cc}),
  \qquad
  \partial^\cc_\xi\Delta_{\lambda^\rr,\lambda^\cc}(U)=(v_{\lambda^\rr},U\xi v_{\lambda^\cc}).
\end{equation}

\begin{lemma}
  \label{lem: strings}
  Let $\lambda$ be an extremal weight of $V(\varpi_i)$, $x\in[1,r]$, and $n:=\lambda(\alpha_x^\vee)$.
  If $n\ge0$, then $E_xv_\lambda=0$, and, for $m\in\bbZ_{\ge0}$, $F_x^mv_\lambda\neq 0$ if and only if $m\le n$.
  For $n\le0$, the analogous statement holds with $E_x$ and $F_x$ exchanged and replacing $n$ by $|n|$.
  If $n=1$ then $F_xv_\lambda=v_{s_x\lambda}$, and if $n=-1$ then $E_xv_\lambda=v_{s_x\lambda}$.
\end{lemma}
\begin{proof}
  The vector $v_\lambda$ is a highest (if $n\ge0$) or lowest (if $n\le0$) weight vector for the $\mathfrak{sl}_2$-triple of $\alpha_x$, of weight $n$, since $\lambda\pm\alpha_x$ is not a weight of $V(\varpi_i)$ in the respective cases.
  The last claim is a computation in the two-dimensional representation of $SL_2$, where $\overline{s_x}$ acts by $\left(\begin{smallmatrix}0&-1\\1&0\end{smallmatrix}\right)$.
\end{proof}

The coordinate ring $\bbC[\mcG]$ is factorial \cite[Proposition~1 and Corollary]{Pop74}, \cite[Theorem~3]{KP83}, and its units are the non-zero constants.
Indeed, if $f$ is a unit and $U\in\mcG$, then the functions $t\mapsto f(U\exp(tE_i))$ and $t\mapsto f(U\exp(tF_i))$ are nowhere vanishing polynomials, hence constant, and the corresponding one-parameter subgroups generate $\mcG$.

\subsection{Belavin--Drinfeld data and Poisson brackets}
\label{sec: BD}
A \newword{BD map} is an injective map $\gamma_\bullet:\Gamma_\bullet\subseteq\Gamma\to\Gamma$ which is an isometry for $\Kil{\cdot}{\cdot}$ and nilpotent.
Here, nilpotency means that for any $\alpha\in\Gamma_\bullet$ some $\gamma_\bullet^m(\alpha)$ lies outside $\Gamma_\bullet$.
In the terminology of \cite{BD82}, this is called a BD triple $(\Gamma_\bullet,\gamma_\bullet(\Gamma_\bullet),\gamma_\bullet)$.
We denote by~$0$ the empty BD map, whose domain is $\Gamma_\bullet=\emptyset$.
The inverse~$\gamma_\bullet^{-1}:\gamma_\bullet(\Gamma_\bullet)\to\Gamma$ of a BD map is itself a~BD map.
Single BD maps always occur as one of the two components $\gamma_{\rr},\gamma_{\cc}$ of a BD pair, which we introduce below, so we use an index $\bullet\in\{\rr,\cc\}$ to distinguish the row and column components, and use the same index for the corresponding objects built from them.
An unindexed $\gamma$ always denotes a pair.
We identify the set of simple roots $\Gamma$ with $[1,r]$ and write $\gamma_\bullet(i)=j$ for $\gamma_\bullet(\alpha_i)=\alpha_j$.
For $K\subseteq\Gamma$, let $K^*:=\{i^*\mid i\in K\}$.
Whenever $\gamma_\bullet(\alpha_i)=\alpha_j$, the assignments $E_i\mapsto E_j$ and $F_i\mapsto F_j$ induce an isomorphism $\mfg_{\Gamma_\bullet}\longrightarrow\mfg_{\gamma_\bullet(\Gamma_\bullet)}$.
The notation $\mfg_K$ refers to the semisimple subalgebra generated by all $E_i,F_i$ with $\alpha_i\in K$.
By precomposing the isomorphism above with the orthogonal projection onto $\mfg_{\Gamma_\bullet}$, we obtain an endomorphism, still denoted by $\gamma_\bullet$, of $\mfg$.
This endomorphism is nilpotent on $\mfn_\pm$ and commutes with the transpose.
Set $C_{\gamma_\bullet}:=\frac12+\sum_{m\ge1}\gamma_\bullet^m$ on $\mfn_+\oplus\mfn_-$, and
\[
  \mfh_{\gamma_\bullet}:=\{\zeta\in\mfh\mid\alpha(\zeta)=\gamma_\bullet(\alpha)(\zeta)\ \forall\alpha\in\Gamma_\bullet\},
  \qquad
  \mcH_{\gamma_\bullet}:=\{y\in\mcH\mid y^\alpha=y^{\gamma_\bullet(\alpha)}\ \forall\alpha\in\Gamma_\bullet\}^{\circ},
\]
where $\circ$ indicates the identity component.
Thus, $\mcH_{\gamma_\bullet}=\exp\mfh_{\gamma_\bullet}$ is a torus, and its Lie algebra has dimension $\dim\mfh_{\gamma_\bullet}=|\Gamma|-|\Gamma_\bullet|$.

Let $\mcS(\gamma_\bullet) \subseteq\mfh\wedge\mfh$ be the set of solutions $s_\bullet$ of
\begin{equation}
  \label{eq: system s}
  2\big((\alpha-\gamma_\bullet(\alpha))\otimes1\big)s_\bullet=\big((\alpha+\gamma_\bullet(\alpha))\otimes1\big)\Cas_0
  \qquad\forall\alpha\in\Gamma_\bullet;
\end{equation}
according to \cite{BD82}, this solution set is a non-empty affine space over $\mfh_{\gamma_\bullet}\wedge\mfh_{\gamma_\bullet}$.
Since $(\lambda\otimes1)\Cas_0=t_\lambda$, we will use \eqref{eq: system s} in the equivalent form
\begin{equation}
  \label{eq: system s paired}
  \big((\alpha-\gamma_\bullet(\alpha))\otimes\lambda\big)(s_\bullet)=\tfrac12\Kil{\alpha+\gamma_\bullet(\alpha)}{\lambda}
  \qquad\forall\alpha\in\Gamma_\bullet,\ \lambda\in\mfh^*.
\end{equation}
For any $s_\bullet\in\mcS(\gamma_\bullet)$, the tensor
\begin{equation}
  \label{eq: r}
  r_{\gamma_\bullet,s_\bullet}:=\tfrac12\Cas+s_\bullet+(1\otimes C_{\gamma_\bullet})\Cas_{-+}-(C_{\gamma_\bullet}\otimes1)\Cas_{+-}
  =\tfrac12\Cas_0+s_\bullet+\Cas_{-+}+\sum_{\beta>0}\sum_{m\ge1}e_{-\beta}\wedge\gamma_\bullet^m(e_\beta)
\end{equation}
is a classical $R$-matrix \cite{BD82}.

A \newword{BD pair} $\gamma=(\gamma_{\rr},\gamma_{\cc})$ consists of two BD maps, denoted $\gamma_{\rr}:\Gamma_{\rr}\to\Gamma$ and $\gamma_{\cc}:\Gamma_{\cc}\to\Gamma$.
For a BD pair, set $\mcS(\gamma):=\mcS(\gamma_{\rr})\times\mcS(\gamma_{\cc})$ and, given $s=(s_{\rr},s_{\cc})\in\mcS(\gamma)$, define $r_\rr:=r_{\gamma_{\rr},s_\rr}$ and $r_\cc:=\big((T\otimes T)r_{\gamma_{\cc},s_\cc}\big)^{21}$, where $T$ is the transpose.
The associated bracket is
\begin{equation}
  \label{eq: bracket}
  \{f,g\}_{\gamma,s}:=r_\cc(f,g)^\cc-r_\rr(f,g)^\rr.
\end{equation}
In the notation of \cite{GSV19,GSV23}, $\gamma_{\rr}=\gamma^\rr$ and $\gamma_{\cc}=(\gamma^\cc)^{-1}$.
With this identification, \eqref{eq: bracket} is the bracket associated in \cite[Section~2.2]{GSV23} with the pair $(r_\rr,r_\cc)$.
It is a Poisson bracket by \cite[Section~2.2]{GSV23}, \cite[Section~2.2]{GSV19}.
We write $\mfh_\gamma:=\mfh_{\gamma_{\rr}}\oplus\mfh_{\gamma_{\cc}}$ and $\mcH_\gamma:=\mcH_{\gamma_{\rr}}\times\mcH_{\gamma_{\cc}}$.
The latter acts on $\mcG$ through the formula $(y_\rr,y_\cc)\cdot U=y_\rr Uy_\cc$.
The pair $(0,0)$ is called the \newword{standard} pair; in this case, $\mcS((0,0))=(\mfh\wedge\mfh)^2$; thus the bracket $\{\cdot,\cdot\}_{(0,0),s}$ is defined for every $s\in(\mfh\wedge\mfh)^2$.
The corresponding $R$-matrices take the form
\begin{equation}
  \label{eq: standard r}
  r_\rr=\tfrac12\Cas_0+s_{\rr}+\Cas_{-+},
  \qquad
  r_\cc=\tfrac12\Cas_0-s_{\cc}+\Cas_{-+}
  \qquad\text{for }\gamma=(0,0).
\end{equation}
Since the transpose $T$ commutes with $\gamma_\cc$ and leaves $s_\cc$ fixed, we have $r_\cc=r_{\gamma_\cc^{-1},-s_\cc}$.
So $r_\cc$ is an $R$-matrix belonging to the class of $\gamma_\cc^{-1}:\gamma_\cc(\Gamma_\cc)\to\Gamma_\cc$.
Let $\gamma^T:=(\gamma_{\cc},\gamma_{\rr})$ and $s^T:=(s_{\cc},s_{\rr})$.
The transpose $U\mapsto U^T$ defines a Poisson isomorphism from $(\mcG,\{\cdot,\cdot\}_{\gamma,s})$ to $(\mcG,\{\cdot,\cdot\}_{\gamma^T,s^T})$:
\begin{equation}
  \label{eq: transpose Poisson}
  \{f^T,g^T\}_{\gamma,s}=(\{f,g\}_{\gamma^T,s^T})^T .
\end{equation}
Indeed, $\Psi(f^T,g^T)^\cc=\big(((T\otimes T)\Psi)(f,g)^\rr\big)^T$ and $\Psi(f^T,g^T)^\rr=\big(((T\otimes T)\Psi)(f,g)^\cc\big)^T$, by the formulas for the derivatives of $f^T$.
If $r'_\rr$ and $r'_\cc$ are the $R$-matrices attached to the pair $(\gamma^T,s^T)$, then $(T\otimes T)r_\cc=(r'_\rr)^{21}$ and $(T\otimes T)r_\rr=(r'_\cc)^{21}$, hence $\{f^T,g^T\}_{\gamma,s}=\big(r'_\rr(g,f)^\rr-r'_\cc(g,f)^\cc\big)^T=-(\{g,f\}_{\gamma^T,s^T})^T$.

\begin{definition}[{\cite[Section~4.1]{GSV23}, \cite[Definition~2.2]{ES}}]
  \label{def: aperiodic}
  Let $\left\{i^\rr\mid i\in\Gamma_{\rr}\right\}$ and $\left\{i^\cc\mid i\in\Gamma_{\cc}\right\}$ be two disjoint copies of the domains $\Gamma_\rr$ and $\Gamma_\cc$.
  The \newword{alternating map} of a BD pair $\gamma$ is the partially defined injective map on their union sending $i^\rr$ to $(\gamma_{\rr}(i)^*)^\cc$ if $\gamma_{\rr}(i)^*\in\Gamma_{\cc}$, and $i^\cc$ to $(\gamma_{\cc}(i)^*)^\rr$ if $\gamma_{\cc}(i)^*\in\Gamma_{\rr}$.
  We call the BD pair $\gamma$ \newword{aperiodic} if this alternating map has no periodic points.
\end{definition}

\section{Simple BD pairs and the maps \texorpdfstring{$h_{\gamma,\chi}$}{h}}
\label{sec: pairs}

\subsection{Simple pairs}
\begin{definition}
  \label{def: simple}
  A BD pair $\gamma$ is \newword{simple} if it satisfies:
  \begin{enumerate}[(D1)]
    \item each of $\Gamma_{\rr},\Gamma_{\cc}$ consists of pairwise orthogonal simple roots;
    \item $\Gamma_{\rr}\cap\gamma_{\rr}(\Gamma_{\rr})=\Gamma_{\cc}\cap\gamma_{\cc}(\Gamma_{\cc})=\emptyset$;
    \item $\gamma_{\rr}(\Gamma_{\rr})^*\cap\Gamma_{\cc}=\gamma_{\cc}(\Gamma_{\cc})^*\cap\Gamma_{\rr}=\emptyset$.
  \end{enumerate}
\end{definition}

The images $\gamma_{\rr}(\Gamma_{\rr})$ and $\gamma_{\cc}(\Gamma_{\cc})$ also consist of pairwise orthogonal roots, since BD maps are isometries.
Condition (D3) says exactly that the alternating map has empty domain, so every simple pair is aperiodic.
If $\gamma$ is simple, so are $\gamma^T=(\gamma_{\cc},\gamma_{\rr})$ and $\gamma^{-1}:=(\gamma_{\rr}^{-1},\gamma_{\cc}^{-1})$.
In fact, (D1) and (D2) are symmetric in the domain and the image, and (D3) for $\gamma^{-1}$ is $\Gamma_{\rr}^*\cap\gamma_{\cc}(\Gamma_{\cc})=\Gamma_{\cc}^*\cap\gamma_{\rr}(\Gamma_{\rr})=\emptyset$, which is (D3) for $\gamma$.

\emph{From now on $\gamma$ is a simple BD pair, unless stated otherwise.}

\subsection{Arrows and sides}
\label{sec: arrows}
An \newword{arrow} of a BD map $\gamma_\bullet$ is a pair $\alpha_i\to\alpha_j$ with $\alpha_i\in\Gamma_\bullet$ and $\alpha_j=\gamma_\bullet(\alpha_i)$.
An arrow of $\gamma$ is an arrow of $\gamma_{\rr}$, called a \newword{row arrow}, or of $\gamma_{\cc}$, called a \newword{column arrow}; this \newword{designation} is part of its data.
Thus $\gamma$ has $|\Gamma_{\rr}|+|\Gamma_{\cc}|$ arrows.
We write $a:\alpha_i\to\alpha_j$, and $i(a)$, $j(a)$ for its source and target indices when several arrows are involved.
The source $\alpha_i$, with the same designation, is the row or column root corresponding to $a$ in \cite{ES}.
The arrows of $\gamma^T$ are those of $\gamma$ with the opposite designation, and the arrows of $\gamma^{-1}$ are the arrows $\bar a:\alpha_j\to\alpha_i$, for an arrow $a:\alpha_i\to\alpha_j$ of $\gamma$, with the same designation.

Every arrow $a:\alpha_i\to\alpha_j$ has two \newword{sides}, $\sigma$ (the source) and $\tau$ (the target); for a side $\rho$ we write $\overline\rho$ for the other side.
To each side $\rho$ we attach two generalized minors $\Delta^\rho_a$, $\nabla^\rho_a$, a root vector $\xi^\rho_a$, and the rational function $\theta^\rho_a:=\nabla^\rho_a/\Delta^\rho_a$:
\[
  \begin{array}{c|ccc|ccc}
    & \Delta^\sigma_a & \nabla^\sigma_a & \xi^\sigma_a & \Delta^\tau_a & \nabla^\tau_a & \xi^\tau_a\\\hline
    \text{row arrow} & \Delta_{w_0\varpi_{i^*},\varpi_{i^*}} & \Delta_{s_iw_0\varpi_{i^*},\varpi_{i^*}} & E_j & \Delta_{\varpi_j,w_0\varpi_j} & \Delta_{s_j\varpi_j,w_0\varpi_j} & F_i\\[2pt]
    \text{column arrow} & \Delta_{\varpi_{i^*},w_0\varpi_{i^*}} & \Delta_{\varpi_{i^*},s_iw_0\varpi_{i^*}} & F_j & \Delta_{w_0\varpi_j,\varpi_j} & \Delta_{w_0\varpi_j,s_j\varpi_j} & E_i
  \end{array}
\]
Recall that $w_0\varpi_{i^*}=-\varpi_i$.
The column data are the transposes of the row data: by \eqref{eq: iota minors}, $\Delta^\rho_a$ and $\nabla^\rho_a$ of a column arrow of $\gamma$ are the transposes of those of $a$ as a row arrow of $\gamma^T$, and $\xi^\rho_a$ is the transpose of the corresponding root vector.
The two sides are exchanged by the automorphism $U\mapsto U^\iT$: again by \eqref{eq: iota minors},
\begin{equation}
  \label{eq: iota arrows}
  (\Delta^\rho_a)^\iT=\Delta^{\overline\rho}_{\bar a},
  \qquad
  (\nabla^\rho_a)^\iT=\nabla^{\overline\rho}_{\bar a},
  \qquad
  (\xi^\rho_a)^\iT=\xi^{\overline\rho}_{\bar a},
\end{equation}
where $\bar a$ is the arrow of $\gamma^{-1}$ corresponding to $a$.
By \eqref{eq: derivatives of minors} and \cref{lem: strings}, for a row arrow
\begin{equation}
  \label{eq: nabla as derivatives}
  \nabla^\sigma_a=\partial^\rr_{F_i}\Delta^\sigma_a,
  \qquad
  \nabla^\tau_a=\partial^\rr_{E_j}\Delta^\tau_a,
\end{equation}
and for a column arrow $\nabla^\sigma_a=\partial^\cc_{E_i}\Delta^\sigma_a$, $\nabla^\tau_a=\partial^\cc_{F_j}\Delta^\tau_a$.
We set
\[
  \mcF_a:=\Delta^\sigma_a\Delta^\tau_a-\nabla^\sigma_a\nabla^\tau_a .
\]

\begin{definition}
  \label{def: shading}
  For an arrow $a:\alpha_i\to\alpha_j$ of $\gamma_\bullet$, a side $\rho$, and a generalized minor $\Delta_{\lambda^\rr,\lambda^\cc}$, the \newword{exponents} are
  \[
    e^\sigma_a(\lambda^\rr,\lambda^\cc):=[\lambda^\bullet(\alpha_j^\vee)]_+,
    \qquad
    e^\tau_a(\lambda^\rr,\lambda^\cc):=[-\lambda^\bullet(\alpha_i^\vee)]_+ .
  \]
\end{definition}

If $\rho=\sigma$ these are the exponents of \cite[Definition~3.5(d)]{ES}.
By \cref{lem: strings}, for a row arrow $e^\rho_a(\lambda^\rr,\lambda^\cc)$ is the largest $n$ with $\big((\xi^\rho_a)^T\big)^nv_{\lambda^\rr}\neq0$, and for a column arrow the largest $n$ with $(\xi^\rho_a)^nv_{\lambda^\cc}\neq0$.
The exponent of the side $\sigma$ involves the target $j$, and that of the side $\tau$ the source $i$.

\begin{lemma}
  \label{lem: special minors weights}
  Let $a$ be an arrow.
  \begin{enumerate}[(a)]
    \item For every arrow $b$ and for every side $\rho$, the exponents $e^\rho_b$ of the four minors $\Delta^\sigma_a,\nabla^\sigma_a,\Delta^\tau_a,\nabla^\tau_a$ vanish, except~$e^\sigma_a(\Delta^\tau_a)=1$ and $e^\tau_a(\Delta^\sigma_a)=1$.
    \item The minors $\Delta^\rho_b,\nabla^\rho_b$, for all arrows $b$ and sides $\rho$, are pairwise distinct.
  \end{enumerate}
\end{lemma}
\begin{proof}
  (a) By transposition we may assume that $a:\alpha_i\to\alpha_j$ is a row arrow.
  The row weights of the minors $\Delta^\sigma_a,\nabla^\sigma_a,\Delta^\tau_a,\nabla^\tau_a$ are $-\varpi_i$, $-\varpi_i+\alpha_i$, $\varpi_j$, $\varpi_j-\alpha_j$, the column weights are $\varpi_{i^*}$, $\varpi_{i^*}$, $-\varpi_{j^*}$, $-\varpi_{j^*}$.
  Let $b:\alpha_{i'}\to\alpha_{j'}$ be a row arrow, so that only row weights matter.
  Against $\alpha_{j'}^\vee$ the four row weights give $-\delta_{ij'}=0$ (as $j'\neq i$ by (D2)), $a_{j'i}\le0$, $\delta_{jj'}$, and $\delta_{jj'}-a_{j'j}$, which is $-1$ if $j'=j$ and $0$ otherwise (D1); so $e^\sigma_b$ vanishes except $e^\sigma_a(\Delta^\tau_a)=1$.
  Against $\alpha_{i'}^\vee$ they give $-\delta_{ii'}$, $-\delta_{ii'}+a_{i'i}$, which is $1$ if $i'=i$ and $0$ otherwise (D1), $\delta_{ji'}=0$ (D2), and $-a_{i'j}\ge0$; so $e^\tau_b$ vanishes except $e^\tau_a(\Delta^\sigma_a)=1$.
  Let $b:\alpha_{i'}\to\alpha_{j'}$ be a column arrow, so that only column weights matter.
  The only potentially positive exponents are $e^\sigma_b$ on the column weight $\varpi_{i^*}$, which requires $i^*=j'$, and $e^\tau_b$ on the column weight $-\varpi_{j^*}$, which requires $j^*=i'$.
  Both equalities contradict (D3).

  (b) Generalized minors with different bidegrees are different.
  The minors $\Delta^\rho_b$ have bidegrees $(\varpi_x,-\varpi_{x^*})$ or $(-\varpi_{x^*},\varpi_x)$, while the minors $\nabla^\rho_b$ have a row or a column weight which is neither dominant nor antidominant: an arrow requires rank at least two, where $s_x\varpi_x$ has pairing $-1$ with $\alpha_x^\vee$ and a positive pairing with $\alpha_y^\vee$ for a neighbor $y$ of $x$, and similarly for $s_xw_0\varpi_{x^*}$.
  The minors $\Delta^\sigma_b$, resp.\ $\Delta^\tau_b$, of different row arrows are different, since the sources, resp.\ the targets, are different; similarly for column arrows.
  For a row arrow $b:\alpha_i\to\alpha_j$ and a column arrow $b':\alpha_{i'}\to\alpha_{j'}$, the equality $\Delta^\tau_b=\Delta^\sigma_{b'}$ requires $j=(i')^*$, and similarly $\Delta^\sigma_b=\Delta^\tau_{b'}$ requires $i^*=j'$; both are excluded by (D3).
  The remaining pairs of minors $\Delta^\rho_b$ have different bidegrees.
  Among the minors $\nabla^\rho_b$ of row arrows, the column weight is $\varpi_{i(b)^*}$ for $\rho=\sigma$ and $-\varpi_{j(b)^*}$ for $\rho=\tau$; these distinguish the side and the arrow.
  The minors $\nabla^\rho_b$ of column arrows are distinguished by their row weights in the same way.
  Finally, for a row arrow $b$ the row weight of $\nabla^\rho_b$ is neither dominant nor antidominant, whereas for a column arrow it is $\pm$ a fundamental weight.
\end{proof}

\subsection{The maps \texorpdfstring{$h_{\gamma,\chi}$}{h}}
\begin{definition}
  \label{def: h chi}
  A \newword{side function} is a map $\chi$ from the set of arrows of $\gamma$ to $\{\sigma,\tau\}$.
  For an arrow $a$ we write $\Delta_a:=\Delta^{\chi(a)}_a$, $\nabla_a:=\nabla^{\chi(a)}_a$, $\theta_a:=\theta^{\chi(a)}_a$, $\xi_a:=\xi^{\chi(a)}_a$ and $e_a:=e^{\chi(a)}_a$.
  Let
  \[
    H_{\rr,\chi}(U):=\prod_{a\text{ row}}\exp\big(\theta_a(U)\xi_a\big),
    \qquad
    H_{\cc,\chi}(U):=\prod_{a\text{ column}}\exp\big(\theta_a(U)\xi_a\big),
  \]
  and $h_{\gamma,\chi}(U):=H_{\rr,\chi}(U)\,U\,H_{\cc,\chi}(U)$; so $h_{\gamma,\chi}$ is a rational map $\mcG\dashrightarrow\mcG$.
  We write $h_\chi:=h_{\gamma,\chi}$ when $\gamma$ is fixed.
\end{definition}

The root vectors appearing in $H_{\rr,\chi}$ are $F_i$ and $E_j$ for row arrows $\alpha_i\to\alpha_j$; they commute pairwise, because $[F_i,E_j]=0$ for $i\neq j$ (D2) and the sources, resp.\ the targets, are pairwise orthogonal (D1).
Similarly for $H_{\cc,\chi}$.
So the order of the factors is irrelevant.
We denote by $\sigma$ and $\tau$ also the constant side functions, and by $\overline\chi$ the side function of $\gamma^{-1}$ with $\overline\chi(\bar a)=\overline{\chi(a)}$.
By the table of \cref{sec: arrows} and \eqref{eq: iota arrows},
\begin{equation}
  \label{eq: h symmetries}
  h_{\gamma^T,\chi}(U^T)=h_{\gamma,\chi}(U)^T,
  \qquad
  h_{\gamma^{-1},\overline\chi}(U^\iT)=h_{\gamma,\chi}(U)^\iT .
\end{equation}

\begin{lemma}
  \label{lem: h chi}
  Let $\chi$ be a side function.
  \begin{enumerate}[(a)]
    \item If $e_a(\lambda^\rr,\lambda^\cc)=0$ for every arrow $a$, then $\Delta_{\lambda^\rr,\lambda^\cc}\circ h_\chi=\Delta_{\lambda^\rr,\lambda^\cc}$.
    \item For every arrow $a$, the minors $\nabla^\tau_a$, $\nabla^\sigma_a$, $\Delta_a$ are invariant under $h_\chi$, and so is $\theta_a$.
    \item $\mcF_a\circ h_\chi=\Delta^\tau_a\Delta^\sigma_a$ for every arrow $a$.
    \item $h_\chi$ is birational, with inverse $h_\chi^{-1}(U)=H_{\rr,\chi}(U)^{-1}UH_{\cc,\chi}(U)^{-1}$.
    \item $h_\chi(y_{\rr}Uy_{\cc})=y_{\rr}h_\chi(U)y_{\cc}$ for $(y_{\rr},y_{\cc})\in\mcH_\gamma$.
    \item For every generalized minor $\Delta_{\lambda^\rr,\lambda^\cc}$, the function $\big(\Delta_{\lambda^\rr,\lambda^\cc}\circ h_\chi^{-1}\big)\prod_a\Delta_a^{e_a(\lambda^\rr,\lambda^\cc)}$ is regular on $\mcG$.
  \end{enumerate}
\end{lemma}
\begin{proof}
  (a) By definition, $\Delta_{\lambda^\rr,\lambda^\cc}(h_\chi(U))=(H_{\rr,\chi}(U)^Tv_{\lambda^\rr},UH_{\cc,\chi}(U)v_{\lambda^\cc})$, where $H_{\rr,\chi}(U)^T$ is a product of exponentials of the $\xi_a^T$, $a$ a row arrow, and $H_{\cc,\chi}(U)$ of the $\xi_a$, $a$ a column arrow.
  If all exponents vanish, all these root vectors kill $v_{\lambda^\rr}$, resp.\ $v_{\lambda^\cc}$.

  (b) The first claim follows from (a) and \cref{lem: special minors weights}(a), since $e^{\chi(a)}_a(\Delta^{\chi(a)}_a)=0$; the second from the first.

  (c) Let $a:\alpha_i\to\alpha_j$ be a row arrow with $\chi(a)=\tau$.
  By (b), $\Delta^\tau_a$, $\nabla^\tau_a$, $\nabla^\sigma_a$ are invariant.
  In $H_{\rr,\chi}(U)^Tv_{w_0\varpi_{i^*}}$ only the factor $\exp(\theta^\tau_a(U)E_i)$ acts non-trivially, by \cref{lem: special minors weights}(a), and $E_iv_{w_0\varpi_{i^*}}=v_{s_iw_0\varpi_{i^*}}$, $E_i^2v_{w_0\varpi_{i^*}}=0$ (\cref{lem: strings}); hence $\Delta^\sigma_a\circ h_\chi=\Delta^\sigma_a+\theta^\tau_a\nabla^\sigma_a$ and $\mcF_a\circ h_\chi=\Delta^\tau_a\Delta^\sigma_a+\theta^\tau_a\Delta^\tau_a\nabla^\sigma_a-\nabla^\tau_a\nabla^\sigma_a=\Delta^\tau_a\Delta^\sigma_a$.
  If $\chi(a)=\sigma$, in the same way $\Delta^\tau_a\circ h_\chi=\Delta^\tau_a+\theta^\sigma_a\nabla^\tau_a$, using $F_jv_{\varpi_j}=v_{s_j\varpi_j}$.
  Column arrows follow by transposition.

  (d) By (b), $H_{\rr,\chi}(h_\chi(U))=H_{\rr,\chi}(U)$ and $H_{\cc,\chi}(h_\chi(U))=H_{\cc,\chi}(U)$, so $h'(U):=H_{\rr,\chi}(U)^{-1}UH_{\cc,\chi}(U)^{-1}$ is a left inverse of $h_\chi$.
  The map $h'$ has the same shape as $h_\chi$, with the coefficients $\theta_a$ replaced by $-\theta_a$, and the proofs of (a) and (b) apply to it verbatim; so its coefficients are $h'$-invariant and $h_\chi$ is a left inverse of $h'$ as well.

  (e) Let $a:\alpha_i\to\alpha_j$ be a row arrow with $\chi(a)=\tau$ and $(y_{\rr},y_{\cc})\in\mcH\times\mcH$.
  Numerator and denominator of $\theta^\tau_a$ have row weights $\varpi_j-\alpha_j$ and $\varpi_j$ and the same column weight, so we have $\theta^\tau_a(y_{\rr}Uy_{\cc})=y_{\rr}^{-\alpha_j}\theta^\tau_a(U)$, while $y_{\rr}\exp(tF_i)y_{\rr}^{-1}=\exp(y_{\rr}^{-\alpha_i}tF_i)$.
  As $y_{\rr}^{\alpha_i}=y_{\rr}^{\alpha_j}$ for $y_{\rr}\in\mcH_{\gamma_{\rr}}$,  $\exp\big(\theta_a(y_{\rr}Uy_{\cc})\xi_a\big)\,y_{\rr}=y_{\rr}\exp\big(\theta_a(U)\xi_a\big)$.
  For $\chi(a)=\sigma$ the weights differ by $\alpha_i$ and the root vector is $E_j$ and column arrows are analogous.

  (f) By (d),
  \[
    \Delta_{\lambda^\rr,\lambda^\cc}\big(h_\chi^{-1}(U)\big)=\Big(\prod_{a\text{ row}}\exp\big(-\theta_a(U)\xi_a^T\big)v_{\lambda^\rr},\ U\prod_{a\text{ column}}\exp\big(-\theta_a(U)\xi_a\big)v_{\lambda^\cc}\Big).
  \]
  Expanding the commuting exponentials, this is a polynomial in the $\theta_a=\nabla_a/\Delta_a$ with regular coefficients, of degree at most $e_a(\lambda^\rr,\lambda^\cc)$ in $\theta_a$, by the description of the exponents after \cref{def: shading}.
\end{proof}

\begin{proposition}
  \label{prop: h GSV}
  The map $h_{\gamma,\sigma}$ is the map $h_\gamma$ of \cite[(2.5)]{ES}, i.e.\ the map of \cite[Section~3.1]{GSV23}.
\end{proposition}

\begin{proof}
  By \cite[(2.5)]{ES}, $h_\gamma(U)=H_{\rr}(U)\,U\,H_{\cc}(U)$, where
  \[
    H_{\rr}(U)=\cdots\boldsymbol\gamma_{\rr}^2(\overline V_{\rr})\,\boldsymbol\gamma_{\rr}(\overline V_{\rr}),\qquad H_{\cc}(U)=\boldsymbol\gamma_{\cc}(\overline V_{\cc})\,\boldsymbol\gamma_{\cc}^2(\overline V_{\cc})\cdots;
  \]
  in particular $\boldsymbol\gamma_{\rr}$ is the homomorphism of $\mcN_+$ integrating the restriction of $\gamma_{\rr}$ to $\mfn_+$.
  For a generic $U\in \mcG$, the factors $V_{\rr}\in\mcN_-^{\Gamma_{\rr}}$ and $V_{\cc}\in\mcN_+^{\Gamma_{\cc}}$ are determined by
  \[
    U=V_{\rr}M_{\rr},\quad
    M_{\rr}\in\mcB_+\overline{w_0^{\Gamma_{\rr}}w_0}\mcB_+,\quad
    U=M_{\cc}V_{\cc},\quad
    M_{\cc}\in\mcB_-\overline{w_0^{\Gamma_{\cc}}w_0}^{\,-1}\mcB_-.
  \]
  Adopting the notation of \cite[Section~2.4]{ES}, the elements $\overline V_{\rr}\in\mcN_+^{\Gamma_{\rr}}$ and $\overline V_{\cc}\in\mcN_-^{\Gamma_{\cc}}$ are
  \[
    \overline V_{\rr}=\lfloor V_{\rr}\overline{w_0^{\Gamma_{\rr}}}\rfloor_+,\qquad \overline V_{\cc}=\lceil\overline{w_0^{\Gamma_{\cc}}}V_{\cc}\rceil_-.
  \]
  By (D2), the powers $\boldsymbol\gamma_{\rr}^2$ and $\boldsymbol\gamma_{\cc}^2$ are trivial.
  Hence $H_{\rr}(U)=\boldsymbol\gamma_{\rr}(\overline V_{\rr})$ and $H_{\cc}(U)=\boldsymbol\gamma_{\cc}(\overline V_{\cc})$.
  It therefore suffices to prove that $\boldsymbol\gamma_{\rr}(\overline V_{\rr})=H_{\rr,\sigma}(U)$, as $h_{(\gamma_{\rr},\gamma_{\cc})}(U)=h_{(\gamma_{\cc},\gamma_{\rr})}(U^T)^T$ holds by \cite[Lemma~2.1]{ES}, and the analogous symmetry for $h_{\gamma,\sigma}$ follows from \eqref{eq: h symmetries}.
  Thus, the column part follows from the row part by transposition.

  By (D1), the roots in $\Gamma_{\rr}$ are pairwise orthogonal, so $\overline{w_0^{\Gamma_{\rr}}}=\prod_{a}\overline{s_{i(a)}}$, where the product is over all row arrows $a$; notice that the representatives $\overline{s_{i(a)}}$ commute.
  Similarly, $V_{\rr}$ is a product of commuting factors in the one-parameter subgroups $\exp(\bbC F_{i(a)})$.
  We fix a row arrow $a:\alpha_i\longrightarrow\alpha_j$, and let $\exp(zF_{i})$ be its factor in $V_{\rr}$.
  We compare the corresponding factor of $\overline V_{\rr}$ with $\exp(\theta_a^\sigma(U)E_{j})$, the factor corresponding to $a$ in $H_{r,\sigma}(U)$.
  The factors of $V_\rr$, together with the corresponding representatives $\overline{s_{i(a)}}$, lie in pairwise commuting copies of $SL_2$.
  Consequently, writing $z_b$ for the parameter of the factor associated with $b$, we have
  \[
    V_{\rr}\overline{w_0^{\Gamma_{\rr}}}
    =
    \prod_{b\text{ row arrow}}
    \exp(z_b F_{i(b)})\overline{s_{i(b)}}.
  \]
  In the $SL_2$ copy corresponding to $\alpha_i$, we have
  \[
    \exp(zF_i)\overline{s_i}=\begin{pmatrix}1&0\\z&1\end{pmatrix}
    \begin{pmatrix}0&-1\\ 1&0\end{pmatrix}
    =
    \begin{pmatrix}0&-1\\ 1&-z\end{pmatrix}
    =
    \begin{pmatrix}1&z^{-1}\\0&1\end{pmatrix}
    \begin{pmatrix}-z^{-1}&0\\1&-z\end{pmatrix}.
  \]
  Since the $SL_2$ copies commute, this factorization applies independently to every row arrow.
  Thus, the positive unipotent factor of $\exp(zF_i)\overline{s_i}$ is $\exp(z^{-1}E_i)$ and the factor of $\boldsymbol{\gamma}(\overline V_\rr)$ corresponding to $a$ is~$\exp(z^{-1}E_j)$.

  Using the contravariant form on the fundamental representation, we obtain
  \[
    \Delta_a^\sigma(U)
    =
    (v_{w_0\varpi_{i^*}},V_{\rr}M_{\rr}v_{\varpi_{i^*}})\\
    =
    (V_{\rr}^T v_{w_0\varpi_{i^*}},
    M_{\rr}v_{\varpi_{i^*}}).
  \]
  Moreover, we have $V_{\rr}^T v_{w_0\varpi_{i^*}}=v_{w_0\varpi_{i^*}}+z\,v_{s_iw_0\varpi_{i^*}}$.
  This follows from \cref{lem: strings}, (D1), and the fact that~$E_i v_{w_0\varpi_{i^*}}=v_{s_iw_0\varpi_{i^*}}$ and $E_i v_{s_iw_0\varpi_{i^*}}=0$, while the $E_{i(a')}$ corresponding to the other row arrows annihilate both vectors.
  On the other hand, since $w_0^{\Gamma_{\rr}}w_0\varpi_{i^*}=w_0\varpi_{i^*}+\alpha_i$, every weight of $M_{\rr}v_{\varpi_{i^*}}$ belongs to $w_0\varpi_{i^*}+\alpha_i+\sum_x\bbZ_{\geq0}\alpha_x$.
  In particular, $(v_{w_0\varpi_{i^*}}, M_{\rr}v_{\varpi_{i^*}})=0$, since distinct weight spaces are orthogonal.
  Therefore~$\Delta_a^\sigma(U)=z\,(v_{s_iw_0\varpi_{i^*}}, M_{\rr}v_{\varpi_{i^*}})$.
  We also have
  \[
    \nabla_a^\sigma(U)
    =
    (v_{s_iw_0\varpi_{i^*}},
    V_{\rr}M_{\rr}v_{\varpi_{i^*}})=
    (V_{\rr}^T v_{s_iw_0\varpi_{i^*}},
    M_{\rr}v_{\varpi_{i^*}})
    =
    (v_{s_iw_0\varpi_{i^*}},
    M_{\rr}v_{\varpi_{i^*}}),
  \]
  where the last equality holds because $E_i$ and the $E_{i(a')}$ corresponding to the other row arrows all annihilate the vectors~$v_{s_iw_0\varpi_{i^*}}$, by \cref{lem: strings} and (D1).
  Combining the two computations gives $\Delta_a^\sigma(U)=z\,\nabla_a^\sigma(U)$, hence $z^{-1}=\frac{\nabla_a^\sigma(U)}{\Delta_a^\sigma(U)} =\theta_a^\sigma(U)$ which completes the proof.
\end{proof}

\subsection{The maps \texorpdfstring{$h_{\gamma,\chi}$}{h} are Poisson}
\label{sec: h Poisson}
We show that $h_\chi$ is the time-one map of a vector field, and compute the Lie derivative of the standard bracket along it.

A derivation $\mcV$ of a commutative $\bbC$-algebra $R$ is \newword{locally nilpotent} if every $f\in R$ is killed by some power of $\mcV$; then $e^\mcV:=\sum_{m\ge0}\mcV^m/m!$ is an automorphism of $R$ with inverse $e^{-\mcV}$.
For a derivation $\mcV$ and a skew-symmetric biderivation $\{\cdot,\cdot\}$ of $R$ let $\Lie_\mcV\{\cdot,\cdot\}$ be the biderivation
\[
  (\Lie_\mcV\{\cdot,\cdot\})(f,g):=\mcV\{f,g\}-\{\mcV f,g\}-\{f,\mcV g\}.
\]
It is linear in $\mcV$, and for $f_0\in R$
\begin{equation}
  \label{eq: Lie cV}
  (\Lie_{f_0\mcV}\{\cdot,\cdot\})(f,g)=f_0\,(\Lie_\mcV\{\cdot,\cdot\})(f,g)-\mcV f\cdot\{f_0,g\}+\mcV g\cdot\{f_0,f\}.
\end{equation}

Fix a side function $\chi$.
For an arrow $a$ and a side $\rho$ let $\partial^\rho_a:=\partial^\rr_{\xi^\rho_a}$ if $a$ is a row arrow and $\partial^\rho_a:=\partial^\cc_{\xi^\rho_a}$ if it is a column arrow; let $\partial_a:=\partial^{\chi(a)}_a$, and set
\[
  \mcV_a:=\theta_a\,\partial_a,
  \qquad
  \mcV_\chi:=\sum_a\mcV_a,
  \qquad
  \mcR_\chi:=\bbC[\mcG][\Delta_a^{-1}\mid a\text{ an arrow}]\subseteq\bbC(\mcG).
\]

\begin{lemma}
  \label{lem: vector field}
  \begin{enumerate}[(a)]
    \item For an arrow $a$, a side $\rho$ and a generalized minor~$\Delta_{\lambda^\rr,\lambda^\cc}$, we have $\partial^\rho_a\Delta_{\lambda^\rr,\lambda^\cc}=0$ if and only if~$e^\rho_a(\lambda^\rr,\lambda^\cc)=0$.
      In particular, $\partial^\rho_a$ kills $\Delta_b$ and $\theta_b$ for all arrows $a,b$ and sides $\rho$, except when~$b=a$ and $\rho\neq\chi(a)$; so $\partial_a$ kills every $\Delta_b$ and $\theta_b$.
    \item The derivations $\mcV_a$ of $\mcR_\chi$ commute pairwise, $\mcV_\chi$ is locally nilpotent, and $e^{\mcV_\chi}f=f\circ h_\chi$ for all $f\in \mcR_\chi$.
  \end{enumerate}
\end{lemma}
\begin{proof}
  (a) By \eqref{eq: derivatives of minors}, $\partial^\rr_{\xi}\Delta_{\lambda^\rr,\lambda^\cc}(U)=(\xi^Tv_{\lambda^\rr},Uv_{\lambda^\cc})$, which vanishes identically if and only if $\xi^Tv_{\lambda^\rr}=0$; in particular, for $\xi=\xi^\rho_a$ this happens if and only if $e^\rho_a(\lambda^\rr,\lambda^\cc)=0$.
  For a column arrow, the argument is the same but considering $\partial^\cc_{\xi}$.
  The second claim follows from \cref{lem: special minors weights}(a).

  (b) The derivations $\partial_a$ commute by (D1), (D2) and \eqref{eq: commutators}.
  They are locally nilpotent on $\bbC[\mcG]$, since root vectors act nilpotently in finite-dimensional representations; they remain locally nilpotent on $\mcR_\chi$, because they kill every denominator $\Delta_b$ by (a).
  In fact, $\partial_a(\Delta_b^{-1})=-\Delta_b^{-2}\partial_a(\Delta_b)=0$.
  They also kill all the coefficients $\theta_b$.
  Thus,
  \[
    \theta_a\partial_a(\theta_b\partial_b f)=\theta_a((\partial_a\theta_b)\partial_bf+\theta_b(\partial_a\partial_b)f)=\theta_a\theta_b(\partial_a\partial_b)f=\theta_b\theta_a(\partial_b\partial_a)f=\theta_b\partial_b(\theta_a\partial_af)
  \]
  the first and the last equalities following from the Leibniz rule and (a); hence, the $\mcV_a=\theta_a\partial_a$ commute and so $\mcV_a^n=\theta_a^n\partial_a^n$.
  This implies that $\mcV_\chi$ is locally nilpotent and $e^{\mcV_\chi}=\prod_ae^{\theta_a\partial_a}$.
  If $a$ is a row arrow, then $\partial_a=\partial_a^\rr$ and
  \[
    e^{\theta_a\partial_a}f(U)=\sum_{m\geq0}\frac{\theta_a^m}{m!}\partial_a^mf(U)=\sum_{m\geq0}\frac{\theta_a^m}{m!}\frac{d^m}{dt^m}f(\exp(t\xi_a)U)|_{t=0}=f(\exp(\theta_a(U)\xi_a)U).
  \]
  Similarly, if $a$ is a column arrow, $\partial_a=\partial_a^\cc$ and $e^{\theta_a\partial_a}f(U)= f(U \exp(\theta_a(U)\xi_a))$.
  Thus, as the other factors fix $\theta_a$, their product is $h_\chi^*$, that is $\prod_{a}e^{\theta_a\partial_a}f(U)=f(h_\chi(U))$.

\end{proof}

For an arrow $a:\alpha_i\to\alpha_j$ we have $d_i=d_j$, because $\gamma_\bullet$ is an isometry.

\begin{lemma}
  \label{lem: bracket difference}
  Let $s\in\mcS(\gamma)$, then $\{\cdot,\cdot\}_{\gamma,s}=\{\cdot,\cdot\}_{(0,0),s}+\Pi$, where $\Pi=\sum_a\Pi_a$ and, for an arrow $a$,
  \[
    \Pi_a:=-d_i\,(F_i\wedge E_j)(\cdot,\cdot)^\rr\ \ \text{if $a$ is a row arrow},
    \qquad
    \Pi_a:=d_i\,(F_j\wedge E_i)(\cdot,\cdot)^\cc\ \ \text{if $a$ is a column arrow}.
  \]
\end{lemma}
\begin{proof}
  By invariance of the form, $\Kil{[E_i,F_i]}{\zeta}=\Kil{E_i}{[F_i,\zeta]}=\alpha_i(\zeta)\Kil{E_i}{F_i}$, and $[E_i,F_i]=\alpha_i^\vee=t_{\alpha_i}/d_i$; so, $\Kil{E_i}{F_i}=1/d_i$.
  We may take $e_{\alpha_i}=E_i$, $e_{-\alpha_i}=d_iF_i$, so that $\Kil{e_{\alpha_i}}{e_{-\alpha_i}}=1$.
  By (D1) the only positive roots in the span of $\Gamma_{\rr}$ are the elements of $\Gamma_{\rr}$, so $\gamma_{\rr}$ vanishes on all the other root spaces, and by (D2) $\gamma_{\rr}^2=0$ on $\mfn_+$.
  So by \eqref{eq: r}, $r_{\gamma_{\rr},s_{\rr}}-r_{0,s_{\rr}}=\sum_{a\text{ row}}d_{i(a)}F_{i(a)}\wedge E_{j(a)}$.
  For the columns, $r_\cc$ is obtained by applying $((T\otimes T)\,\cdot\,)^{21}$, which maps $F_i\wedge E_j$ to $F_j\wedge E_i$.
  Conclude by \eqref{eq: bracket}.
\end{proof}

Both symmetries of \cref{sec: Lie} act on these data.
For the transpose this is \eqref{eq: transpose Poisson}; for $U\mapsto U^\iT$ the brackets change sign and $(\gamma,s)$ is replaced by $(\gamma^{-1},-s)$.
Note that $-s\in\mcS(\gamma^{-1})$: the system \eqref{eq: system s} for~$\gamma_\bullet^{-1}$ and $-s_\bullet$ is the same as for $\gamma_\bullet$ and $s_\bullet$.
Recall also the side function $\overline\chi$ of $\gamma^{-1}$.

\begin{lemma}
  \label{lem: iota Poisson}
  Let $s\in\mcS(\gamma)$, let $a$ be an arrow of $\gamma$ and $\bar a$ the corresponding arrow of $\gamma^{-1}$.
  For $f,f'\in\bbC(\mcG)$,
  \[
    \{f^\iT,f'^\iT\}_{\gamma,s}=-\big(\{f,f'\}_{\gamma^{-1},-s}\big)^\iT,
    \qquad
    \Pi_a(f^\iT,f'^\iT)=-\big(\Pi_{\bar a}(f,f')\big)^\iT,
    \qquad
    \mcV_a(f^\iT)=(\mcV_{\bar a}f)^\iT,
  \]
  where $\Pi_{\bar a}$ and $\mcV_{\bar a}$ are defined for $\gamma^{-1}$ and $\overline\chi$.
  The same holds for $\{\cdot,\cdot\}_{(0,0),s}$ and $\{\cdot,\cdot\}_{(0,0),-s}$.
\end{lemma}
\begin{proof}
  Since $U\mapsto U^\iT$ is an automorphism with differential $\xi\mapsto\xi^\iT$, then
  \[
    \partial^\rr_\xi(f^\iT)=(\partial^\rr_{\xi^\iT}f)^\iT \quad \text{and} \quad \partial^\cc_\xi(f^\iT)=(\partial^\cc_{\xi^\iT}f)^\iT;
  \]
  so $\Psi(f^\iT,f'^\iT)^\bullet=\big(((\iota T\otimes\iota T)\Psi)(f,f')^\bullet\big)^\iT$ for $\Psi\in\mfg\otimes\mfg$, where $\iota T\otimes\iota T$ denotes $\xi\otimes\eta\mapsto\xi^\iT\otimes\eta^\iT$.
  The automorphism $\xi\mapsto\xi^\iT$ of $\mfg$ preserves $\Kil{\cdot}{\cdot}$, maps the root space of $\beta$ to that of $-\beta$, and is $-1$ on the Cartan subalgebra $\mfh$.
  So $\iota T\otimes\iota T$ fixes $\Cas$, $\Cas_0$ and every $s_\bullet\in\mfh\wedge\mfh$, and exchanges $\Cas_{-+}$ and $\Cas_{+-}$.
  By \eqref{eq: standard r}, it maps the tensors $r_\rr=\frac12\Cas_0+s_{\rr}+\Cas_{-+}$ and $r_\cc=\frac12\Cas_0-s_{\cc}+\Cas_{-+}$ of the standard pair at $s$ to the tensors $\Cas-r'_\rr$ and $\Cas-r'_\cc$, where $r'_\rr=\frac12\Cas_0-s_{\rr}+\Cas_{-+}$ and $r'_\cc=\frac12\Cas_0+s_{\cc}+\Cas_{-+}$ are those at $-s$.
  Since~$\Cas(f,f')^\cc=\Cas(f,f')^\rr$, the claim for the standard brackets follows from \eqref{eq: bracket}.
  For a row arrow $a:\alpha_i\to\alpha_j$, $\iota T\otimes\iota T$ maps~$F_i\wedge E_j$ to $E_i\wedge F_j=-F_j\wedge E_i$, which gives the claim on $\Pi_a$, as $\bar a:\alpha_j\to\alpha_i$; column arrows are analogous.
  The claim on the brackets $\{\cdot,\cdot\}_{\gamma,s}$ follows by \cref{lem: bracket difference} for $\gamma$ and $\gamma^{-1}$.
  Finally, by \eqref{eq: iota arrows}, $(\xi_a)^\iT=\xi_{\bar a}$ and~$\theta_a=(\theta_{\bar a})^\iT$, which gives the claim on $\mcV_a$.
\end{proof}

\begin{proposition}
  \label{prop: Lie derivative}
  Let $\chi$ be a side function and $s\in\mcS(\gamma)$.
  Then $\Lie_{\mcV_a}\{\cdot,\cdot\}_{(0,0),s}=-\Pi_a$ for every arrow $a$.
\end{proposition}
\begin{proof}
  By \cref{lem: iota Poisson}, applied to $f^\iT$ and $f'^\iT$, the claim for $a$ is equivalent to the claim for $\bar a$, with~$\gamma$,~$\chi$,~$s$ replaced by $\gamma^{-1}$, $\overline\chi$, $-s$; the side of $\bar a$ is $\overline{\chi(a)}$.
  A column arrow $a$ of $\gamma$ is a row arrow of $\gamma^T$, with the same $i$ and~$j$, and $s^T\in\mcS(\gamma^T)$.
  By the table of \cref{sec: arrows} and $\partial^\cc_\xi(f^T)=(\partial^\rr_{\xi^T}f)^T$, the field $\mcV_a$ of $\gamma$ is conjugate under $f\mapsto f^T$ to the field $\mcV_a$ of $\gamma^T$, and by \eqref{eq: transpose Poisson} and the formulas for $\partial(f^T)$ the same holds for~$\{\cdot,\cdot\}_{(0,0),s}$ and for $\Pi_a$.
  So we may assume that $a:\alpha_i\to\alpha_j$ is a row arrow with $\chi(a)=\tau$, that is~$\xi_a=F_i$, $\Delta_a=\Delta_{\varpi_j,w_0\varpi_j}$ and $\nabla_a=\Delta_{s_j\varpi_j,w_0\varpi_j}$.
  Write $\{\cdot,\cdot\}_0:=\{\cdot,\cdot\}_{(0,0),s}$ and $\zeta_x:=(\alpha_x\otimes1)s_{\rr}\in\mfh$ for $x\in[1,r]$.

  For $\Psi\in\mfg\otimes\mfg$, relation \eqref{eq: commutators} gives $\Lie_{\partial^\rr_\xi}(\Psi(\cdot,\cdot)^\rr)=-(\mathrm{ad}_\xi \Psi)(\cdot,\cdot)^\rr$, where $\mathrm{ad}_\xi$ acts by $\mathrm{ad}_\xi\otimes1+1\otimes\mathrm{ad}_\xi$ on $\mfg\otimes\mfg$, and $\Lie_{\partial^\rr_\xi}(\Psi(\cdot,\cdot)^\cc)=0$.
  Hence, by \eqref{eq: standard r}, $\Lie_{\partial^\rr_\xi}\{\cdot,\cdot\}_0=(\mathrm{ad}_\xi r_\rr)(\cdot,\cdot)^\rr$ with $r_\rr=\frac12\Cas_0+s_{\rr}+\Cas_{-+}$.
  We have~$\mathrm{ad}_{F_i}s_{\rr}=F_i\wedge \zeta_i$ and $\mathrm{ad}_{F_i}\Cas_0=F_i\otimes t_{\alpha_i}+t_{\alpha_i}\otimes F_i$.
  The element $\mathrm{ad}_{F_i}\Cas_{-+}$ lies in $(\mfn_-\otimes\mfn_+)\oplus(\mfn_-\otimes\mfh)$, with component $e_{-\alpha_i}\otimes[F_i,E_i]=-F_i\otimes t_{\alpha_i}$ in $\mfn_-\otimes\mfh$, while $\mathrm{ad}_{F_i}\Cas_{+-}\in(\mfn_+\otimes\mfn_-)\oplus(\mfh\otimes\mfn_-)$; since~$\mathrm{ad}_{F_i}\Cas=0$, the component of $\mathrm{ad}_{F_i}\Cas_{-+}$ in $\mfn_-\otimes\mfn_+$ vanishes, i.e.\ $\mathrm{ad}_{F_i}\Cas_{-+}=-F_i\otimes t_{\alpha_i}$.
  Altogether
  \begin{equation}
    \label{eq: ad r}
    \mathrm{ad}_{F_i}r_\rr=F_i\wedge\big(\zeta_i-\tfrac12t_{\alpha_i}\big).
  \end{equation}

  By \eqref{eq: derivatives of minors}, $\partial^\rr_\xi\Delta_a=0$ and $\partial^\cc_\xi\Delta_a=0$ for $\xi\in\mfn_-$, since $v_{\varpi_j}$ is a highest and $v_{w_0\varpi_j}$ a lowest weight vector, and $\partial^\rr_\zeta\Delta_a=\varpi_j(\zeta)\Delta_a$, $\partial^\cc_\zeta\Delta_a=(w_0\varpi_j)(\zeta)\Delta_a$ for $\zeta\in\mfh$.
  As the tensors \eqref{eq: standard r} have first factors in $\mfb_-$, for every $f$
  \[
    \{\Delta_a,f\}_0=\Delta_a\,\partial^\cc_{\eta_\cc}f-\Delta_a\,\partial^\rr_{\eta_\rr}f,
    \qquad
    \eta_\cc:=\tfrac12t_{w_0\varpi_j}-(w_0\varpi_j\otimes1)s_{\cc},
    \quad
    \eta_\rr:=\tfrac12t_{\varpi_j}+(\varpi_j\otimes1)s_{\rr}.
  \]
  The minor $\nabla_a$ has the same column vector $v_{w_0\varpi_j}$, and row weight $\varpi_j-\alpha_j$; moreover, for all positive roots $\beta$, we have that $\partial^\rr_{e_{-\beta}}\nabla_a=(e_{-\beta}^Tv_{s_j\varpi_j},Uv_{w_0\varpi_j})$ vanishes unless $\varpi_j-\alpha_j+\beta\le\varpi_j$, that is $\beta=\alpha_j$, and~$\partial^\rr_{e_{-\alpha_j}}\nabla_a=d_j(E_jF_jv_{\varpi_j},Uv_{w_0\varpi_j})=d_j\Delta_a$.
  Hence
  \[
    \{\nabla_a,f\}_0=\nabla_a\,\partial^\cc_{\eta_\cc}f-\nabla_a\,\partial^\rr_{\eta_\rr-\frac12t_{\alpha_j}-\zeta_j}f-d_j\Delta_a\,\partial^\rr_{E_j}f,
    \qquad
    \{\theta_a,f\}_0=\theta_a\,\partial^\rr_{\frac12t_{\alpha_j}+\zeta_j}f-d_j\,\partial^\rr_{E_j}f.
  \]

  By \eqref{eq: Lie cV}, \eqref{eq: ad r} and the formula for $\{\theta_a,f\}_0$,
  \[
    \Lie_{\mcV_a}\{\cdot,\cdot\}_0=\theta_a\,\big(F_i\wedge(\zeta_i-\zeta_j-\tfrac12t_{\alpha_i}-\tfrac12t_{\alpha_j})\big)(\cdot,\cdot)^\rr+d_j\,(F_i\wedge E_j)(\cdot,\cdot)^\rr.
  \]
  The  element $((\alpha_i-\alpha_j)\otimes1)s_{\rr}-\frac12(t_{\alpha_i}+t_{\alpha_j})$ vanishes by \eqref{eq: system s} for the arrow $a$; so~
  \[
    \Lie_{\mcV_a}\{\cdot,\cdot\}_0=d_j(F_i\wedge E_j)(\cdot,\cdot)^\rr=-\Pi_a,
  \]
  as $d_j=d_i$.
\end{proof}

\begin{theorem}
  \label{thm: h Poisson}
  Let $\chi$ be a side function and $s\in\mcS(\gamma)$.
  Then $h_\chi$ is a Poisson map from $(\mcG,\{\cdot,\cdot\}_{(0,0),s})$ to $(\mcG,\{\cdot,\cdot\}_{\gamma,s})$, i.e.\ $\{f\circ h_\chi,g\circ h_\chi\}_{(0,0),s}=\{f,g\}_{\gamma,s}\circ h_\chi$ for all $f,g\in\bbC(\mcG)$.
\end{theorem}
\begin{proof}
  Extend the brackets to biderivations of $\mcR_\chi$, and let $\{\cdot,\cdot\}_0:=\{\cdot,\cdot\}_{(0,0),s}$ and $\Pi=\sum_a\Pi_a$ be as in \cref{lem: bracket difference}.
  By \cref{prop: Lie derivative}, $\Lie_{\mcV_\chi}\{\cdot,\cdot\}_0=-\Pi$.
  We claim that $\Lie_{\mcV_b}\Pi_a=0$ for all arrows~$a,b$; by transposition we may assume that $a:\alpha_i\to\alpha_j$ is a row arrow.
  By \eqref{eq: Lie cV},
  \[
    (\Lie_{\mcV_b}\Pi_a)(f,f')=\theta_b(\Lie_{\partial_b}\Pi_a)(f,f')-\partial_bf\cdot\Pi_a(\theta_b,f')+\partial_bf'\cdot\Pi_a(\theta_b,f).
  \]
  The first term vanishes: if $b$ is a column arrow by \eqref{eq: commutators}, and if $b$ is a row arrow because $\xi_b$ commutes with~$F_i$ and $E_j$ by (D1) and (D2).
  If $b\neq a$, $\Pi_a(\theta_b,\cdot)=0$ by \cref{lem: vector field}(a), since $F_i=\xi^\tau_a$ and $E_j=\xi^\sigma_a$; thus the last two terms vanish as well.
  If $b=a$, then $\partial_a\theta_a=0$, so $\Pi_a(\theta_a,\cdot)$ is a multiple of $\partial_a$ by an element of $\mcR_\chi$, and the last two terms cancel.
  So $\Lie_{\mcV_\chi}\Pi=0$.
  Put $\mcV:=\mcV_\chi$ and, for $f,f'\in\mcR_\chi$, consider
  \[
    q_0(t):=e^{-t\mcV}\{e^{t\mcV}f,e^{t\mcV}f'\}_0,\qquad
    q_1(t):=e^{-t\mcV}\Pi(e^{t\mcV}f,e^{t\mcV}f').
  \]
  These are polynomials in $t$ by local nilpotence; in fact, $\mcV^mf=0$ for some $m$ and so $e^{t\mcV}$ is a finite sum of monomials in $t$.
  Using $\Lie_\mcV\{\cdot,\cdot\}_0=-\Pi$ and $\Lie_\mcV\Pi=0$ and differentiating the two polynomials, we obtain
  \[
    q_0'(t)=q_1(t)\qquad \text{and}\qquad q'_1(t)=0.
  \]
  In particular, $q_1(t)=q_1(0)$ for all $t$.
  Thus
  \[
    q_0(1)=q_0(0)+\int_0^1 q_1(0)\,dt=
    \{f,f'\}_0+\Pi(f,f')=\{f,f'\}_{\gamma,s},
  \]
  but, by definition of $q_0(t)$, we get $\{f,f'\}_{\gamma,s}=e^{-\mcV}\{e^\mcV f,e^\mcV f'\}_0$.
  By \cref{lem: vector field}(b), for $f,f'\in\bbC[\mcG]$ this is
  \[
    \{f\circ h_\chi,f'\circ h_\chi\}_{(0,0),s}=\{e^{\mcV}f,e^{\mcV}f'\}_0=e^{\mcV}\{f,f'\}_{\gamma,s}=\{f,f'\}_{\gamma,s}\circ h_\chi .
  \]
  Since $h_\chi$ is dominant, pullback embeds $\bbC(\mcG)$ into itself, and the identity extends to rational functions by the quotient rule.
\end{proof}

\section{The seeds of Berenstein, Fomin and Zelevinsky}
\label{sec: BFZ}
In this section $\gamma$ plays no role.
We recall the seeds of \cite{BFZ05} as described in \cite[Sections~3.1 and~3.2]{ES}, and compute the brackets of their minors.

\subsection{Words, slots and chambers}
\label{sec: words}
A \newword{word} is a family $\bfi=(i_j)_{j\in J}$ of \newword{letters} $i_j\in\pm[1,r]$, indexed by a finite non-empty interval $J$ of integers, the \newword{positions}.
The \newword{level} of $i_j$ is $|i_j|$, and $\varepsilon(i_j)$ is its sign.
The \newword{slots} of $\bfi$ are the integers $z$ such that $z$ or $z+1$ is a position.
The letter $i_j$ lies between the slots $j-1$ and $j$, and the first and the last slot are the \newword{end slots}.
For each $x\in[1,r]$, the letters at level $x$ cut the slots into intervals, the \newword{chambers} of $\bfi$ at level $x$.
We write $c_x(z)$ for the one at level $x$ containing the slot $z$, and $C(\bfi)$ for the set of all chambers.
A chamber is \newword{$\bfi$-exchangeable} if it contains no end slot, and an \newword{end chamber} otherwise; the \newword{initial} end chamber at level $x$ contains the first slot and the \newword{final} one the last slot.
If $x=|i_j|$, the letter $i_j$ separates $c_x(j-1)$ from $c_x(j)$.
For a chamber $k$ we write $k^-$ and~$k^+$ for the previous and the next chamber at the same level, when they exist, and for chambers $k,\ell$ we write~$k<\ell$ if every slot of $k$ is smaller than every slot of $\ell$; two chambers are comparable unless they have a common slot.

For distinct $x,y\in[1,r]$, let $M_{xy}$ be the set of positions of the letters at levels $x$ and $y$, and for $j\in M_{xy}$ put $\varphi_{xy}(j):=\varepsilon(i_j)$ if $|i_j|=y$ and $\varphi_{xy}(j):=-\varepsilon(i_j)$ if $|i_j|=x$.
Let $\tB(\bfi)=(b_{k\ell})$ be the matrix with rows labeled by $C(\bfi)$ and columns by the $\bfi$-exchangeable chambers, where
\begin{equation}
  \label{eq: B entries}
  b_{k\ell}=
  \begin{cases}
    \varepsilon(i_j) & \text{if } (k,\ell)=\big(c_x(j-1),c_x(j)\big) \text{ with } x=|i_j|,\\
    -\varepsilon(i_j) & \text{if } (k,\ell)=\big(c_x(j),c_x(j-1)\big) \text{ with } x=|i_j|,\\
    -\frac12a_{xy}\big(\varphi_{xy}(p')-\varphi_{xy}(p)\big) & \text{if } (k,\ell)=\big(c_x(p),c_y(p)\big) \text{ with } p<p' \text{ consecutive in } M_{xy},\\
    0 & \text{otherwise.}
  \end{cases}
\end{equation}
The cases are exclusive, and $d_xb_{k\ell}=-d_yb_{\ell k}$ for exchangeable chambers $k,\ell$ at levels $x,y$, so the principal part of $\tB(\bfi)$ is skew-symmetrizable \cite[Section~3.1]{ES}.
By \cite[Proposition~3.1]{ES}, $\tB(\bfi)$ is the matrix of \cite[Definition~2.3]{BFZ05}.
We write $\bb_\ell$ for the column of $\tB(\bfi)$ at $\ell$, and $\bone_k$ for the vector on $C(\bfi)$ which is $1$ at $k$ and $0$ elsewhere; all vectors indexed by chambers are columns.

A \newword{commutation} swaps two consecutive letters $i_j,i_{j+1}$ at different levels which have opposite signs or satisfy $a_{|i_j|,|i_{j+1}|}=0$.
A \newword{sign swap} replaces two consecutive letters $i,-i$ by $-i,i$, or conversely.
A \newword{braid move} replaces $m$ consecutive letters $i,j,i,\dots$ by $j,i,j,\dots$, where $i$ and $j$ have the same sign,~$a_{|i|,|j|}\neq0$.
The number $m$, the \newword{length} of the move, is the order of $s_{|i|}s_{|j|}$ in $W$, i.e.\ $m=3,4,6$ for $a_{|i|,|j|}a_{|j|,|i|}=1,2,3$.
These are the \newword{moves}.
A move replaces the letters at the positions in an interval $[p,p']$ by letters with the same set of levels.
If $\bfi'$ is obtained from $\bfi$ by a move, a chamber $c_x(z)$ of $\bfi$ with $z\notin[p,p'-1]$ \newword{corresponds} to the chamber $c_x(z)$ of $\bfi'$.
The other chambers, of $\bfi$ and of $\bfi'$, are \newword{replaced} by the move.
A commutation replaces no chamber.
A sign swap, resp.\ a braid move of length $3$, replaces one chamber of $\bfi$ and one of $\bfi'$, and we let these correspond to each other.
For a commutation the correspondence is a bijection~$C(\bfi)\to C(\bfi')$ which preserves levels and exchangeability, and $\tB(\bfi')$ is obtained from $\tB(\bfi)$ by relabeling rows and columns along it \cite[Lemma~3.2]{ES}.

\subsection{Double reduced words}
\label{sec: double words}
A \newword{double reduced word} is a reduced word $\bfi=(i_1,\dots,i_L)$ for $(w_0,w_0)$ in the sense of \cite[Section~2.2]{BFZ05}, i.e.\ a shuffle of a reduced word for $w_0$ in the alphabet $-[1,r]$ and one in the alphabet $[1,r]$.
So the slots are $[0,L]$, $L=2\len(w_0)$, and every level carries letters of both signs.
For a slot $z$ of any word let $u_{\le z}$ be the product of the $s_{|i_j|}$ over the negative letters $i_j$ with $j\le z$, in increasing order of $j$, and $v_{>z}$ the product of the $s_{|i_j|}$ over the positive letters $i_j$ with $j>z$, in decreasing order of $j$.
The \newword{row weight} and the \newword{column weight} of the chamber $k=c_x(z)$ are $\lambda^\rr_k:=u_{\le z}\varpi_x$ and $\lambda^\cc_k:=v_{>z}\varpi_x$, which do not depend on $z\in k$.
For a double reduced word, the \newword{minor} of $k$ is $\Delta(k;\bfi):=\Delta_{\lambda^\rr_k,\lambda^\cc_k}$.
By \cite[Theorem~2.10]{BFZ05} and \cite[Proposition~3.1]{ES}, $\Sigma(\bfi):=\big((\Delta(k;\bfi))_{k\in C(\bfi)},\tB(\bfi)\big)$ is a seed in $\bbC(\mcG)$; in particular the $\Delta(k;\bfi)$ are algebraically independent and generate $\bbC(\mcG)$.
The cluster structure it defines is the \newword{standard} one.
Its end chambers are frozen, and by \cite[Lemma~3.6]{ES}
\begin{equation}
  \label{eq: BFZ frozen}
  \Delta(c_x(0);\bfi)=\Delta_{\varpi_x,w_0\varpi_x},
  \qquad
  \Delta(c_x(L);\bfi)=\Delta_{w_0\varpi_x,\varpi_x}.
\end{equation}
The exchange relations of $\Sigma(\bfi)$ are bihomogeneous \cite[Lemma~4.22]{GSV10}, see also \cite[(3.4)]{ES}: for every~$\bfi$-exchangeable chamber $\ell$,
\begin{equation}
  \label{eq: homogeneity}
  \sum_k\lambda^\rr_kb_{k\ell}=0,
  \qquad
  \sum_k\lambda^\cc_kb_{k\ell}=0,
\end{equation}
and these identities hold for arbitrary words, with the weights defined by the same formulas (the second by \cite[Section~3.4]{ES}; the first follows by applying the second to the word $\bfi^T$ of \cref{sec: symmetries}, obtained by reversing the order of the letters and changing their signs: its positive letters after the slot $L-z$ are the negative letters of $\bfi$ up to the slot $z$, in reverse order, so the column weights of $\bfi^T$ are the row weights of~$\bfi$, and by \cref{lem: star}(a) its matrix is $\tB(\bfi)$ relabeled).

The \newword{root} of a negative letter $i_j$ is $u_{\le j-1}(\alpha_{|i_j|})$, and that of a positive letter $i_j$ is $v_{>j}(\alpha_{|i_j|})$.
By \cref{sec: Lie}, the roots of the negative letters are the positive roots, each occurring once, and similarly for the positive letters.
In particular, every simple root is the root of exactly one negative and exactly one positive letter.

\begin{lemma}[{\cite[Lemma~3.11]{ES}}]
  \label{lem: sign}
  Let $\bfi$ be a double reduced word, $y\in[1,r]$, and $i_{p_0}$ the positive letter with root $\alpha_y$, at the level $x$.
  For $k\in C(\bfi)$, $\lambda^\cc_k(\alpha_y^\vee)\ge0$ if $k$ has a slot $\ge p_0$, and $\lambda^\cc_k(\alpha_y^\vee)\le0$ if $k$ has a slot $\le p_0-1$; moreover $\lambda^\cc_{c_x(p_0-1)}=\lambda^\cc_{c_x(p_0)}-\alpha_y$, with $\lambda^\cc_{c_x(p_0-1)}(\alpha_y^\vee)=-1$ and $\lambda^\cc_{c_x(p_0)}(\alpha_y^\vee)=1$.

  If instead $i_{p_0}$ is the negative letter with root $\alpha_y$, then $\lambda^\rr_k(\alpha_y^\vee)\le0$ if $k$ has a slot $\ge p_0$, and $\lambda^\rr_k(\alpha_y^\vee)\ge0$ if $k$ has a slot $\le p_0-1$; moreover $\lambda^\rr_{c_x(p_0)}=\lambda^\rr_{c_x(p_0-1)}-\alpha_y$, with $\lambda^\rr_{c_x(p_0-1)}(\alpha_y^\vee)=1$ and $\lambda^\rr_{c_x(p_0)}(\alpha_y^\vee)=-1$.

  In both cases the pairing vanishes for every chamber with slots on both sides of $p_0$.
\end{lemma}

The relations between the weights of $c_x(p_0-1)$ and $c_x(p_0)$ are not stated in \cite[Lemma~3.11]{ES}, but they are immediate: for a positive letter, $\lambda^\cc_{c_x(p_0-1)}=v_{>p_0}s_x\varpi_x=\lambda^\cc_{c_x(p_0)}-v_{>p_0}\alpha_x$.

Moves transform double reduced words into double reduced words, and any two double reduced words are related by moves \cite[Section~3.2]{ES}.

\begin{theorem}[{\cite[Theorem~3.5]{SSVZ00}, \cite[Propositions~3.7 and~3.25]{SW21}, see \cite[Theorem~3.3]{ES}}]
  \label{thm: SSVZ}
  Let $\bfi'$ be obtained from $\bfi$ by a move.
  Along the correspondence of chambers:
  \begin{enumerate}
    \item For a commutation, $\Sigma(\bfi')=\Sigma(\bfi)$.
    \item For a sign swap or a braid move of length $3$, $\Sigma(\bfi')=\mu_k(\Sigma(\bfi))$, where $k$ is the replaced chamber.
    \item For a braid move of length $4$, $\Sigma(\bfi')=\mu_k\mu_\ell\mu_k(\Sigma(\bfi))$, where $k$ and $\ell$ are the replaced chambers at the levels of the long and of the short root; the replaced chambers of $\bfi'$ correspond to them by level.
    \item For a braid move of length $6$, $\Sigma(\bfi')$ is obtained from $\Sigma(\bfi)$ by the ten mutations of \cite[Theorem~3.3(4)]{ES}.
  \end{enumerate}
\end{theorem}

\subsection{Brackets of the minors}
For slots $z\le z'$ of a word and a sign $\epsilon$ let $S^\epsilon_{(z,z']}\in W$ be the product of the $s_{|i_j|}$ over the positions $j\in(z,z']$ with $\varepsilon(i_j)=\epsilon$, in decreasing order of $j$.
Then for every word
\begin{equation}
  \label{eq: U V}
  u_{\le z}=u_{\le z'}S^-_{(z,z']},
  \qquad
  v_{>z}=v_{>z'}S^+_{(z,z']},
\end{equation}
and for a double reduced word moreover $u_{\le z}^{-1}=S^-_{(0,z]}$ and $v_{>z}^{-1}w_0=S^+_{(0,z]}$, as $v_{>0}=w_0$.

\begin{lemma}
  \label{lem: BFZ omega}
  Let $\bfi$ be a double reduced word, $k,m$ chambers and $s=(s_{\rr},s_{\cc})\in(\mfh\wedge\mfh)^2$.
  Then
  \begin{equation}
    \label{eq: Omega split}
    \frac{\{\Delta(k;\bfi),\Delta(m;\bfi)\}_{(0,0),s}}{\Delta(k;\bfi)\Delta(m;\bfi)}
    =\big([k<m]-[m<k]\big)\varsigma(k,m)-(\lambda^\rr_k\otimes\lambda^\rr_m)(s_{\rr})-(\lambda^\cc_k\otimes\lambda^\cc_m)(s_{\cc}),
  \end{equation}
  where $\varsigma(k,m):=\tfrac12\big(\Kil{\lambda^\cc_k}{\lambda^\cc_m}-\Kil{\lambda^\rr_k}{\lambda^\rr_m}\big)$.
  Moreover $\varsigma(k,m)=0$ if $k$ and $m$ have a common slot.
\end{lemma}
For $s=0$, cf.\ \cite[Corollary~4.21]{GSV10}; we include a proof for completeness.
\begin{proof}
  If $k$ and $m$, at levels $x$ and $y$, have a common slot $z$, then $\lambda^\rr_k=u_{\le z}\varpi_x$, $\lambda^\rr_m=u_{\le z}\varpi_y$, and similarly for the column weights, so $\varsigma(k,m)=\tfrac12\big(\Kil{v_{> z}\varpi_x}{v_{> z}\varpi_y}-\Kil{u_{\le z}\varpi_x}{u_{\le z}\varpi_y}\big)=\tfrac12\big(\Kil{\varpi_x}{\varpi_y}-\Kil{\varpi_x}{\varpi_y}\big)= 0$ by invariance of the form.
  As the bracket and the last two terms of \eqref{eq: Omega split} are skew-symmetric in $(k,m)$ and~$\varsigma$ is symmetric, we may assume that $m<k$ does not hold; then it suffices to show that the left hand side is~$\varsigma(k,m)-(\lambda^\rr_k\otimes\lambda^\rr_m)(s_{\rr})-(\lambda^\cc_k\otimes\lambda^\cc_m)(s_{\cc})$.
  Choose slots $z\in k$, $z'\in m$ with $z\le z'$, and write~$u:=u_{\le z}$,~$u'$ for the product of the $s_{|i_j|}$ over the negative letters in $(z,z']$ (in increasing order),~$v:=v_{>z'}$, and $v'$ for the product of the positive letters in $(z,z']$ (in decreasing order).
  Then
  \[
    \lambda^\rr_k=u\varpi_x,\quad \lambda^\rr_m=uu'\varpi_y,\quad \lambda^\cc_k=vv'\varpi_x,\quad\lambda^\cc_m=v\varpi_y,
  \]
  and $\len(uu')=\len(u)+\len(u')$, $\len(vv')=\len(v)+\len(v')$, because $u_{\le z'}=uu'$ and $v_{>z}=vv'$ come from reduced words.
  Hence $\overline{uu'}=\overline{u}\,\overline{u'}$, $\overline{vv'}=\overline{v}\,\overline{v'}$, and
  \[
    f:=\Delta(k;\bfi)=\tilde f(\overline u^{\,-1}U\overline v),
    \quad
    \tilde f:=\Delta_{\varpi_x,v'\varpi_x},
    \qquad
    g:=\Delta(m;\bfi)=\tilde g(\overline u^{\,-1}U\overline v),
    \quad
    \tilde g:=\Delta_{u'\varpi_y,\varpi_y}.
  \]
  In \eqref{eq: bracket} for the tensors \eqref{eq: standard r}, the Cartan terms give, by $\mcH$-homogeneity, $\varsigma(k,m)fg$ and the last two terms of \eqref{eq: Omega split}, and the remaining part of the bracket is $\Cas_{-+}(f,g)^\cc-\Cas_{-+}(f,g)^\rr$.
  We show that both terms vanish.
  Two facts are used:

  (i) If $w\in W$, $\varpi$ is a fundamental weight, and $\beta$ is a root with $w^{-1}\beta>0$, then $e_\beta v_{w\varpi}=0$, because~$w\varpi+\beta=w(\varpi+w^{-1}\beta)$ is not a weight of $V(\varpi)$.

  (ii) If $w,w'\in W$ and $\len(ww')=\len(w)+\len(w')$, then there is no $\beta>0$ with $w\beta<0$ and $w'^{-1}\beta<0$: otherwise, the root $\beta':=-w'^{-1}\beta>0$ would satisfy $w'\beta'<0<ww'\beta'$, but this would contradict the inclusion $\{\beta'>0\mid w'\beta'<0\}\subseteq\{\beta'>0\mid ww'\beta'<0\}$.

  \emph{Columns.}
  Let $U'=\overline u^{-1}U\overline v$; then
  \[
    \partial^\cc_\xi f(U)=\tfrac{d}{dt}f(Ue^{t\xi})|_{t=0}=\tfrac{d}{dt}\tilde f(\overline u^{-1}Ue^{t\xi}\overline v)|_{t=0}=\tfrac{d}{dt}\tilde f(\overline u^{-1}U\overline v\,e^{t\overline v^{-1}\xi\overline v})|_{t=0}=\partial^\cc_{\mathrm{Ad}_{\overline v^{-1}}\xi}\tilde f(U'),
  \]
  and similarly for $g$.
  Hence, $\Cas_{-+}(f,g)^\cc(U)=\sum_{\alpha>0}\partial^\cc_{\mathrm{Ad}_{\overline v^{-1}}e_{-\alpha}}\tilde f(U')\,\partial^\cc_{\mathrm{Ad}_{\overline v^{-1}}e_\alpha}\tilde g(U')$, where $\mathrm{Ad}_{\overline v^{-1}}e_{\pm\alpha}$ is a root vector of root $\pm v^{-1}\alpha$.
  If $v^{-1}\alpha>0$ the second factor vanishes, since $\partial^\cc_\xi\tilde g(U')=(v_{u'\varpi_y},U'\,\xi v_{\varpi_y})$ and~$\mfn_+$ kills the highest weight vector.
  If $v^{-1}\alpha=-\beta<0$, the first factor is a multiple of $(v_{\varpi_x},U'\,e_\beta v_{v'\varpi_x})$, which by (i) vanishes unless $v'^{-1}\beta<0$; but $v\beta=-\alpha<0$, so this is excluded by (ii) for $(w,w')=(v,v')$.

  \emph{Rows.}
  Similarly $\partial^\rr_\xi f(U)=\partial^\rr_{\xi'}\tilde f(U')$ with $\xi':=\mathrm{Ad}_{\overline u^{-1}}\xi$, and $\partial^\rr_{\xi'}\tilde f(U')=(\xi'^Tv_{\varpi_x},U'\,v_{v'\varpi_x})$.
  If~$u^{-1}\alpha>0$, then $(\mathrm{Ad}_{\overline u^{-1}}e_{-\alpha})^T$ lies in $\mfn_+$ and kills $v_{\varpi_x}$.
  If $u^{-1}\alpha=-\beta<0$, the second factor is a multiple of~$(e_\beta v_{u'\varpi_y},U'\,v_{\varpi_y})$.
  By (i) it vanishes unless $u'^{-1}\beta<0$, which is excluded by (ii) for $(w,w')=(u,u')$, as $u\beta=-\alpha<0$.
\end{proof}

We denote by $\stdOm(\bfi;s)=(\stdOm_{k\ell})$ the matrix with entries \eqref{eq: Omega split}, the coefficient matrix of $\{\cdot,\cdot\}_{(0,0),s}$ in the extended cluster of $\Sigma(\bfi)$.

\subsection{Brackets with a column}
The compatibility condition \eqref{eq: compatibility} concerns the products $\bg^T\stdOm(\bfi;s)$, where $\bg$ is a column of an exchange matrix.
In the entry of $\bg^T\stdOm(\bfi;s)$ at a chamber $k$, the last two terms of \eqref{eq: Omega split} add up to $-(\lambda^\rr_\bg\otimes\lambda^\rr_k)(s_{\rr})-(\lambda^\cc_\bg\otimes\lambda^\cc_k)(s_{\cc})$, so they depend on $\bg$ only through its weights; the terms with $\varsigma$ do not, since each chamber $m$ with $g_m\neq0$ contributes with a sign depending on whether~$m<k$ or $k<m$.
We rewrite these terms at a single slot $z$ of $k$: we transport the weights of the chambers to the left of $k$ to the slot $z$, using \eqref{eq: U V}.
The result is a vector $\mcP_\bg(z)$ in the rational span of the roots, which only depends on $\bg$ and on the letters of $\bfi$.
For the opposite of the column of an exchangeable chamber $\ell$ it is the simple root of the level of $\ell$ at the slots of $\ell$, and $0$ at the other slots (\cref{lem: column potential}); this makes the product with the column vanish outside $\ell$.

Let $\bfi$ be a word and $\bg=(g_k)_{k\in C(\bfi)}$ a rational vector, with weights $\lambda^\rr_\bg:=\sum_kg_k\lambda^\rr_k$ and $\lambda^\cc_\bg:=\sum_kg_k\lambda^\cc_k$.
For a position $p$ let $g_{<p}$ be the sum of the $g_k$ over the chambers $k$ at the level $|i_p|$ whose slots are smaller than $p$, and for a slot $z$ let
\[
  \mcP_\bg(z):=-\sum_{p\le z}g_{<p}\,\varepsilon(i_p)\,S^{\varepsilon(i_p)}_{(p,z]}\alpha_{|i_p|}.
\]
We call $\mcP_\bg$ the \newword{potential} of $\bg$: each letter at the left of $z$ contributes its simple root, transported to the slot $z$, with the total coefficient of the chambers at its level which precede it.

\begin{lemma}
  \label{lem: potential}
  Let $\bfi$ be a double reduced word, $s\in(\mfh\wedge\mfh)^2$ and $\stdOm:=\stdOm(\bfi;s)$.
  Then for every chamber~$k$, at level $x$, and every slot $z$ of $k$,
  \begin{equation}
    \label{eq: potential}
    \sum_mg_m\stdOm_{mk}=\Kil{\mcP_\bg(z)}{\varpi_x}-\tfrac12\Kil{\lambda^\cc_\bg}{\lambda^\cc_k}+\tfrac12\Kil{\lambda^\rr_\bg}{\lambda^\rr_k}-(\lambda^\rr_\bg\otimes\lambda^\rr_k)(s_{\rr})-(\lambda^\cc_\bg\otimes\lambda^\cc_k)(s_{\cc}).
  \end{equation}
\end{lemma}
\begin{proof}
  The last two terms of \eqref{eq: Omega split} give the last two terms.
  Since $\varsigma(m,k)=0$ unless $m<k$ or $k<m$,
  \[
    \sum_mg_m([m<k]-[k<m])\varsigma(m,k)=2\sum_{m<k}g_m\varsigma(m,k)-\sum_mg_m\varsigma(m,k),
  \]
  and the second sum is $\frac12\Kil{\lambda^\cc_\bg}{\lambda^\cc_k}-\frac12\Kil{\lambda^\rr_\bg}{\lambda^\rr_k}$.
  Let $C_{<z}$ be the set of chambers whose last slot is smaller than $z$; it contains every $m<k$, and $\varsigma(m,k)=0$ for the other $m\in C_{<z}$, which share a slot with $k$.
  Write each $m\in C_{<z}$ uniquely as $m=c_y(z_0)$, with $z_0$ its last slot, and use these representatives in the sums below.
  Then \eqref{eq: U V} gives $\lambda^\cc_m=v_{>z}S^+_{(z_0,z]}\varpi_{y}$ and $\lambda^\rr_m=u_{\le z}S^-_{(z_0,z]}\varpi_{y}$, while $\lambda^\cc_k=v_{>z}\varpi_x$ and $\lambda^\rr_k=u_{\le z}\varpi_x$.
  By invariance of the form $\Kil{\cdot}{\cdot}$,
  \[
    2\sum_{m<k}g_m\varsigma(m,k)=\sum_{m<k}g_m(\Kil{v_{>z}S^+_{(z_0,z]}\varpi_y}{v_{>z}\varpi_x}-\Kil{u_{\le z}S^-_{(z_0,z]}\varpi_y}{u_{\le z}\varpi_x})
    =\Kil{Y^+-Y^-}{\varpi_x}
  \]
  with $Y^\pm:=\sum_{m=c_y(z_0)\in C_{<z}}g_mS^\pm_{(z_0,z]}\varpi_{y}$.
  Since $s_y\varpi_{x'}=\varpi_{x'}-\delta_{yx'}\alpha_y$, for a sign $\epsilon$ and slots $z_0\le z$ we have $S^\epsilon_{(z_0,z]}\varpi_{x'}=\varpi_{x'}-\sum_pS^\epsilon_{(p,z]}\alpha_{x'}$, the sum over the positions $p\in(z_0,z]$ of sign $\epsilon$ at the level $x'$.
  Exchanging the order of summation,
  \[
    Y^\pm=\sum_{m=c_y(z_0)\in C_{<z}}g_m\varpi_{y}-\sum_{p\le z,\ \varepsilon(i_p)=\pm}g_{<p}\,S^\pm_{(p,z]}\alpha_{|i_p|},
  \]
  because, for a position $p\le z$, the representatives $m=c_y(z_0)\in C_{<z}$ with $y=|i_p|$ and $z_0<p$ are exactly the chambers counted by $g_{<p}$.
  So $Y^+-Y^-=\mcP_\bg(z)$.
\end{proof}

\begin{lemma}
  \label{lem: column potential}
  Let $\bfi$ be a word and $\ell$ an $\bfi$-exchangeable chamber at level $x$.
  The potential of $-\bb_\ell$ is $\alpha_x$ at the slots of $\ell$ and $0$ at the other slots.
\end{lemma}
\begin{proof}
  We use that for a sign $\epsilon$, slots $z_0\le z$ and $x\in[1,r]$,
  \begin{equation}
    \label{eq: telescoping}
    S^\epsilon_{(z_0,z]}\alpha_x+\sum_pa_{|i_p|x}\,S^\epsilon_{(p,z]}\alpha_{|i_p|}=\alpha_x,
  \end{equation}
  where the sum is over the positions $p\in(z_0,z]$ of sign $\epsilon$; this can be proven by induction on the number of positions~$p\in(z_0,z]$ of sign $\epsilon$, the base step being the empty sum and $S^\epsilon_{(z_0,z]}=1$.
  If $m=1$, the result follows trivially from $s_y\alpha_x=\alpha_x-a_{yx}\alpha_y$.
  Then, assume that the positions over which we sum are~$p_1,\ldots,p_m$ and the induction hypothesis, that is \eqref{eq: telescoping} for $(p_1,z]$.
  Then
  \begin{align*}
    S^\epsilon_{(z_0,z]}\alpha_x&=S^\epsilon_{(p_1,z]}(s_{|i_{p_1}|}\alpha_x)=S^\epsilon_{(p_1,z]}(\alpha_x-a_{|i_{p_1}|,x}\alpha_{|i_{p_1}|})= S^\epsilon_{(p_1,z]}\alpha_x-a_{|i_{p_1}|,x}S^\epsilon_{(p_1,z]}\alpha_{|i_{p_1}|}=\\
    & =\alpha_x-\sum_{u=2}^m a_{|i_{p_u}|,x}S^\epsilon_{(p_u,z]}\alpha_{|i_{p_u}|}-a_{|i_{p_1}|,x}S^\epsilon_{(p_1,z]}\alpha_{|i_{p_1}|}
  \end{align*}
  where the last equality holds by the inductive hypothesis.

  Let $\ell$ be bounded by the letters at the positions~$p<p'$, $\epsilon:=\varepsilon(i_p)$, $\epsilon':=\varepsilon(i_{p'})$, and $\bg:=-\bb_\ell$.
  By \eqref{eq: B entries}, at level $x$ the vector $\bg$ is $-\epsilon$ at~$\ell^-$ and~$\epsilon'$ at $\ell^+$, so $g_{<p}=g_{<p'}=-\epsilon$, and $g_{<j}=\epsilon'-\epsilon$ at the later positions $j$ at level $x$.
  At a level~$y\neq x$, the non-zero entries of $\bg$ come from the pairs~$j<j'$ consecutive in $M_{yx}$ with $j$ a slot of $\ell$, the entry at~$c_y(j)$ being $\frac12a_{yx}(\varphi_{yx}(j')-\varphi_{yx}(j))$.
  These pairs form a chain from $p$ to $p'$, with~$\varphi_{yx}=\epsilon$ at $p$, $\epsilon'$ at $p'$, and~$-\varepsilon(i_j)$ at the positions $j$ in between; summing,~$g_{<j}=\frac12a_{yx}(-\varepsilon(i_j)-\epsilon)$ for $j\in(p,p')$ at level $y$, and $g_{<j}=\frac12a_{yx}(\epsilon'-\epsilon)$ for $j>p'$ at level~$y$.
  All the other $g_{<j}$ vanish, so that~$\mcP_\bg(z)=0$ for $z<p$.
  For $z\in[p,p'-1]$, the contributing positions are~$p$, with $-g_{<p}\epsilon=1$, and positions~$j\in(p,z]$ of sign $\epsilon$, with $-g_{<j}\varepsilon(i_j)=a_{|i_j|x}$; so $\mcP_\bg(z)=\alpha_x$ by \eqref{eq: telescoping}.
  For $z\ge p'$ the same computation gives~$S^\epsilon_{(p'-1,z]}\alpha_x$ for the positions in $[p,p')$, to which~$p'$ adds $\epsilon\epsilon'S^{\epsilon'}_{(p',z]}\alpha_x$ and every position~$j\in(p',z]$ adds $\frac12(\epsilon-\epsilon')a_{|i_j|x}\varepsilon(i_j)S^{\varepsilon(i_j)}_{(j,z]}\alpha_{|i_j|}$.
  If $\epsilon'=\epsilon$, the latter vanish and $S^\epsilon_{(p'-1,z]}\alpha_x=-S^\epsilon_{(p',z]}\alpha_x$ cancels the contribution of the position $p'$.
  If $\epsilon'=-\epsilon$, the sum is~$S^{\epsilon}_{(p',z]}\alpha_x-S^{-\epsilon}_{(p',z]}\alpha_x+\sum_{j\in(p',z]}\epsilon\varepsilon(i_j)a_{|i_j|x}S^{\varepsilon(i_j)}_{(j,z]}\alpha_{|i_j|}$, which vanishes by \eqref{eq: telescoping} for both signs.
\end{proof}

\begin{proposition}
  \label{prop: BFZ matrix}
  Let $\bfi$ be a double reduced word and $\ell$ an $\bfi$-exchangeable chamber at level $x$.
  For every~$s\in(\mfh\wedge\mfh)^2$, $\bb_\ell^T\stdOm(\bfi;s)=-d_x\bone_\ell^T$; so $\Sigma(\bfi)$ and $\stdOm(\bfi;s)$ satisfy \eqref{eq: compatibility} with $\kappa_\ell=-d_x$.
\end{proposition}
For $s=0$ this is the compatibility of the standard Poisson--Lie structure with $\Sigma(\bfi)$, \cite[Theorem~4.18]{GSV10}, and the case of general $s$ follows by \eqref{eq: homogeneity}.
We give a proof based on \cref{lem: potential,lem: column potential}, which are used again in \cref{lem: potentials}, for the word $\bfi^{a}$, which is not a double reduced word.
\begin{proof}
  By \eqref{eq: homogeneity} both weights of $\bg:=-\bb_\ell$ vanish, so \eqref{eq: potential} gives $\sum_mg_m\stdOm_{mk}=\Kil{\mcP_\bg(z)}{\varpi_y}$ for $k$ at level~$y$ and $z\in k$.
  By \cref{lem: column potential} this is $\Kil{\alpha_x}{\varpi_x}=d_x$ if $k=\ell$, and $0$ otherwise: in fact, a chamber $k\neq\ell$ at level $x$ has no slot in common with $\ell$, and $\Kil{\alpha_x}{\varpi_y}=0$ for $y\neq x$.
\end{proof}

\subsection{Two symmetries}
\label{sec: symmetries}
For a word $\bfi$ let $\bfi^T$ be the word obtained by reversing the order of the letters and changing their signs, and let $\bfi^\iT$ be the word obtained by reversing the order of the letters and replacing each letter at a level $x$ by the letter with the same sign at the level $x^*$.
The slots of $\bfi^T$ and of $\bfi^\iT$ correspond to those of $\bfi$ in reverse order.
For a chamber $k$ of $\bfi$ at level $x$, let $k^T$ be the chamber of $\bfi^T$ at level $x$, and $k^\iT$ the chamber of $\bfi^\iT$ at level $x^*$, formed by the slots corresponding to those of~$k$.
For $\bfi=(i_1,\dots,i_L)$ the letter $i_j$ becomes the letter at the position $L+1-j$ of $\bfi^T$ and of $\bfi^\iT$, and~$c_x(z)^T=c_x(L-z)$, $c_x(z)^\iT=c_{x^*}(L-z)$.

\begin{lemma}
  \label{lem: star}
  \begin{enumerate}[(a)]
    \item For every word $\bfi$, $k\mapsto k^T$ and $k\mapsto k^\iT$ are bijections from $C(\bfi)$ to $C(\bfi^T)$ and to $C(\bfi^\iT)$ which preserve exchangeability; along them, $\tB(\bfi^T)$ is obtained from $\tB(\bfi)$, and $\tB(\bfi^\iT)$ from $-\tB(\bfi)$, by relabeling rows and columns.
    \item If $\bfi$ is a double reduced word, so are $\bfi^T$ and $\bfi^\iT$.
      The weights of $k^T$~are $(\lambda^\cc_k,\lambda^\rr_k)$ and those of $k^\iT$ are~$(-\lambda^\rr_k,-\lambda^\cc_k)$; so
      \[
        \Delta(k^T;\bfi^T)=\Delta(k;\bfi)^T,
        \qquad
        \Delta(k^\iT;\bfi^\iT)=\Delta(k;\bfi)^\iT .
      \]
      The letters of $\bfi^T$ and of $\bfi^\iT$ have the same roots as the corresponding letters of $\bfi$.
    \item For a double reduced word $\bfi$ and $s\in(\mfh\wedge\mfh)^2$, $\stdOm(\bfi^T;s^T)$ is obtained from $\stdOm(\bfi;s)$, and $\stdOm(\bfi^\iT;-s)$ from $-\stdOm(\bfi;s)$, by relabeling rows and columns.
    \item If $\bfi'$ is obtained from $\bfi$ by a move, then $\bfi'^T$ and $\bfi'^\iT$ are obtained from $\bfi^T$ and $\bfi^\iT$ by a move of the same kind and length, the correspondences of chambers commute with $k\mapsto k^T$ and $k\mapsto k^\iT$, and so do the assignments of the replaced chambers to the long and to the short root in a braid move of length $4$.
  \end{enumerate}
\end{lemma}
\begin{proof}
  The statements on $\bfi^T$ in (a) and (b) are \cite[Lemma~3.9(a)]{ES} and the proof of \cite[Lemma~3.9(b)]{ES}.

  (a) The word $\bfi^\iT$ is obtained from $\bfi^T$ by changing the signs of all the letters and applying $*$ to their levels.
  If $k=c_x(z)$ and $L$ is the length of the double reduced word $\bfi$, then $k^\iT=c_{x^*}(L-z)$.
  Both~$z\mapsto L-z$ and $x\mapsto x^*$ are involutions, hence $k\mapsto k^\iT$ is bijective.
  It preserves exchangeability as it sends end slots to end slots.
  Changing all the signs changes the signs of all the $\varepsilon(i_j)$ and $\varphi_{xy}(j)$, hence of all the entries in \eqref{eq: B entries}, and applying $*$ to the levels preserves them, as $a_{x^*y^*}=a_{xy}$.

  (b) For a slot $z$ of $\bfi$, the product of the negative letters of $\bfi$ at the positions $>z$, in increasing order, is $u_{\le z}^{-1}w_0$.
  The negative letters of $\bfi^\iT$ at the positions $\le L-z$, in increasing order, are these letters in decreasing order with $*$ applied to their levels; as $s_{x^*}=w_0s_xw_0$, their product is $w_0(u_{\le z}^{-1}w_0)^{-1}w_0=u_{\le z}w_0$.
  For $z=0$ this shows that the negative letters of $\bfi^\iT$ form a reduced word for $w_0$, and in general it shows that the row weight of $c_x(z)^\iT=c_{x^*}(L-z)$ is $u_{\le z}w_0\varpi_{x^*}=-u_{\le z}\varpi_x$.
  The positive letters are treated in the same way, and the minors are related by \eqref{eq: iota minors}.
  A negative letter $i_j$ of $\bfi$ at the level $x$ becomes the letter at the position $L+1-j$ of $\bfi^\iT$, at the level $x^*$, whose root is $u_{\le j}w_0\alpha_{x^*}=-u_{\le j-1}s_x\alpha_x=u_{\le j-1}\alpha_x$; similarly for positive letters.

  (c) The first claim follows from (b) and \eqref{eq: transpose Poisson}.
  For the second, by (b) the weights of $k^\iT$ and $\ell^\iT$ are the opposites of those of $k$ and $\ell$, so $\varsigma(k^\iT,\ell^\iT)=\varsigma(k,\ell)$, and the last two terms of \eqref{eq: Omega split} for $(\bfi^\iT,-s)$ are the opposites of those for $(\bfi,s)$; moreover $k<\ell$ if and only if $\ell^\iT<k^\iT$.

  (d) This is clear from the definitions, as $d_{x^*}=d_x$.
\end{proof}

\section{The BD word seeds}
\label{sec: model}
Throughout this section $\chi$ is a side function and $\bfi$ a double reduced word.
We extend the definition of the BD word seeds of \cite[Section~3.3]{ES} to all side functions, and prove that they are compatible with the brackets $\{\cdot,\cdot\}_{\gamma,s}$.

\subsection{Definition}
Let $a:\alpha_i\to\alpha_j$ be an arrow and $\rho$ a side.
We attach to $(a,\rho)$ a chamber $t^\rho_a$ of $\bfi$, a root~$\beta^\rho_a$ and a letter to be added at one end of $\bfi$, its \newword{virtual letter}:
\[
  \begin{array}{c|ccc|ccc}
    & t^\sigma_a & \beta^\sigma_a & \text{virtual letter} &  t^\tau_a & \beta^\tau_a & \text{virtual letter} \\\hline
    \text{row arrow} & c_{i^*}(L) & \alpha_j & -i^* \text{ at the right end}  & c_j(0) & \alpha_i & j \text{ at the left end} \\
    \text{column arrow} & c_{i^*}(0) &  \alpha_j & -i^* \text{at the left end} &  c_j(L) & \alpha_i & j \text{ at the right end}
  \end{array}
\]

By \eqref{eq: BFZ frozen}, the chamber $t^\rho_a$ carries the minor $\Delta^\rho_a$.
We call $t^\tau_a$ and $t^\sigma_a$ the \newword{special chambers} of $a$; by \cref{lem: special minors weights}(b), the special chambers of all the arrows are pairwise distinct.
The \newword{inversion letter} of $(a,\rho)$ is, for a row arrow, the negative letter of $\bfi$ with root $\beta^\rho_a$, and, for a column arrow, the positive letter with root $\beta^\rho_a$; let $p^\rho_a$ denote its position.
The \newword{exponents} are $e^\rho_a(k):=e^\rho_a(\lambda^\rr_k,\lambda^\cc_k)$ for $k\in C(\bfi)$ (\cref{def: shading}).
As for the other data of the arrows, we omit the side when it is $\chi(a)$: $t_a:=t^{\chi(a)}_a$ is the \newword{thawed chamber} of $a$, $p_a:=p^{\chi(a)}_a$, $e_a:=e^{\chi(a)}_a$ and $\beta_a:=\beta^{\chi(a)}_a$; moreover $\bar t_a:=t^{\overline{\chi(a)}}_a$ is the other special chamber of $a$.
By \cref{lem: special minors weights}(a),
\begin{equation}
  \label{eq: exponents of special}
  e_a(t_b)=0,
  \qquad
  e_a(\bar t_b)=\delta_{ab}
  \qquad\text{for all arrows }a,b.
\end{equation}
For $\rho=\sigma$ these are the thawed chamber, the inversion letter, the virtual letter and the exponents of the source of $a$ in \cite[Definition~3.5]{ES}.

\begin{definition}
  \label{def: model seed}
  \begin{enumerate}[(a)]
    \item The \newword{extended word} $\bfi^{\gamma,\chi}$ is obtained from $\bfi$ by adding the virtual letters of all the pairs $(a,\chi(a))$ at their ends.
      For $z\in[0,L]$ we identify the chamber $c_x(z)$ of $\bfi$ with the chamber $c_x(z)$ of $\bfi^{\gamma,\chi}$.
    \item Let $\mcI:=C(\bfi)$.
      Let $\mcI_\ex$ consist of the $\bfi$-exchangeable chambers and of the thawed chambers, and~$\mcI_\fr:=\mcI\setminus \mcI_\ex$.
      Let $\tB(\bfi^{\gamma,\chi})_\mcI$ be the submatrix of $\tB(\bfi^{\gamma,\chi})$ with rows $\mcI$ and columns $\mcI_\ex$.
    \item For an arrow $a$, with inversion letter $i_{p_a}$ at level $x$ and thawed chamber $t_a$, let $\dipMat_a$ be the matrix with rows $\mcI$ and columns $\mcI_\ex$ whose only non-zero entries are
      \[
        (\dipMat_a)_{c_x(p_a-1),t_a}=-(\dipMat_a)_{t_a,c_x(p_a-1)}=-\varepsilon(i_{p_a}),
        \qquad
        (\dipMat_a)_{c_x(p_a),t_a}=-(\dipMat_a)_{t_a,c_x(p_a)}=\varepsilon(i_{p_a}),
      \]
      an entry being omitted if its column is not in $\mcI_\ex$.
      The \newword{dipole matrix} is $\dipMat_{\gamma,\chi}(\bfi):=\sum_a\dipMat_a$, and the \newword{dipole} of $a$ is the vector $\bd_a:=\varepsilon(i_{p_a})\big(\bone_{c_x(p_a)}-\bone_{c_x(p_a-1)}\big)$, the column of $\dipMat_a$ at $t_a$.
    \item The \newword{interaction matrix} $\intM_{\gamma,\chi}(\bfi)$ is the matrix with rows $\mcI$ and columns $\mcI_\ex$ whose only non-zero entries are, for arrows $a\neq b$,
      \[
        \intM_{t_bt_a}:=\varepsilon(i_{p_a})\big(e_b(c_x(p_a-1))-e_b(c_x(p_a))\big),
      \]
      where $i_{p_a}$ is the inversion letter of $a$ and $x$ its level.
      Set
      \[
        \tB_{\gamma,\chi}(\bfi):=\tB(\bfi^{\gamma,\chi})_\mcI+\dipMat_{\gamma,\chi}(\bfi)+\intM_{\gamma,\chi}(\bfi).
      \]
    \item For $k\in \mcI$ let
      \begin{equation}
        \label{eq: Phi}
        \Phi_{\gamma,\chi}(k;\bfi):=\Delta(k;\bfi)\prod_a\Delta_a^{e_a(k)},
      \end{equation}
      the product over the arrows of $\gamma$, and $\Sigma^\Phi_{\gamma,\chi}(\bfi):=\big((\Phi_{\gamma,\chi}(k;\bfi))_{k\in \mcI},\tB_{\gamma,\chi}(\bfi)\big)$.
      The \newword{BD word seed} is~$\Sigma_{\gamma,\chi}(\bfi):=\big((x_{\gamma,\chi}(k;\bfi))_{k\in \mcI},\tB_{\gamma,\chi}(\bfi)\big)$, where $x_{\gamma,\chi}(k;\bfi):=\Phi_{\gamma,\chi}(k;\bfi)\circ h_{\gamma,\chi}^{-1}$.
  \end{enumerate}
  We write $\Sigma_\chi(\bfi)$, $\tB_\chi(\bfi)$, $x_\chi(k;\bfi)$ when $\gamma$ is fixed, $x_k$ inside a fixed seed, and $\bx_\chi(\bfi)$ for the extended cluster of $\Sigma_\chi(\bfi)$.
\end{definition}

That these pairs are seeds is proved in \cref{prop: model regular,prop: chi compatible}.
The virtual letters at the same end are at distinct levels and pairwise commute.
Indeed, at the left end they are the letters $-j(a)$, $a$ a row arrow with $\chi(a)=\tau$, and $i(b)^*$, $b$ a column arrow with $\chi(b)=\sigma$.
Two letters of the same sign are at the targets of two row arrows or at the opposites of the sources of two column arrows, which are orthogonal by (D1), and $j(a)=i(b)^*$ would contradict (D3); similarly at the right end.
So by \cite[Lemma~3.2]{ES},~$\tB(\bfi^{\gamma,\chi})$ does not depend, up to relabeling, on the order of the virtual letters at each end, and no ordering as in \cite[Definition~3.5(b)]{ES} is needed.
The thawed chambers are distinct and $\bfi^{\gamma,\chi}$-exchangeable, as the virtual letter at their level separates them from the end slot of $\bfi^{\gamma,\chi}$.

By \eqref{eq: exponents of special} and \cref{lem: h chi}(b),(c), $x_\chi(t_a;\bfi)=\Delta_a$ and $x_\chi(\bar t_a;\bfi)=(\Delta^\tau_a\Delta^\sigma_a)\circ h_\chi^{-1}=\mcF_a$.
So the frozen variables of $\Sigma_\chi(\bfi)$ are the $\mcF_a$ and the minors \eqref{eq: BFZ frozen} of the non-special end chambers; there are $2r-|\Gamma_{\rr}|-|\Gamma_{\cc}|$ of them.

Let $\be_a:=(e_a(k))_{k\in \mcI}$, and let $\expM=\expM_\chi(\bfi)$ be the matrix with rows and columns indexed by $\mcI$ and entries~$\expM_{km}:=\delta_{km}+\sum_a\delta_{m,t_a}e_a(k)$.
As $e_a$ vanishes at all $t_b$, $\expM^{-1}$ has entries~$\delta_{km}-\sum_a\delta_{m,t_a}e_a(k)$, and for a vector $\bg$ on $\mcI$
\begin{equation}
  \label{eq: Q inverse}
  \expM^{-T}\bg=\bg-\sum_a(\be_a^T\bg)\,\bone_{t_a},
  \qquad
  \expM\bone_{t_a}=\bone_{t_a}+\be_a,
  \qquad
  \expM\be_a=\be_a .
\end{equation}
By \eqref{eq: Phi}, $\Phi_\chi(k;\bfi)=\prod_{m\in \mcI}\Delta(m;\bfi)^{\expM_{km}}$, and by definition $\intM_{t_bt_a}=-\be_b^T\bd_a$.

\begin{example}[Mixed sides in type $A_4$]
  \label{ex: A4 mixed seed}
  Let $\mcG=SL_5$, with the usual labeling $1$--$2$--$3$--$4$, and take
  \[
    \gamma_{\rr}=\{1\to2,\ 3\to4\},\qquad \gamma_{\cc}=0,
    \qquad \chi(a)=\sigma,\quad\chi(b)=\tau,
  \]
  where $a:1\to2$ and $b:3\to4$ are the two row arrows.
  This pair is simple: the domain $\{\alpha_1,\alpha_3\}$ and the image $\{\alpha_2,\alpha_4\}$ consist of orthogonal roots and are disjoint, and (D3) is vacuous.
  Here $i^*=5-i$.
  Take the double reduced word
  \[
    \bfi=(-4,-3,-4,-2,-3,-4,-1,-2,-3,-4,\ 1,2,1,3,2,1,4,3,2,1),
  \]
  depicted with the data below in \cref{fig: A4 word seed}.
  The two arrows give:
  \[
    \begin{array}{c|ccccc}
      &t&\bar t&\Delta&\beta&p\\\hline
      a&c_4(20)&c_2(0)&\Delta_{w_0\varpi_4,\varpi_4}&\alpha_2&6\\
      b&c_4(0)&c_2(20)&\Delta_{\varpi_4,w_0\varpi_4}&\alpha_3&3
    \end{array}
  \]
  So $t_a$ is the final chamber at the level $1^*=4$ and $t_b$ the initial one.
  The virtual letters are $-4$ at the right end for $a$ and $-4$ at the left end for $b$, so $\bfi^{\gamma,\chi}=(-4,\bfi,-4)$.
  Thawing $t_a$ and $t_b$ leaves $18$ exchangeable and $6$ frozen chambers.

\afterpage{%
  \begin{landscape}
    \centerfloatpage
    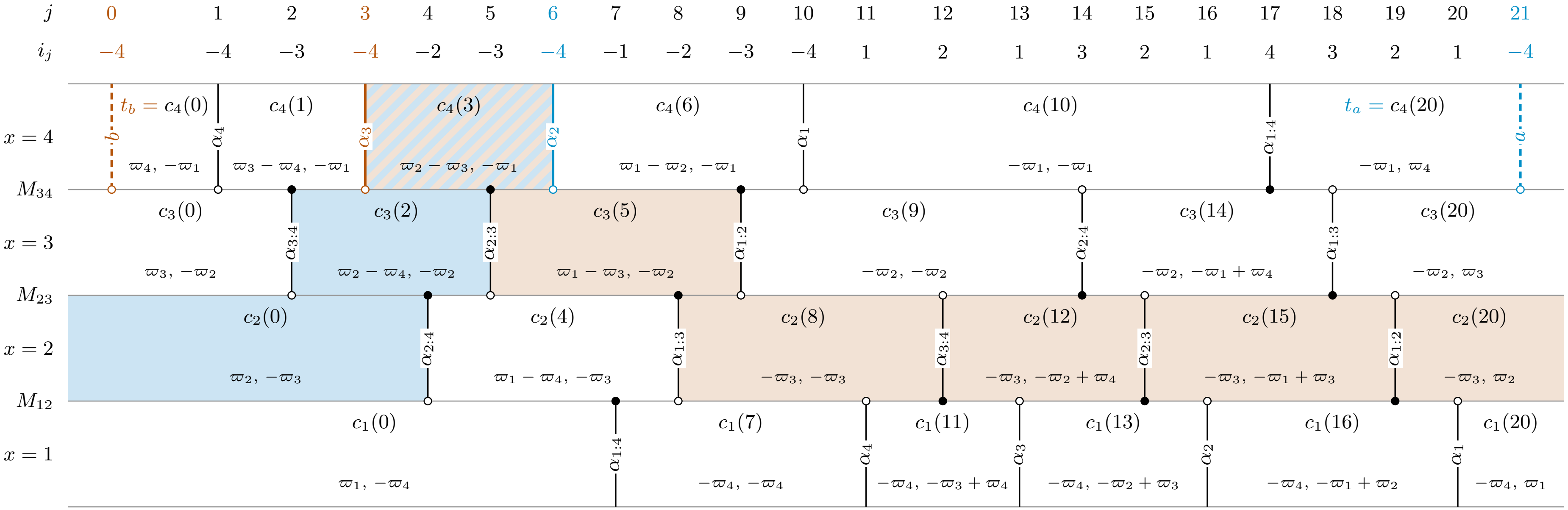
\begin{figure}[p]
      \centering
\begingroup
\definecolor{a4a}{cmyk}{0.94,0.11,0,0.15}
\definecolor{a4b}{RGB}{180,83,9}
\begin{tikzpicture}[x=0.977cm,y=1.65cm]
\tikzset{every node/.style={font=\small}}
\path[use as bounding box] (-1.05,.85) rectangle (23.75,5.95);
\fill[a4a!17] (-0.2,2) rectangle (5.55,3);
\fill[a4b!17] (9.55,2) rectangle (13.775,3);
\fill[a4b!17] (13.775,2) rectangle (17,3);
\fill[a4b!17] (17,2) rectangle (21,3);
\fill[a4b!17] (21,2) rectangle (23.7,3);
\fill[a4a!17] (3.375,3) rectangle (6.55,4);
\fill[a4b!17] (6.55,3) rectangle (10.55,4);
\begin{scope}\clip (4.55,4) rectangle (7.55,5);
\fill[a4a!17] (4.55,4) rectangle (7.55,5);
\foreach \s in {2.56,2.86,...,7.55} \fill[a4b!17] (\s,4) -- ({\s+0.15},4) -- ({\s+0.15+1.689},5) -- ({\s+1.689},5) -- cycle;
\end{scope}
\draw[black!40,line width=.5pt] (-0.2,1)--(23.7,1);
\draw[black!40,line width=.5pt] (-0.2,2)--(23.7,2);
\draw[black!40,line width=.5pt] (-0.2,3)--(23.7,3);
\draw[black!40,line width=.5pt] (-0.2,4)--(23.7,4);
\draw[black!40,line width=.5pt] (-0.2,5)--(23.7,5);
\node[anchor=east] at (-0.3,1.5) {$x=1$};
\node[anchor=east] at (-0.3,2.5) {$x=2$};
\node[anchor=east] at (-0.3,3.5) {$x=3$};
\node[anchor=east] at (-0.3,4.5) {$x=4$};
\node[anchor=east] at (-0.3,2) {$M_{12}$};
\node[anchor=east] at (-0.3,3) {$M_{23}$};
\node[anchor=east] at (-0.3,4) {$M_{34}$};
\node[anchor=east] at (-0.3,5.67) {$j$};
\node[anchor=east] at (-0.3,5.30) {$i_j$};
\draw[a4b,line width=1.1pt,densely dashed] (0.5,4)--(0.5,5);
\draw[draw=a4b,fill=white,line width=.5pt] (0.5,4) circle[radius=1.65pt];
\node[text=a4b] at (0.5,5.67) {$0$};
\node[text=a4b] at (0.5,5.30) {$-4$};
\node[rotate=90,fill=white,inner sep=.8pt,text=a4b] at (0.5,4.5) {$b$};
\draw[black,line width=0.65pt] (2.2,4)--(2.2,5);
\draw[draw=black,fill=white,line width=.5pt] (2.2,4) circle[radius=1.65pt];
\node[text=black] at (2.2,5.67) {$1$};
\node[text=black] at (2.2,5.30) {$-4$};
\node[rotate=90,fill=white,inner sep=.8pt,text=black] at (2.2,4.5) {$\alpha_4$};
\draw[black,line width=0.65pt] (3.375,3)--(3.375,4);
\draw[draw=black,fill=white,line width=.5pt] (3.375,3) circle[radius=1.65pt];
\draw[draw=black,fill=black,line width=.5pt] (3.375,4) circle[radius=1.65pt];
\node[text=black] at (3.375,5.67) {$2$};
\node[text=black] at (3.375,5.30) {$-3$};
\node[rotate=90,fill=white,inner sep=.8pt,text=black] at (3.375,3.5) {$\alpha_{3:4}$};
\draw[a4b,line width=1.1pt] (4.55,4)--(4.55,5);
\draw[draw=a4b,fill=white,line width=.5pt] (4.55,4) circle[radius=1.65pt];
\node[text=a4b] at (4.55,5.67) {$3$};
\node[text=a4b] at (4.55,5.30) {$-4$};
\node[rotate=90,fill=white,inner sep=.8pt,text=a4b] at (4.55,4.5) {$\alpha_3$};
\draw[black,line width=0.65pt] (5.55,2)--(5.55,3);
\draw[draw=black,fill=white,line width=.5pt] (5.55,2) circle[radius=1.65pt];
\draw[draw=black,fill=black,line width=.5pt] (5.55,3) circle[radius=1.65pt];
\node[text=black] at (5.55,5.67) {$4$};
\node[text=black] at (5.55,5.30) {$-2$};
\node[rotate=90,fill=white,inner sep=.8pt,text=black] at (5.55,2.5) {$\alpha_{2:4}$};
\draw[black,line width=0.65pt] (6.55,3)--(6.55,4);
\draw[draw=black,fill=white,line width=.5pt] (6.55,3) circle[radius=1.65pt];
\draw[draw=black,fill=black,line width=.5pt] (6.55,4) circle[radius=1.65pt];
\node[text=black] at (6.55,5.67) {$5$};
\node[text=black] at (6.55,5.30) {$-3$};
\node[rotate=90,fill=white,inner sep=.8pt,text=black] at (6.55,3.5) {$\alpha_{2:3}$};
\draw[a4a,line width=1.1pt] (7.55,4)--(7.55,5);
\draw[draw=a4a,fill=white,line width=.5pt] (7.55,4) circle[radius=1.65pt];
\node[text=a4a] at (7.55,5.67) {$6$};
\node[text=a4a] at (7.55,5.30) {$-4$};
\node[rotate=90,fill=white,inner sep=.8pt,text=a4a] at (7.55,4.5) {$\alpha_2$};
\draw[black,line width=0.65pt] (8.55,1)--(8.55,2);
\draw[draw=black,fill=black,line width=.5pt] (8.55,2) circle[radius=1.65pt];
\node[text=black] at (8.55,5.67) {$7$};
\node[text=black] at (8.55,5.30) {$-1$};
\node[rotate=90,fill=white,inner sep=.8pt,text=black] at (8.55,1.5) {$\alpha_{1:4}$};
\draw[black,line width=0.65pt] (9.55,2)--(9.55,3);
\draw[draw=black,fill=white,line width=.5pt] (9.55,2) circle[radius=1.65pt];
\draw[draw=black,fill=black,line width=.5pt] (9.55,3) circle[radius=1.65pt];
\node[text=black] at (9.55,5.67) {$8$};
\node[text=black] at (9.55,5.30) {$-2$};
\node[rotate=90,fill=white,inner sep=.8pt,text=black] at (9.55,2.5) {$\alpha_{1:3}$};
\draw[black,line width=0.65pt] (10.55,3)--(10.55,4);
\draw[draw=black,fill=white,line width=.5pt] (10.55,3) circle[radius=1.65pt];
\draw[draw=black,fill=black,line width=.5pt] (10.55,4) circle[radius=1.65pt];
\node[text=black] at (10.55,5.67) {$9$};
\node[text=black] at (10.55,5.30) {$-3$};
\node[rotate=90,fill=white,inner sep=.8pt,text=black] at (10.55,3.5) {$\alpha_{1:2}$};
\draw[black,line width=0.65pt] (11.55,4)--(11.55,5);
\draw[draw=black,fill=white,line width=.5pt] (11.55,4) circle[radius=1.65pt];
\node[text=black] at (11.55,5.67) {$10$};
\node[text=black] at (11.55,5.30) {$-4$};
\node[rotate=90,fill=white,inner sep=.8pt,text=black] at (11.55,4.5) {$\alpha_1$};
\draw[black,line width=0.65pt] (12.55,1)--(12.55,2);
\draw[draw=black,fill=white,line width=.5pt] (12.55,2) circle[radius=1.65pt];
\node[text=black] at (12.55,5.67) {$11$};
\node[text=black] at (12.55,5.30) {$1$};
\node[rotate=90,fill=white,inner sep=.8pt,text=black] at (12.55,1.5) {$\alpha_4$};
\draw[black,line width=0.65pt] (13.775,2)--(13.775,3);
\draw[draw=black,fill=black,line width=.5pt] (13.775,2) circle[radius=1.65pt];
\draw[draw=black,fill=white,line width=.5pt] (13.775,3) circle[radius=1.65pt];
\node[text=black] at (13.775,5.67) {$12$};
\node[text=black] at (13.775,5.30) {$2$};
\node[rotate=90,fill=white,inner sep=.8pt,text=black] at (13.775,2.5) {$\alpha_{3:4}$};
\draw[black,line width=0.65pt] (15,1)--(15,2);
\draw[draw=black,fill=white,line width=.5pt] (15,2) circle[radius=1.65pt];
\node[text=black] at (15,5.67) {$13$};
\node[text=black] at (15,5.30) {$1$};
\node[rotate=90,fill=white,inner sep=.8pt,text=black] at (15,1.5) {$\alpha_3$};
\draw[black,line width=0.65pt] (16,3)--(16,4);
\draw[draw=black,fill=black,line width=.5pt] (16,3) circle[radius=1.65pt];
\draw[draw=black,fill=white,line width=.5pt] (16,4) circle[radius=1.65pt];
\node[text=black] at (16,5.67) {$14$};
\node[text=black] at (16,5.30) {$3$};
\node[rotate=90,fill=white,inner sep=.8pt,text=black] at (16,3.5) {$\alpha_{2:4}$};
\draw[black,line width=0.65pt] (17,2)--(17,3);
\draw[draw=black,fill=black,line width=.5pt] (17,2) circle[radius=1.65pt];
\draw[draw=black,fill=white,line width=.5pt] (17,3) circle[radius=1.65pt];
\node[text=black] at (17,5.67) {$15$};
\node[text=black] at (17,5.30) {$2$};
\node[rotate=90,fill=white,inner sep=.8pt,text=black] at (17,2.5) {$\alpha_{2:3}$};
\draw[black,line width=0.65pt] (18,1)--(18,2);
\draw[draw=black,fill=white,line width=.5pt] (18,2) circle[radius=1.65pt];
\node[text=black] at (18,5.67) {$16$};
\node[text=black] at (18,5.30) {$1$};
\node[rotate=90,fill=white,inner sep=.8pt,text=black] at (18,1.5) {$\alpha_2$};
\draw[black,line width=0.65pt] (19,4)--(19,5);
\draw[draw=black,fill=black,line width=.5pt] (19,4) circle[radius=1.65pt];
\node[text=black] at (19,5.67) {$17$};
\node[text=black] at (19,5.30) {$4$};
\node[rotate=90,fill=white,inner sep=.8pt,text=black] at (19,4.5) {$\alpha_{1:4}$};
\draw[black,line width=0.65pt] (20,3)--(20,4);
\draw[draw=black,fill=black,line width=.5pt] (20,3) circle[radius=1.65pt];
\draw[draw=black,fill=white,line width=.5pt] (20,4) circle[radius=1.65pt];
\node[text=black] at (20,5.67) {$18$};
\node[text=black] at (20,5.30) {$3$};
\node[rotate=90,fill=white,inner sep=.8pt,text=black] at (20,3.5) {$\alpha_{1:3}$};
\draw[black,line width=0.65pt] (21,2)--(21,3);
\draw[draw=black,fill=black,line width=.5pt] (21,2) circle[radius=1.65pt];
\draw[draw=black,fill=white,line width=.5pt] (21,3) circle[radius=1.65pt];
\node[text=black] at (21,5.67) {$19$};
\node[text=black] at (21,5.30) {$2$};
\node[rotate=90,fill=white,inner sep=.8pt,text=black] at (21,2.5) {$\alpha_{1:2}$};
\draw[black,line width=0.65pt] (22,1)--(22,2);
\draw[draw=black,fill=white,line width=.5pt] (22,2) circle[radius=1.65pt];
\node[text=black] at (22,5.67) {$20$};
\node[text=black] at (22,5.30) {$1$};
\node[rotate=90,fill=white,inner sep=.8pt,text=black] at (22,1.5) {$\alpha_1$};
\draw[a4a,line width=1.1pt,densely dashed] (23,4)--(23,5);
\draw[draw=a4a,fill=white,line width=.5pt] (23,4) circle[radius=1.65pt];
\node[text=a4a] at (23,5.67) {$21$};
\node[text=a4a] at (23,5.30) {$-4$};
\node[rotate=90,fill=white,inner sep=.8pt,text=a4a] at (23,4.5) {$a$};
\node[inner sep=.2pt] at (4.7,1.79) {$c_1(0)$};
\node[inner sep=.2pt,font=\scriptsize] at (4.7,1.22) {$\varpi_1,\,-\varpi_4$};
\node[inner sep=.2pt] at (10.55,1.79) {$c_1(7)$};
\node[inner sep=.2pt,font=\scriptsize] at (10.55,1.22) {$-\varpi_4,\,-\varpi_4$};
\node[inner sep=.2pt] at (13.775,1.79) {$c_1(11)$};
\node[inner sep=.2pt,font=\scriptsize] at (13.775,1.22) {$-\varpi_4,\,-\varpi_3+\varpi_4$};
\node[inner sep=.2pt] at (16.5,1.79) {$c_1(13)$};
\node[inner sep=.2pt,font=\scriptsize] at (16.5,1.22) {$-\varpi_4,\,-\varpi_2+\varpi_3$};
\node[inner sep=.2pt] at (20,1.79) {$c_1(16)$};
\node[inner sep=.2pt,font=\scriptsize] at (20,1.22) {$-\varpi_4,\,-\varpi_1+\varpi_2$};
\node[inner sep=.2pt] at (22.85,1.79) {$c_1(20)$};
\node[inner sep=.2pt,font=\scriptsize] at (22.85,1.22) {$-\varpi_4,\,\varpi_1$};
\node[inner sep=.2pt] at (2.964,2.79) {$c_2(0)$};
\node[inner sep=.2pt,font=\scriptsize] at (2.964,2.22) {$\varpi_2,\,-\varpi_3$};
\node[inner sep=.2pt] at (7.55,2.79) {$c_2(4)$};
\node[inner sep=.2pt,font=\scriptsize] at (7.55,2.22) {$\varpi_1-\varpi_4,\,-\varpi_3$};
\node[inner sep=.2pt] at (11.55,2.79) {$c_2(8)$};
\node[inner sep=.2pt,font=\scriptsize] at (11.55,2.22) {$-\varpi_3,\,-\varpi_3$};
\node[inner sep=.2pt] at (15.5,2.79) {$c_2(12)$};
\node[inner sep=.2pt,font=\scriptsize] at (15.5,2.22) {$-\varpi_3,\,-\varpi_2+\varpi_4$};
\node[inner sep=.2pt] at (19,2.79) {$c_2(15)$};
\node[inner sep=.2pt,font=\scriptsize] at (19,2.22) {$-\varpi_3,\,-\varpi_1+\varpi_3$};
\node[inner sep=.2pt] at (22.35,2.79) {$c_2(20)$};
\node[inner sep=.2pt,font=\scriptsize] at (22.35,2.22) {$-\varpi_3,\,\varpi_2$};
\node[inner sep=.2pt] at (1.605,3.79) {$c_3(0)$};
\node[inner sep=.2pt,font=\scriptsize] at (1.605,3.22) {$\varpi_3,\,-\varpi_2$};
\node[inner sep=.2pt] at (5.05,3.79) {$c_3(2)$};
\node[inner sep=.2pt,font=\scriptsize] at (5.05,3.22) {$\varpi_2-\varpi_4,\,-\varpi_2$};
\node[inner sep=.2pt] at (8.55,3.79) {$c_3(5)$};
\node[inner sep=.2pt,font=\scriptsize] at (8.55,3.22) {$\varpi_1-\varpi_3,\,-\varpi_2$};
\node[inner sep=.2pt] at (13.163,3.79) {$c_3(9)$};
\node[inner sep=.2pt,font=\scriptsize] at (13.163,3.22) {$-\varpi_2,\,-\varpi_2$};
\node[inner sep=.2pt] at (18,3.79) {$c_3(14)$};
\node[inner sep=.2pt,font=\scriptsize] at (18,3.22) {$-\varpi_2,\,-\varpi_1+\varpi_4$};
\node[inner sep=.2pt] at (21.85,3.79) {$c_3(20)$};
\node[inner sep=.2pt,font=\scriptsize] at (21.85,3.22) {$-\varpi_2,\,\varpi_3$};
\node[inner sep=.2pt] at (1.35,4.79) {$\textcolor{a4b}{t_b}\mathrel{\textcolor{a4b}{=}}c_4(0)$};
\node[inner sep=.2pt,font=\scriptsize] at (1.35,4.22) {$\varpi_4,\,-\varpi_1$};
\node[inner sep=.2pt] at (3.375,4.79) {$c_4(1)$};
\node[inner sep=.2pt,font=\scriptsize] at (3.375,4.22) {$\varpi_3-\varpi_4,\,-\varpi_1$};
\node[inner sep=.2pt] at (6.05,4.79) {$c_4(3)$};
\node[inner sep=.2pt,font=\scriptsize] at (6.05,4.22) {$\varpi_2-\varpi_3,\,-\varpi_1$};
\node[inner sep=.2pt] at (9.55,4.79) {$c_4(6)$};
\node[inner sep=.2pt,font=\scriptsize] at (9.55,4.22) {$\varpi_1-\varpi_2,\,-\varpi_1$};
\node[inner sep=.2pt] at (15.5,4.79) {$c_4(10)$};
\node[inner sep=.2pt,font=\scriptsize] at (15.5,4.22) {$-\varpi_1,\,-\varpi_1$};
\node[inner sep=.2pt] at (21,4.79) {$\textcolor{a4a}{t_a}\mathrel{\textcolor{a4a}{=}}c_4(20)$};
\node[inner sep=.2pt,font=\scriptsize] at (21,4.22) {$-\varpi_1,\,\varpi_4$};
\end{tikzpicture}\par\medskip
\caption[The mixed-side $SL_5$ word seed]{The word $\bfi$ and the extended word $\bfi^{\gamma,\chi}=(\textcolor{a4b}{-4},\bfi,\textcolor{a4a}{-4})$ of \cref{ex: A4 mixed seed}. The vertical segment at position $j$ represents the letter $i_j$ at level $x=|i_j|$ and, for $j\in[1,20]$, is labeled by its root, with $\alpha_{x:y}:=\alpha_x+\cdots+\alpha_y$; below each chamber name are its row and column weights $\lambda^\rr,\lambda^\cc$, in this order. A chamber is named $c_x(z)$ with $z$ its first slot, and $z\in\{0,20\}$ for the end chambers. On the horizontal line labeled $M_{xy}$ bullets and circles depict the values $\varphi_{xy}(j)=1$ and $\varphi_{xy}(j)=-1$, respectively. \textcolor{a4a}{Cyan} identifies the data of $(a,\sigma)$ and \textcolor{a4b}{orange} those of $(b,\tau)$: the inversion letters $i_6$ and $i_3$, the thawed chambers $t_a=c_4(20)$ and $t_b=c_4(0)$, and the virtual letters (dashed) at the positions $21$ and $0$. The chambers with $e_a=1$ are shaded cyan, and those with $e_b=1$ orange; the chamber $c_4(3)$, striped in both colors, has both, so its minor acquires the factor $\Delta_a\Delta_b$.}
\label{fig: A4 word seed}
\endgroup
    \end{figure}
  \end{landscape}
}

  \emph{Monomial factors.}
  The exponents are $e_a(k)=[\lambda^\rr_k(\alpha_2^\vee)]_+$ and $e_b(k)=[-\lambda^\rr_k(\alpha_3^\vee)]_+$.
  Their non-zero values are all $1$, at the chambers
  \[
    c_2(0),\ c_3(2),\ c_4(3)\quad\text{for }e_a,
    \qquad
    c_4(3),\ c_3(5),\ c_2(8),\ c_2(12),\ c_2(15),\ c_2(20)\quad\text{for }e_b.
  \]
  At $c_4(3)$, where $\lambda^\rr=\varpi_2-\varpi_3$, both occur and hence $\Phi_\chi(c_4(3);\bfi)=\Delta(c_4(3);\bfi)\Delta_a\Delta_b$.
  At the frozen special chambers we have:
  \[
    \Phi_\chi(c_2(0);\bfi)=\Delta(c_2(0);\bfi)\Delta_a,\qquad \Phi_\chi(c_2(20);\bfi)=\Delta(c_2(20);\bfi)\Delta_b.
  \]
  \emph{Exchange matrix.}
  The inversion letters are $i_6=-4$ for $a$ and $i_3=-4$ for $b$, so $\bd_a=\bone_{c_4(3)}-\bone_{c_4(6)}$ and~$\bd_b=\bone_{c_4(1)}-\bone_{c_4(3)}$.
  The chamber $c_4(3)$ next to both inversion letters lies in the support of $e_a$ and of~$e_b$, and the interaction matrix is
  \[
    \intM_{t_bt_a}=-\big(e_b(c_4(3))-e_b(c_4(6))\big)=-1,\qquad
    \intM_{t_at_b}=-\big(e_a(c_4(1))-e_a(c_4(3))\big)=1,
  \]
  in accordance with \cref{lem: E}, as $3<6$ and $a_{32}=a_{23}=-1$.
  The two new columns are
  \[
    \begin{array}{c|cc}
      &t_a=c_4(20)&t_b=c_4(0)\\\hline
      \tB(\bfi^{\gamma,\chi})_\mcI&\bone_{c_4(10)}-\bone_{c_3(14)}&\bone_{c_4(1)}\\
      \dipMat_{\gamma,\chi}(\bfi)&\bone_{c_4(3)}-\bone_{c_4(6)}&\bone_{c_4(1)}-\bone_{c_4(3)}\\
      \intM_{\gamma,\chi}(\bfi)&-\bone_{t_b}&\bone_{t_a}\\\hline
      \tB_\chi(\bfi)&\quad\bone_{c_4(3)}-\bone_{c_4(6)}+\bone_{c_4(10)}-\bone_{c_3(14)}-\bone_{t_b}\qquad
      &2\,\bone_{c_4(1)}-\bone_{c_4(3)}+\bone_{t_a}
    \end{array}
  \]
  So the interaction matrix can be non-zero already in simply laced type.

  \emph{From $\Phi$ to $x$.}
  We write $\Delta_{I_{\rr},I_{\cc}}$ for the minor with increasing row set $I_{\rr}$ and column set $I_{\cc}$, omitting braces and commas in these sets:
  \[
    \Delta_a=\Delta_{2345,1234},\quad \nabla_a=\Delta_{1345,1234},\qquad
    \Delta_b=\Delta_{1234,2345},\quad \nabla_b=\Delta_{1235,2345}.
  \]
  The inverse map $h_\chi^{-1}$ subtracts $\nabla_a/\Delta_a$ times row $3$ from row $2$, and $\nabla_b/\Delta_b$ times row $3$ from row $4$.
  Since~$\Delta(c_4(3);\bfi)=\Delta_{1245,2345}$ and $\Delta_a,\Delta_b$ are invariant, multilinearity gives the polynomial
  \[
    x_{c_4(3)}=\Delta_a\Delta_b\Delta_{1245,2345}-\nabla_a\Delta_b\Delta_{1345,2345}-\Delta_a\nabla_b^2,
  \]
  the term involving both row replacements having two equal rows.
  At the thawed chambers $x_{t_a}=\Delta_a$ and~$x_{t_b}=\Delta_b$; at the other special chambers $x_{c_2(0)}=\mcF_a$ and $x_{c_2(20)}=\mcF_b$.
  The remaining frozen variables are the minors of $c_1(0)$, $c_3(0)$, $c_3(20)$, $c_1(20)$.
\end{example}

\subsection{Symmetries}
The transposition exchanges row and column arrows, and the automorphism $U\mapsto U^\iT$ exchanges the two sides.
Recall the arrows $\bar a$ and the side function $\overline\chi$ of $\gamma^{-1}$ (\cref{sec: arrows,def: h chi}).

\begin{proposition}
  \label{prop: symmetries}
  \begin{enumerate}[(a)]
    \item Under $k\mapsto k^T$, the special chambers, inversion letters, exponents and virtual letters of the pairs $(a,\rho)$ for $\gamma$ in $\bfi$ become those of the pairs $(a,\rho)$ for $\gamma^T$ in $\bfi^T$, and $(\bfi^{\gamma,\chi})^T=(\bfi^T)^{\gamma^T,\chi}$ up to translation.
      The matrix $\tB_{\gamma^T,\chi}(\bfi^T)$ is obtained from $\tB_{\gamma,\chi}(\bfi)$ by relabeling rows and columns, and
      \[
        \Phi_{\gamma^T,\chi}(k^T;\bfi^T)=\Phi_{\gamma,\chi}(k;\bfi)^T,
        \qquad
        x_{\gamma^T,\chi}(k^T;\bfi^T)=x_{\gamma,\chi}(k;\bfi)^T .
      \]
    \item Under $k\mapsto k^\iT$, the special chambers, inversion letters, exponents and virtual letters of the pairs $(a,\rho)$ for $\gamma$ in $\bfi$ become those of the pairs $(\bar a,\overline\rho)$ for $\gamma^{-1}$ in $\bfi^\iT$, and $(\bfi^{\gamma,\chi})^\iT=(\bfi^\iT)^{\gamma^{-1},\overline\chi}$ up to translation.
      The matrix $\tB_{\gamma^{-1},\overline\chi}(\bfi^\iT)$ is obtained from $-\tB_{\gamma,\chi}(\bfi)$ by relabeling rows and columns, and
      \[
        \Phi_{\gamma^{-1},\overline\chi}(k^\iT;\bfi^\iT)=\Phi_{\gamma,\chi}(k;\bfi)^\iT,
        \qquad
        x_{\gamma^{-1},\overline\chi}(k^\iT;\bfi^\iT)=x_{\gamma,\chi}(k;\bfi)^\iT .
      \]
  \end{enumerate}
\end{proposition}
\begin{proof}
  We prove (b) first, since the proof of (a) is analogous and slightly simpler.

  (b) Let $a:\alpha_i\to\alpha_j$ be a row arrow, so that $\bar a:\alpha_j\to\alpha_i$ is a row arrow of $\gamma^{-1}$.
  By the definition of special chambers and \cref{sec: symmetries}, the chambers $t^\tau_{\bar a}$ and $t^\sigma_{\bar a}$ of $\bfi^\iT$ are $(t^\sigma_a)^\iT=c_{i^*}(L)^\iT=c_i(0)$, and~$(t^\tau_a)^\iT=c_j(0)^\iT=c_{j^*}(L)$; the virtual letter $-i^*$ at the right end becomes the letter $-i$ at the left end, and $-j$ at the left end becomes $-j^*$ at the right end, which are the virtual letters of $(\bar a,\tau)$ and $(\bar a,\sigma)$.
  The roots satisfy $\beta^\rho_a=\beta^{\overline\rho}_{\bar a}$, so the inversion letters correspond by \cref{lem: star}(b), with the same signs.
  By the same lemma the weights of $k^\iT$ are the opposites of those of $k$, so by \cref{def: shading} $e^{\overline\rho}_{\bar a}(k^\iT)=e^\rho_a(k)$ for every chamber $k$: for instance $e^\tau_{\bar a}(k^\iT)=[\lambda^\rr_k(\alpha_j^\vee)]_+=e^\sigma_a(k)$.
  Column arrows are treated in the same way.

  It follows that $(\bfi^{\gamma,\chi})^\iT=(\bfi^\iT)^{\gamma^{-1},\overline\chi}$ up to translation, compatibly with the identifications of chambers, so $\tB\big((\bfi^\iT)^{\gamma^{-1},\overline\chi}\big)_\mcI$ is $-\tB(\bfi^{\gamma,\chi})_\mcI$ relabeled, by \cref{lem: star}(a).
  An inversion letter $i_{p_0}$, at the level $x$, becomes a letter with the same sign which separates $c_x(p_0)^\iT$ from $c_x(p_0-1)^\iT$, in this order; so the dipole matrices are opposite, and, the exponents being the same, so are the interaction matrices.
  Putting everything together, we obtain that $\tB_{\gamma^{-1},\overline\chi}(\bfi^\iT)$ is $-\tB_{\gamma,\chi}(\bfi)$ relabeled.
  The claim on $\Phi$ follows from \eqref{eq: Phi}, \cref{lem: star}(b) and \eqref{eq: iota arrows}.
  In fact,
  \[
    \Phi_{\gamma^{-1},\overline\chi}(k^\iT;\bfi^\iT)
    =\Delta(k^\iT;\bfi^\iT)\prod_a\big(\Delta^{\overline\chi(\bar a)}_{\bar a}\big)^{e^{\overline\chi(\bar a)}_{\bar a}(k^\iT)}
    =\Delta(k;\bfi)^\iT\prod_a\big((\Delta^{\chi(a)}_a)^\iT\big)^{e^{\chi(a)}_a(k)}
    =\Phi_{\gamma,\chi}(k;\bfi)^\iT ,
  \]
  and, since $h_{\gamma^{-1},\overline\chi}\circ\iota T=\iota T\circ h_{\gamma,\chi}$ by \eqref{eq: h symmetries},
  \[
    x_{\gamma^{-1},\overline\chi}(k^\iT;\bfi^\iT)
    =\Phi_{\gamma,\chi}(k;\bfi)\circ\iota T\circ h_{\gamma^{-1},\overline\chi}^{-1}
    =\Phi_{\gamma,\chi}(k;\bfi)\circ h_{\gamma,\chi}^{-1}\circ\iota T
    =x_{\gamma,\chi}(k;\bfi)^\iT .
  \]
  (a) This is proved in the same way, with \eqref{eq: iota minors} and the table of \cref{sec: arrows} instead of \eqref{eq: iota arrows}; now an inversion letter changes its sign and the two chambers it separates are exchanged, so the dipole and interaction matrices are preserved.
  For the constant side function $\chi=\sigma$, this recovers \cite[Lemma~3.9(b),(c)]{ES}.
\end{proof}

In particular, the dipoles and exponent vectors of $\gamma^{-1}$, $\overline\chi$ in $\bfi^\iT$ are $\bd_{\bar a}=-\bd_a$ and $\be_{\bar a}=\be_a$, up to relabeling, and the matrix $\expM$ is the same.

\begin{proposition}
  \label{prop: model regular}
  The elements of $\bx_\chi(\bfi)$ are algebraically independent generators of $\bbC(\mcG)$ and are regular functions on $\mcG$.
\end{proposition}
\begin{proof}
  Regularity is \cref{lem: h chi}(f).
  The functions $x_k\circ h_\chi=\Phi_\chi(k;\bfi)$ are obtained from the algebraically independent generators $\Delta(\ell;\bfi)$ by the monomial transformation $\expM$, which is invertible over $\bbZ$; so they are algebraically independent generators of $\bbC(\mcG)$, and so are the $x_k$, as $h_\chi$ is birational (\cref{lem: h chi}(d)).
\end{proof}

\subsection{The compatibility identity}
For an arrow $a$, let $\bfi^{a}$ be the word obtained by adding the virtual letter of $(a,\chi(a))$ to $\bfi$, at the position $0$ or $L+1$; identify the chamber $c_x(z)$ of $\bfi$, $z\in[0,L]$, with the chamber $c_x(z)$ of $\bfi^{a}$, and let $\hat t_a$ be the end chamber of $\bfi^{a}$ beyond the virtual letter, at its level.
The \newword{virtual column} $\bv_a$ is the vector obtained from the column of $t_a$ in $\tB(\bfi^{a})$ by removing its entry at $\hat t_a$ and adding it to its entry at $t_a$; thus $\bv_a$ becomes a vector on $\mcI$ (the length of a column in $\tB(\bfi^a)$ is the number of chambers, that is $|\mcI|+1$, as the chamber $\hat t_a$ is added).
By \cref{lem: star}(a) and \cref{prop: symmetries}, the virtual columns of $\gamma^T$, $\chi$ in $(\bfi^T)^a$ are the $\bv_a$, and those of $\gamma^{-1}$, $\overline\chi$ in $(\bfi^\iT)^a$ are $\bv_{\bar a}=-\bv_a$, up to relabeling.

\begin{lemma}
  \label{lem: virtual column}
  For every arrow $a$, the column of $t_a$ in $\tB(\bfi^{\gamma,\chi})_\mcI$ is $\bv_a-\bv_a(t_a)\bone_{t_a}$.
\end{lemma}
\begin{proof}
  Let $x$ be the level of $t_a$; we treat the case where the virtual letter of $a$ is at the left end, the other one being symmetric.
  By \eqref{eq: B entries}, the entries at level $x$ of the column of $t_a$ come only from the two letters bounding $t_a$, which are the virtual letter of $a$ and the first letter of $\bfi$ at the level $x$ in both~$\bfi^{a}$ and $\bfi^{\gamma,\chi}$, as in the latter the other contributions depend on different arrows and so are associated to different levels; the entry at $\hat t_a$ is moved to $t_a$ in $\bv_a$, and the entry at $t_a$ vanishes in $\tB(\bfi^{\gamma,\chi})$.
  Again by \eqref{eq: B entries}, an entry at a level $y\neq x$ comes from a pair $p<p'$ consecutive in $M_{yx}$ with $p$ a slot of $t_a$, so $p'$ is at most the position of the first letter of $\bfi$ at the level $x$.
  The two words differ in these pairs only if $\bfi^{\gamma,\chi}$ has a virtual letter at the level $y$ at the left end, the one of an arrow $b$ say, and then $a_{xy}\neq0$ forces the virtual letters of $a$ and $b$ to have opposite signs, as the virtual letters at the same end with the same sign are at orthogonal levels.
  Let $\widehat p_a$ and $\widehat p_b$ be the positions of the two virtual letters in $\bfi^{\gamma,\chi}$.
  If $\widehat p_b<\widehat p_a$, the pairs with $p$ a slot of $t_a$ are the same in both words, with the same rows.
  If $\widehat p_a<\widehat p_b$, the pair of $\bfi^{a}$ formed by the virtual letter of~$a$ and the next element $p'$ of $M_{yx}$, with row $c_y(0)=t_b$, is replaced in $\bfi^{\gamma,\chi}$ by the pair $(\widehat p_a,\widehat p_b)$, whose row is not in $\mcI$, and the pair $(\widehat p_b,p')$, with row $t_b$; as $\varphi_{yx}(\widehat p_a)=\varphi_{yx}(\widehat p_b)$, the two signs being opposite, the entries at $t_b$ agree.
\end{proof}

For an arrow $a$ of $\gamma_\bullet$, \cref{def: shading} gives $e_a(k)=[\lambda^\bullet_k(\beta_a^\vee)]_+$ if$\chi(a)=\sigma$, and $e_a(k)=[-\lambda^\bullet_k(\beta_a^\vee)]_+$ if~$\chi(a)=\tau$, for every chamber $k$.
Let $\epsilon_a:=1$ if $\chi(a)=\sigma$ and $\epsilon_a:=-1$ if $\chi(a)=\tau$, and let $\bar\beta_a:=\beta^{\overline{\chi(a)}}_a$ be the root of the other side; so $\{\beta_a,\bar\beta_a\}=\{\alpha_i,\alpha_j\}$ for $a:\alpha_i\to\alpha_j$.

\begin{lemma}
  \label{lem: potentials}
  Let $a:\alpha_i\to\alpha_j$ be an arrow of $\gamma_\bullet$, $s\in(\mfh\wedge\mfh)^2$ and $\stdOm:=\stdOm(\bfi;s)$.
  Then $\lambda^\bullet_{\bd_a}=\beta_a$ and~$\lambda^\bullet_{\bv_a}=-\bar\beta_a$, the other weight of $\bd_a$ and $\bv_a$ vanishes, and for every chamber $k$
  \begin{align}
    \label{eq: dipole Omega}
    \bd_a^T\stdOm\,\bone_k&=d_i\,e_a(k)-\tfrac12\epsilon_a\Kil{\beta_a}{\lambda^\bullet_k}-(\beta_a\otimes\lambda^\bullet_k)(s_\bullet),\\
    \label{eq: virtual Omega}
    \bv_a^T\stdOm\,\bone_k&=-d_i\,\delta_{k,t_a}-\tfrac12\epsilon_a\Kil{\bar\beta_a}{\lambda^\bullet_k}+(\bar\beta_a\otimes\lambda^\bullet_k)(s_\bullet).
  \end{align}
\end{lemma}
\begin{proof}
  By \cref{lem: star}(b),(c) and \cref{prop: symmetries}, the statement for $a$ is equivalent to the same statement with $\gamma$, $\bfi$, $s$ replaced by $\gamma^T$, $\bfi^T$, $s^T$, and to the statement for $\bar a$ with $\gamma$, $\chi$, $\bfi$, $s$ replaced by $\gamma^{-1}$, $\overline\chi$, $\bfi^\iT$,~$-s$.
  Indeed, in the second case the vectors $\bd_a$, $\bv_a$, the matrix $\stdOm$, the weights $\lambda^\bullet_k$, the sign $\epsilon_a$ and $s_\bullet$ are replaced by their opposites, while $e_a$, $\beta_a$ and $\bar\beta_a$ do not change; the changes of signs cancel each other out and so \eqref{eq: dipole Omega} and \eqref{eq: virtual Omega} remain the same.
  So we may assume that $a:\alpha_i\to\alpha_j$ is a row arrow with~$\chi(a)=\sigma$: then~$t_a=c_{i^*}(L)$,~$\beta_a=\alpha_j$, $\bar\beta_a=\alpha_i$, $\epsilon_a=1$, $e_a(k)=[\lambda^\rr_k(\alpha_j^\vee)]_+$.
  Let $k$ be a chamber.

  \emph{The dipole.}
  The inversion letter $i_{p_a}$ is negative, at a level $y$; let $k_0:=c_y(p_a-1)$ and $k_1:=c_y(p_a)$, so that~$\bd_a=\bone_{k_0}-\bone_{k_1}$ and $\bd_a^T\stdOm\,\bone_k=\stdOm_{k_0k}-\stdOm_{k_1k}$.
  By \cref{lem: sign}, $\lambda^\cc_{k_0}-\lambda^\cc_{k_1}=0$ and $\lambda^\rr_{k_0}-\lambda^\rr_{k_1}=\alpha_j$; so the row and column weights of $\bd_a=\bone_{k_0}-\bone_{k_1}$ are $\alpha_j$ and zero respectively.
  This proves that $\lambda^\rr_{\bd_a}=\beta_a$.
  We use \eqref{eq: Omega split} to compute $\stdOm_{k_0k}-\stdOm_{k_1k}$: the terms involving $s_{\rr}$ give $-((\lambda^\rr_{k_0}-\lambda^\rr_{k_1})\otimes\lambda^\rr_k)(s_{\rr})=-(\alpha_j\otimes\lambda^\rr_k)(s_{\rr})$, while those involving $s_{\cc}$ give $-((\lambda^\cc_{k_0}-\lambda^\cc_{k_1})\otimes\lambda^\cc_k)=0$.
  For the first terms, write $\varsigma_0:=\varsigma(k_0,k)$ and $\varsigma_1:=\varsigma(k_1,k)$, so that $\varsigma_0-\varsigma_1=\frac12\Kil{\lambda_{k_0}^\cc-\lambda_{k_1}^\cc}{\lambda_k^\cc}-\frac12\Kil{\lambda_{k_0}^\rr-\lambda_{k_1}^\rr}{\lambda_k^\rr}=-\frac12\Kil{\alpha_j}{\lambda^\rr_k}$, and recall that $\varsigma(k',k)=0$ for every chamber $k'$ which has a common slot with $k$ (\cref{lem: BFZ omega}).
  We have three different cases depending on the slots of $k$: if all the slots of $k$ are $\le p_a-1$, then $k<k_1$, and either $k<k_0$ or $\varsigma_0=0$; thus, the first term is $-\varsigma_0+\varsigma_1=\frac12\Kil{\alpha_j}{\lambda^\rr_k}$.
  If all the slots of $k$ are $\ge p_a$, then $k_0<k$, and either $k_1<k$ or $\varsigma_1=0$; so, the first term is $\varsigma_0-\varsigma_1=-\frac12\Kil{\alpha_j}{\lambda^\rr_k}$.
  Otherwise, $k$ has slots $p_a-1$ and $p_a$, so it shares a slot both with~$k_0$ and $k_1$; hence the first term vanishes.
  By \cref{lem: sign}, $\lambda^\rr_k(\alpha_j^\vee)$ is $\ge0$, $\le0$ and $0$ in these three cases, so in all of them the first term is
  \[
    \tfrac12\big|\Kil{\alpha_j}{\lambda^\rr_k}\big|=\tfrac12d_i\,\big|\lambda^\rr_k(\alpha_j^\vee)\big|=d_i\,[\lambda^\rr_k(\alpha_j^\vee)]_+-\tfrac12\Kil{\alpha_j}{\lambda^\rr_k}=d_i\,e_a(k)-\tfrac12\Kil{\alpha_j}{\lambda^\rr_k}.
  \]
  Putting everything together, we obtain \eqref{eq: dipole Omega}:
  \[
    \stdOm_{k_0k}-\stdOm_{k_1k}=d_i\,e_a(k)-\tfrac12\Kil{\alpha_j}{\lambda^\rr_k}-(\alpha_j\otimes\lambda^\rr_k)(s_{\rr}).
  \]

  \emph{The virtual column.}
  Let $k$ be at the level $x$, and $z$ a slot of $k$.
  The word $\bfi^{a}$ is $\bfi$ followed by the letter~$-i^*$ at the position $L+1$, and $\hat t_a=c_{i^*}(L+1)$.
  Let $\bb'_{t_a}$ be the column of $t_a$ in $\tB(\bfi^{a})$; its entry at $\hat t_a$ is~$(\bb'_{t_a})_{\hat t_a}=-\varepsilon(i_{L+1})=-\varepsilon(-i^*)=1$ by \eqref{eq: B entries}, so $\bv_a$ is the restriction of $\bb'_{t_a}$ to $\mcI$ plus $\bone_{t_a}$ by \cref{def: model seed}.
  No letter of $\bfi$ at the level $i^*$ lies to the right of a slot of $t_a$, so moving the entry of $\hat t_a$ to $t_a$ changes no~$g_{<p}$,~$p$ a position of $\bfi$; hence $\mcP_{\bv_a}$ is the restriction to $[0,L]$ of the potential of $\bb'_{t_a}$ with respect to $\bfi^{a}$, which by \cref{lem: column potential} is $-\alpha_{i^*}$ at the slots of $t_a$ and $0$ at the other slots.
  So $\Kil{\mcP_{\bv_a}(z)}{\varpi_x}=-d_i\,\delta_{k,t_a}$.
  The chambers of $\bfi$ have the same weights in $\bfi$ and in $\bfi^{a}$, and the weights of $\hat t_a$ in $\bfi^{a}$ are $w_0s_{i^*}\varpi_{i^*}=-\varpi_i+\alpha_i$ and $\varpi_{i^*}$, while those of $t_a$ are $-\varpi_i$ and $\varpi_{i^*}$.
  By \eqref{eq: homogeneity} for the word $\bfi^{a}$, both weights of $\bb'_{t_a}$ vanish, so the row weight of $\bv_a$ is $-(-\varpi_i+\alpha_i)+(-\varpi_i)=-\alpha_i$ and its column weight is $-\varpi_{i^*}+\varpi_{i^*}=0$.
  By \eqref{eq: potential} we obtain \eqref{eq: virtual Omega}:
  \[
    \bv_a^T\stdOm\,\bone_k=-d_i\,\delta_{k,t_a}-\tfrac12\Kil{\alpha_i}{\lambda^\rr_k}+(\alpha_i\otimes\lambda^\rr_k)(s_{\rr}).
  \]
\end{proof}

\begin{lemma}
  \label{lem: exponent identity}
  Let $b$ be an arrow.
  Then $\be_b^T\bb_\ell=\bd_b(\ell)$ for every $\bfi$-exchangeable chamber $\ell$, and $\be_b^T\bv_a=\bd_b(t_a)$ for every arrow $a\neq b$.
\end{lemma}
\begin{proof}
  Let $\zeroOm:=\stdOm(\bfi;0)$, and let $b:\alpha_{i(b)}\to\alpha_{j(b)}$ be an arrow of $\gamma_\bullet$.
  By \eqref{eq: dipole Omega} for $s=0$, we have~$d_{i(b)}\,\be_b^T=\bd_b^T\zeroOm+\tfrac12\epsilon_b(\Kil{\beta_b}{\lambda^\bullet_k})_{k\in\mcI}$; so for every vector $\bg$, by the skew-symmetry of $\zeroOm$,
  \begin{equation}
    \label{eq: exponent via Omega}
    d_{i(b)}\,\be_b^T\bg=-\bg^T\zeroOm\bd_b+\tfrac12\epsilon_b\Kil{\beta_b}{\lambda^\bullet_\bg}.
  \end{equation}
  For $\bg=\bb_\ell$, with $\ell$ at the level $x$, \cref{prop: BFZ matrix} and \eqref{eq: homogeneity} give $d_{i(b)}\,\be_b^T\bb_\ell=d_x\bd_b(\ell).$
  If $\bd_b(\ell)\neq0$, then $\ell$ is at the level $x$ of the inversion letter of $b$, whose root $\beta_b$ is conjugate to $\alpha_x$, so $d_x=d_{i(b)}$.
  For~$\chi(b)=\sigma$, this is \cite[Lemma~3.12]{ES}.
  For $\bg=\bv_a$ with $a$ also an arrow of $\gamma_\bullet$, \cref{lem: potentials} gives $\lambda^\bullet_{\bd_b}=\beta_b$ and~$\lambda^\bullet_{\bv_a}=-\bar\beta_a$, so \eqref{eq: virtual Omega} for $s=0$ and \eqref{eq: exponent via Omega} give
  \[
    d_{i(b)}\,\be_b^T\bv_a=d_{i(a)}\bd_b(t_a)+\tfrac12(\epsilon_a-\epsilon_b)\Kil{\bar\beta_a}{\beta_b}.
  \]
  For $a$ an arrow of the other BD map the last term is absent, as the weights of $\bd_b$ and $\bv_a$ which enter vanish by \cref{lem: potentials}.
  The last term also vanishes if $\chi(a)=\chi(b)$.
  If $\chi(a)=\tau$ and $\chi(b)=\sigma$, then $\bar\beta_a$ and $\beta_b$ are the targets of two arrows of the same BD map, which are orthogonal by (D1); if $\chi(a)=\sigma$ and $\chi(b)=\tau$, they are the sources, again orthogonal.
  So $d_{i(b)}\,\be_b^T\bv_a=d_{i(a)}\bd_b(t_a)$, and $d_{i(a)}=d_{i(b)}$ if~$\bd_b(t_a)\neq0$, as above.
\end{proof}

\begin{proposition}
  \label{prop: compatibility identity}
  Let $s\in\mcS(\gamma)$, $\Omega_\chi:=\expM\,\stdOm(\bfi;s)\expM^T$, and let $\wtM$ be the matrix whose rows are the bidegrees~$(\lambda^\rr_k,\lambda^\cc_k)$ of $\Delta(k;\bfi)$.
  For an $\bfi$-exchangeable chamber $\ell$ at level $x$ and an arrow~$a:\alpha_i\to\alpha_j$ of~$\gamma_\bullet$, the vectors $\bchi_\ell:=\expM^{-T}\bb_\ell$ and $\bchi_{t_a}:=\expM^{-T}(\bv_a+\bd_a)$ satisfy
  \[
    (\bchi_\ell)^T\Omega_\chi=-d_x\bone_\ell^T,\qquad (\bchi_{t_a})^T\Omega_\chi=-d_i\bone_{t_a}^T,
  \]
  and $(\bchi_\ell)^T\expM\wtM=0$, while $(\bchi_{t_a})^T\expM\wtM$ is $\pm(\alpha_i-\alpha_j,0)$ for a row arrow and $\pm(0,\alpha_i-\alpha_j)$ for a column arrow.
\end{proposition}
\begin{proof}
  Write $\stdOm:=\stdOm(\bfi;s)$.
  First, $(\bchi_\ell)^T\Omega_\chi=\bb_\ell^T\expM^{-1}\expM\stdOm\expM^T=\bb_\ell^T\stdOm \expM^T=-d_x(\expM\bone_\ell)^T=-d_x\bone_\ell^T$ by \cref{prop: BFZ matrix}, since $\ell$ is not one of the $t_b$, and $(\bchi_\ell)^T\expM\wtM=\bb_\ell^T\wtM=0$ by \eqref{eq: homogeneity}.
  Adding \eqref{eq: dipole Omega} and \eqref{eq: virtual Omega},
  \[
    (\bv_a+\bd_a)^T\stdOm\,\bone_k=-d_i\big(\delta_{k,t_a}-e_a(k)\big)-\tfrac12\epsilon_a\Kil{\beta_a+\bar\beta_a}{\lambda^\bullet_k}-\big((\beta_a-\bar\beta_a)\otimes\lambda^\bullet_k\big)(s_\bullet).
  \]
  Here $\beta_a+\bar\beta_a=\alpha_i+\alpha_j$ and $\beta_a-\bar\beta_a=-\epsilon_a(\alpha_i-\alpha_j)$, so the last two terms cancel by \eqref{eq: system s paired} for $\alpha=\alpha_i$.
  Hence $(\bv_a+\bd_a)^T\stdOm=-d_i(\bone_{t_a}-\be_a)^T$ and, by \eqref{eq: Q inverse}, $(\bchi_{t_a})^T\Omega_\chi=-d_i\big(\expM(\bone_{t_a}-\be_a)\big)^T=-d_i\bone_{t_a}^T$.
  Finally,~$(\bchi_{t_a})^T\expM\wtM=(\bv_a+\bd_a)^T\wtM$, whose components are given by \cref{lem: potentials}: the one of the kind of $a$ is $\beta_a-\bar\beta_a$ and the other one vanishes.
\end{proof}

\subsection{The exchange matrix}
\label{sec: extended word}
\begin{proposition}
  \label{prop: extended word}
  The columns of $\tB_\chi(\bfi)$ are the vectors $\bchi_\ell$, $\ell$ an $\bfi$-exchangeable chamber, and $\bchi_{t_a}$, $a$ an arrow, of \cref{prop: compatibility identity}.
  So for every $s\in\mcS(\gamma)$, $\tB_\chi(\bfi)$ and $\expM\,\stdOm(\bfi;s)\expM^T$ satisfy \eqref{eq: compatibility} with $\kappa_k=-d_x$ for $k\in \mcI_\ex$ at level $x$.
\end{proposition}
\begin{proof}
  By \eqref{eq: Q inverse}, $\expM^{-T}$ only changes the entries at the thawed chambers, and $\intM_{t_bt_a}=-\be_b^T\bd_a$.

  \emph{The columns of the $\bfi$-exchangeable chambers $\ell$.}
  By \cite[Lemma~3.8(a)]{ES}, whose proof applies to~$\bfi^{\gamma,\chi}$, the column of $\ell$ is the same in $\tB(\bfi)$ and in $\tB(\bfi^{\gamma,\chi})$.
  Since $\intM_{\gamma,\chi}(\bfi)$ vanishes in the column $\ell$ and the column of $\dipMat_{\gamma,\chi}(\bfi)$ at $\ell$ is $-\sum_b\bd_b(\ell)\bone_{t_b}$, we obtain $(\tB_\chi(\bfi))_{k\ell}=b_{k\ell}$ if $k$ is not thawed, and $(\tB_\chi(\bfi))_{t_b\ell}=b_{t_b\ell}-\bd_b(\ell)$.
  By \cref{lem: exponent identity}, $\bd_b(\ell)=\be_b^T\bb_\ell$ and so these are the entries of $\bchi_\ell$.

  \emph{The columns $t_a$.}
  The interaction matrix is supported on thawed rows and columns.
  Hence, by \cref{lem: virtual column},~$(\tB_\chi(\bfi))_{kt_a}=\bv_a(k)+\bd_a(k)$ if $k$ is not thawed, which is the entry of $\bchi_{t_a}$.
  For $b\neq a$, the same lemma and \cref{lem: exponent identity} give
  \[
    \begin{aligned}
      (\tB_\chi(\bfi))_{t_bt_a}
      &=\bv_a(t_b)+\bd_a(t_b)-\bd_b(t_a)+\intM_{t_bt_a}\\
      &=\bv_a(t_b)+\bd_a(t_b)-\be_b^T(\bv_a+\bd_a)
      =(\bchi_{t_a})_{t_b}.
    \end{aligned}
  \]
  Finally, since $\intM_{t_at_a}=0$, $(\tB_\chi(\bfi))_{t_at_a}=\bd_a(t_a)$.
  We show that this is zero and that $(\bchi_{t_a})_{t_a}$ is zero as well.
  Recall that $\bd_a=\varepsilon(i_{p_a})(\bone_{c_x(p_a)}-\bone_{c_x(p_a-1)})$ where $i_{p_a}$ is the inversion letter of $a$ and $x$ is its level.
  Denote by $k_0$ and $k_1$ the chambers $c_x(p_a-1)$ and $c_x(p_a)$ respectively.
  Then $\bd_a(k)=0$ for all $k\neq k_0,k_1$.
  So, we want to show that $t_a\neq k_0,k_1$.
  By \cref{lem: sign}, for $a$ an arrow of $\gamma_\bullet$ the weights $\lambda^\bullet$ of the two chambers of the inversion letter pair with $\beta_a^\vee$ to $1$ and $-1$, while the weight $\lambda^\bullet$ of $t_a$ is $-\varpi_{i(a)}$ if $\chi(a)=\sigma$ and $\varpi_{j(a)}$ if~$\chi(a)=\tau$, whose pairing with $\beta_a^\vee$ is $0$ by (D2).
  Now, by \cref{prop: compatibility identity} and the skew-symmetry of $\Omega_\chi$,
  \[
    0=(\bchi_{t_a})^T\Omega_\chi\bchi_{t_a}=-d_{i(a)}(\bchi_{t_a})_{t_a},
  \]
  that is $(\bchi_{t_a})_{t_a}=0$.

  By \cref{prop: compatibility identity}, we already know that $(\bchi_\ell)^T\Omega_\chi=-d_x\bone_\ell^T$ and $(\bchi_{t_a})^T\Omega_\chi=-d_i\bone_{t_a}^T$, so the matrix~$\tB_\chi(\bfi)$ satisfies \eqref{eq: compatibility} with $\kappa_k=-d_x$.
\end{proof}

The interaction matrix has the following closed form, which shows how it depends on the order of the inversion letters.

\begin{lemma}
  \label{lem: E}
  Let $a\neq b$ be arrows.
  Then $\intM_{t_bt_a}=0$ unless $a$ and $b$ are arrows of the same BD map with~$\chi(a)\neq\chi(b)$.
  Suppose that they are, with $\chi(a)=\sigma$ and $\chi(b)=\tau$.
  If the inversion letter of $b$ lies between that of $a$ and the end of $\bfi$ carrying the virtual letter of $b$, i.e.\ if~$p_b<p_a$ for row arrows and~$p_a<p_b$ for column arrows, then
  \[
    \intM_{t_bt_a}=a_{i(b)j(a)},
    \qquad
    \intM_{t_at_b}=-a_{j(a)i(b)};
  \]
  otherwise both vanish.
  In particular, if $\chi$ is constant both on the arrows of $\gamma_{\rr}$ and on those of $\gamma_{\cc}$, then~$\tB_\chi(\bfi)=\tB(\bfi^{\gamma,\chi})_\mcI+\dipMat_{\gamma,\chi}(\bfi)$.
\end{lemma}
\begin{proof}
  By \cref{lem: sign}, the chambers $c_x(p_a-1)$ and $c_x(p_a)$ of the inversion letter $i_{p_a}$ of $a$ have the same weights except $\lambda^\bullet_{c_x(p_a-1)}-\lambda^\bullet_{c_x(p_a)}=\pm\beta_a$, where $a$ is an arrow of $\gamma_\bullet$.
  If one of $a,b$ is a row arrow and the other a column arrow, $e_b$ only depends on the other weight, so it takes the same value at both chambers and $\intM_{t_bt_a}=0$.
  If both are row arrows or both column arrows and $\chi(a)=\chi(b)$, then $\beta_a$, $\beta_b$ are the targets, or the sources, of two arrows of the same BD map, which are orthogonal; so $\lambda^\bullet(\beta_b^\vee)$ takes the same value at both chambers, and again $\intM_{t_bt_a}=0$.

  Let $a,b$ be arrows of the same BD map with $\chi(a)=\sigma$, $\chi(b)=\tau$.
  By \cref{prop: symmetries}(a) the transposition preserves the interaction matrix, and by \cref{lem: star} it reverses the positions; so we may assume that $a,b$ are row arrows.
  Then $\beta_a=\alpha_{j(a)}$, $\beta_b=\alpha_{i(b)}$, $e_a=[\lambda^\rr(\beta_a^\vee)]_+$, $e_b=[-\lambda^\rr(\beta_b^\vee)]_+$, and $p_a\neq p_b$ as $j(a)\neq i(b)$ by (D2).
  By \cref{lem: sign}, if $i_{p_0}$ is the inversion letter of an arrow and $\beta$ its root, then $\lambda^\rr_k(\beta^\vee)\ge0$ if $k$ has a slot $\le p_0-1$ and $\lambda^\rr_k(\beta^\vee)\le0$ if $k$ has a slot $\ge p_0$, and the row weights of the two chambers of $i_{p_0}$ satisfy $\lambda^\rr_{c_x(p_0-1)}-\lambda^\rr_{c_x(p_0)}=\beta$.
  If $p_b<p_a$, both chambers of the inversion letter of $a$ have a slot $\ge p_b$, so $e_b=-\lambda^\rr(\beta_b^\vee)$ at both and $\intM_{t_bt_a}=\beta_a(\beta_b^\vee)=a_{i(b)j(a)}$; both chambers of the inversion letter of $b$ have a slot $\le p_a-1$, so $e_a=\lambda^\rr(\beta_a^\vee)$ at both and $\intM_{t_at_b}=-\beta_b(\beta_a^\vee)=-a_{j(a)i(b)}$.
  If $p_b>p_a$, the same sign conditions give $e_b=0$ at the chambers of the inversion letter of $a$ and $e_a=0$ at those of $b$, so both entries vanish.
\end{proof}

\begin{proposition}
  \label{prop: Sp seed}
  The seeds $\Sigma^\Phi_{\gamma,\sigma}(\bfi)$ and $\Sigma_{\gamma,\sigma}(\bfi)$ are the seeds $\Sigma^\Phi_\gamma(\bfi)$ and $\Sigma_\gamma(\bfi)$ of \cite[Definition~3.5]{ES} for the group $\mcG$.
\end{proposition}
\begin{proof}
  For each arrow $a$, the data $t^\sigma_a$, $p^\sigma_a$ and $e^\sigma_a$ are the thawed chamber, the position of the inversion letter and the exponents attached to its source in \cite[Definition~3.5]{ES}; the virtual letters agree as well, and their order is irrelevant.
  We have $\intM_{\gamma,\sigma}(\bfi)=0$ by \cref{lem: E}; so, $\tB_{\gamma,\sigma}(\bfi)=\tB(\bfi^{\gamma,\sigma})_\mcI+\dipMat_{\gamma,\sigma}(\bfi)$, that is the exchange matrix of \cite[Definition~3.5]{ES}.
  By \eqref{eq: exponents of special}, $\Phi_{\gamma,\sigma}(t_a;\bfi)=\Delta_a$; so \eqref{eq: Phi} is the recursive definition \cite[(3.3)]{ES}, where $\Phi_\gamma(t_a;\bfi)$ appears in place of $\Delta_a$.
  Finally $h_{\gamma,\sigma}=h_\gamma$ by \cref{prop: h GSV}.
\end{proof}

So for $\chi=\sigma$ all the results of \cite[Sections~3.3 and~3.4]{ES} apply.

\subsection{Compatibility and the toric action}

For every $s\in\mcS(\gamma)$ and every side function $\chi$, we denote by~$\Omega_\chi(\bfi;s):=\expM_\chi(\bfi)\,\stdOm(\bfi;s)\expM_\chi(\bfi)^T$ the coefficient matrix of the bracket $\{\cdot,\cdot\}_{\gamma,s}$ in the extended cluster~$\bx_\chi(\bfi)$.

\begin{proposition}
  \label{prop: chi compatible}
  The pairs $\Sigma^\Phi_\chi(\bfi)$ and $\Sigma_\chi(\bfi)$ are seeds in $\bbC(\mcG)$, and the matrix $\tB_\chi(\bfi)$ has full rank.
  For every~$s\in\mcS(\gamma)$, the extended cluster $\bx_\chi(\bfi)$ is log-canonical for the bracket $\{\cdot,\cdot\}_{\gamma,s}$ with coefficient matrix $\Omega_\chi(\bfi;s)$, and \eqref{eq: compatibility} holds with $\kappa_k=-d_x$ for a chamber $k\in \mcI_\ex$ at level $x$.
\end{proposition}
\begin{proof}
  The functions $x_k\circ h_\chi=\Phi_\chi(k;\bfi)$ are Laurent monomials in the minors $\Delta(\ell;\bfi)$, with exponent matrix~$\expM_\chi(\bfi)$, and these minors are log-canonical for $\{\cdot,\cdot\}_{(0,0),s}$ with coefficient matrix $\stdOm(\bfi;s)$ (\cref{lem: BFZ omega}).
  Since $h_\chi$ is Poisson (\cref{thm: h Poisson}) and dominant, $\{x_k,x_\ell\}_{\gamma,s}\circ h_\chi=\{x_k\circ h_\chi,x_\ell\circ h_\chi\}_{(0,0),s}$, which gives the claim on $\Omega_\chi(\bfi;s)$.
  Then \eqref{eq: compatibility} is \cref{prop: extended word}.
  It gives $\tB_\chi(\bfi)^T\Omega_\chi(\bfi;s)\tB_\chi(\bfi)=-\operatorname{diag}(d_x)B_\chi(\bfi)$ for the principal part $B_\chi(\bfi)$ of $\tB_\chi(\bfi)$, where $x$ is the level of each exchangeable chamber.
  The left side is skew-symmetric and every $d_x$ is positive, so $B_\chi(\bfi)$ is skew-symmetrizable; together with \cref{prop: model regular} this shows that the two pairs are seeds.
  Full rank follows from \eqref{eq: compatibility} by \cite[Proposition~2.5]{GSV18dd}.
\end{proof}

\begin{proposition}
  \label{prop: toric}
  Every element $x_k$ of $\bx_\chi(\bfi)$ is homogeneous for the action of $\mcH_\gamma$, of weight the restriction to the subalgebra $\mfh_\gamma$ of the bidegree of $\Phi_\chi(k;\bfi)$.
  Moreover, the matrix $\wtM'$ of these weights has rank $\dim\mfh_\gamma=2r-|\Gamma_{\rr}|-|\Gamma_{\cc}|=|\mcI_\fr|$ and satisfies $\tB_\chi(\bfi)^T\wtM'=0$; so the action of $\mcH_\gamma$ is a global toric action of maximal rank on the cluster structure defined by $\Sigma_\chi(\bfi)$.
\end{proposition}
\begin{proof}
  Homogeneity follows from \cref{lem: h chi}(e), and the weights are the rows of $\expM\wtM$, restricted to $\mfh_\gamma$.
  The rows of $\wtM$ are the bidegrees of the minors $\Delta(k;\bfi)$, which generate $\bbC(\mcG)$.

  To prove that $\wtM'$ has full rank, we first show that the rows of $\wtM$ span $\mfh^*\oplus\mfh^*$.
  Suppose $\zeta=(\zeta_{\rr},\zeta_{\cc})\in\mfh\oplus\mfh$ pairs to zero with every row of $\wtM$, that is $\lambda^\rr_k(\zeta_{\rr})+\lambda^\cc_k(\zeta_{\cc})=0$ for every $k\in\mcI$, and consider the vector field~$\partial_\zeta:=\partial^\rr_{\zeta_{\rr}}+\partial^\cc_{\zeta_{\cc}}$.
  Since~$\Delta(k;\bfi)$ has bidegree $(\lambda^\rr_k,\lambda^\cc_k)$, we have $\partial_\zeta\Delta(k;\bfi)= \big(\lambda^\rr_k(\zeta_{\rr})+\lambda^\cc_k(\zeta_{\cc})\big)\Delta(k;\bfi)=0$ for every $k\in\mcI$.
  As the minors~$\Delta(k;\bfi)$ generate $\bbC(\mcG)$, it follows that the vector field $\partial_\zeta$ vanishes on $\bbC(\mcG)$.
  Therefore,~$\zeta_{\rr}+\operatorname{Ad}_U(\zeta_{\cc})=0$ for every~$U\in\mcG$.
  Taking for $U$ the identity element, this gives $\zeta_{\rr}=-\zeta_{\cc}$, and consequently $\operatorname{Ad}_U(\zeta_{\cc})=\zeta_{\cc}$ for every~$U\in\mcG$; thus $\zeta_{\cc}$ belongs to the center of $\mfg$, which is zero since~$\mfg$ is simple.
  Hence $\zeta_{\rr}=\zeta_{\cc}=0$; since $\expM$ is invertible, the rows of~$\expM\wtM$ also span $\mfh^*\oplus\mfh^*$ and, since the restriction map is surjective, the restrictions of the rows of $\expM\wtM$ span~$\mfh_\gamma^*$.
  By definition, these are precisely the rows of $\wtM'$, and hence
  \[
    \operatorname{rank}\wtM'
    =\dim\mfh_\gamma
    =2r-|\Gamma_{\rr}|-|\Gamma_{\cc}|
    =|\mcI_\fr|.
  \]
  The identity $\tB_\chi(\bfi)^T\wtM'=0$ follows from \cref{prop: compatibility identity,prop: extended word}, as $\alpha_i-\alpha_j$ vanishes on $\mfh_{\gamma_\bullet}$ for every arrow $\alpha_i\to\alpha_j$ of $\gamma_\bullet$.
  The rank is maximal by \cref{sec: cluster conventions}, as $\tB_\chi(\bfi)$ has full rank.
\end{proof}

\section{Mutations of the BD word seeds}
\label{sec: structure}
We show that the seeds $\Sigma_{\gamma,\chi}(\bfi)$ are mutation equivalent: moves of words act on them as on the seeds~$\Sigma(\bfi)$, and in an adapted word the side of an arrow is changed by one mutation.
In both cases we identify the functions first; the exchange matrices are then determined by compatibility.

\subsection{Uniqueness of the exchange matrix}
\begin{lemma}
  \label{lem: no frozen Casimir}
  Assume $r\ge2$.
  Let
  \[
    f=\prod_{y\in[1,r]}\Delta_{\varpi_y,w_0\varpi_y}^{n_y}\Delta_{w_0\varpi_y,\varpi_y}^{n'_y},\qquad n_y,n'_y\in\bbZ,
  \]
  be a Laurent monomial in the frozen variables of the standard cluster structure such that $\{f,f'\}_{(0,0),s}=0$ for all $f'\in\bbC(\mcG)$ and all $s\in\mcS(\gamma)$.
  Then $f=1$.
\end{lemma}
\begin{proof}
  Let $\lambda:=\sum_y(n_y\varpi_y+n'_yw_0\varpi_y)$ be the row weight of $f$; its column weight is $w_0\lambda$.
  Fix a double reduced word $\bfi$, and let $\bg$ be the exponent vector of $f$ in~$\Sigma(\bfi)$.
  Since $f$ is a monomial in the frozen variables, $\bg$ is supported on the end chambers; by assumption, $\bg^T\stdOm(\bfi;s)=0$ for all $s\in\mcS(\gamma)$.
  Write~$w_0(s_{\cc}):=(w_0\otimes w_0)s_{\cc}$.

  \emph{Step 1: $\lambda=0$.}
  For $k,m$ end chambers, we have $\varsigma(m,k)=0$ in \eqref{eq: Omega split}, as the weights of each end chamber are exchanged by $w_0$; thus $\stdOm_{mk}=-(\lambda^\rr_m\otimes\lambda^\rr_k)(s_{\rr}+w_0(s_{\cc}))$.
  So for $k$ an end chamber,
  \[
    0=\bg^T\stdOm(\bfi;s)\bone_k
    =-(\lambda\otimes\lambda^\rr_k)(s_{\rr}+w_0(s_{\cc})),
  \]
  and as the $\lambda^\rr_k$, $k$ an end chamber, span $\mfh^*$, $(\lambda\otimes1)(s_{\rr}+w_0(s_{\cc}))=0$ for all $(s_{\rr},s_{\cc})\in\mcS(\gamma)$.
  Suppose first that $\dim\mfh_{\gamma_{\rr}},\dim\mfh_{\gamma_{\cc}}\ge2$.
  Since $\mcS(\gamma_{\rr})$ is an affine space over $\mfh_{\gamma_{\rr}}\wedge\mfh_{\gamma_{\rr}}$, $(\lambda\otimes1)(\zeta\wedge\zeta')=\lambda(\zeta)\zeta'-\lambda(\zeta')\zeta=0$ for independent $\zeta,\zeta'\in\mfh_{\gamma_{\rr}}$, which means that $\lambda$ vanishes on $\mfh_{\gamma_{\rr}}$; similarly, the weight $w_0\lambda$ vanishes on $\mfh_{\gamma_{\cc}}$.
  Hence~$\lambda=\sum_{\alpha\in\Gamma_{\rr}}\upsilon_\alpha(\alpha-\gamma_{\rr}(\alpha))$ and $w_0\lambda=\sum_{\alpha\in\Gamma_{\cc}}\upsilon'_\alpha(\alpha-\gamma_{\cc}(\alpha))$ for some scalars $\upsilon_\alpha,\upsilon'_\alpha$.
  By \eqref{eq: system s}, we have $0=2(\lambda\otimes1)(s_{\rr}+w_0(s_{\cc}))=\sum_{\alpha\in\Gamma_{\rr}}\upsilon_\alpha(t_\alpha+t_{\gamma_{\rr}(\alpha)})+w_0\sum_{\alpha\in\Gamma_{\cc}}\upsilon'_\alpha(t_\alpha+t_{\gamma_{\cc}(\alpha)}).$
  Transporting to $\mfh^*$ and combining with the two expressions of $\lambda$, we get $\sum_{\alpha\in\Gamma_{\rr}}\upsilon_\alpha\alpha=\sum_{\alpha\in\Gamma_{\cc}}\upsilon'_\alpha\gamma_{\cc}(\alpha)^*$ and $\sum_{\alpha\in\Gamma_{\rr}}\upsilon_\alpha\gamma_{\rr}(\alpha)=\sum_{\alpha\in\Gamma_{\cc}}\upsilon'_\alpha\alpha^*$.
  By (D3), $\Gamma_{\rr}\cap\gamma_{\cc}(\Gamma_{\cc})^*=\emptyset$ and $\gamma_{\rr}(\Gamma_{\rr})\cap\Gamma_{\cc}^*=\emptyset$, so comparing coefficients of simple roots gives $\upsilon_\alpha=\upsilon'_\alpha=0$, and $\lambda=0$.

  This argument covers $r\ge3$, since (D2) gives $2|\Gamma_\bullet|\le r$ and hence $\dim\mfh_{\gamma_\bullet}=r-|\Gamma_\bullet|\ge2$, and also the pair $(0,0)$ in rank two.
  Types $B_2$ and $G_2$ have no non-empty BD map, since their simple roots have different lengths.
  It remains to treat the pairs $\gamma\neq(0,0)$ of type $A_2$.
  Write $s_\bullet=\upsilon_\bullet\,\alpha_1^\vee\wedge\alpha_2^\vee$ for scalars $\upsilon_{\rr},\upsilon_{\cc}$.
  The non-empty BD maps are $\{1\to2\}$ and $\{2\to1\}$.
  Since $t_{\alpha_i}=\alpha_i^\vee$ and $(\alpha_1-\alpha_2)(\alpha_1^\vee)=3=-(\alpha_1-\alpha_2)(\alpha_2^\vee)$, \eqref{eq: system s} gives $\upsilon_\bullet=1/6$ for the first map and $\upsilon_\bullet=-1/6$ for the second; for the empty map $\upsilon_\bullet$ is arbitrary.
  Here $1^*=2$.
  If both maps are non-empty, (D3) forces $\gamma_{\cc}=\gamma_{\rr}^{-1}$, so $\upsilon_{\rr}=-\upsilon_{\cc}\neq0$.
  If one of them is empty, choose its parameter so that $\upsilon_{\rr}\neq \upsilon_{\cc}$.
  As $w_0\alpha_1^\vee=-\alpha_2^\vee$ and $w_0\alpha_2^\vee=-\alpha_1^\vee$, for this choice~$s_{\rr}+w_0(s_{\cc})=(\upsilon_{\rr}-\upsilon_{\cc})\,\alpha_1^\vee\wedge\alpha_2^\vee$ is non-degenerate, and $(\lambda\otimes1)(s_{\rr}+w_0(s_{\cc}))=0$ gives $\lambda=0$.

  \emph{Step 2: $f=1$.}
  By Step 1, $\lambda=\sum_y (n_y-n'_{y^*})\varpi_y=0$, that is $n_y=n'_{y^*}$ for all $y$.
  So both weights of $\bg$ vanish and the last two terms of \eqref{eq: Omega split} do not contribute to $\bg^T\stdOm(\bfi;s)$.
  No chamber $k$ lies before $c_y(0)$ or after~$c_y(L)$, and $\varsigma$ vanishes on chambers with a common slot (\cref{lem: BFZ omega}); so for every chamber $k$
  \[
    0=\bg^T\stdOm(\bfi;s)\bone_k=\sum_yn_y\big(\varsigma(c_y(0),k)-\varsigma(c_{y^*}(L),k)\big)=\Kil{w_0\varpi}{\lambda^\cc_k}-\Kil{\varpi}{\lambda^\rr_k},
    \qquad
    \varpi:=\sum_yn_y\varpi_y,
  \]
  because $2\varsigma(c_y(0),k)=\Kil{w_0\varpi_y}{\lambda^\cc_k}-\Kil{\varpi_y}{\lambda^\rr_k}=-2\varsigma(c_{y^*}(L),k)$.
  Take $\bfi$ with all the positive letters first, and let $k$ be a chamber bounded on the left by the positive letter $i_p$, at level $x$.
  Then $\lambda^\rr_k=\lambda^\rr_{k^-}=\varpi_x$ and $\lambda^\cc_{k^-}=\lambda^\cc_k-v_{>p}\alpha_x$, so $\Kil{w_0\varpi}{v_{>p}\alpha_x}=0$.
  As $p$ runs over the positive positions, $v_{>p}\alpha_{|i_p|}$ runs over all the positive roots, we have $\varpi=0$, $n_y=n_{y^*}'=0$, and $f=1$.
\end{proof}

\begin{corollary}
  \label{cor: unique matrix}
  Assume $r\ge2$.
  Let $\bfi$ be a double reduced word, $\chi$ a side function, and $\tB,\tB'$ two integer matrices with rows $\mcI$ and columns $\mcI_\ex$ such that $(\bx_\chi(\bfi),\tB)$ and $(\bx_\chi(\bfi),\tB')$ both satisfy \eqref{eq: compatibility} for $\{\cdot,\cdot\}_{\gamma,s}$ with the same non-zero $\kappa_k$, for every $s\in\mcS(\gamma)$.
  Then $\tB=\tB'$.
\end{corollary}
\begin{proof}
  Let $\bg$ be a column of $\tB-\tB'$.
  Then $\bg^T\Omega_\chi=0$, so, by \eqref{eq: compatibility} for $\tB$ and the skew-symmetry of~$\Omega_\chi$, we have $\kappa_k\bg(k)=0$ for $k$ exchangeable, and $\bg$ is supported on $\mcI_\fr$.
  So $\prod_kx_k^{\bg(k)}$ Poisson-commutes with the generators $x_m$, which are a transcendence basis for $\bbC(\mcG)$, hence it Poisson-commutes with $\bbC(\mcG)$, for the bracket $\{\cdot,\cdot\}_{\gamma,s}$ and every $s$.
  Denote by $f$ its pullback along $h_\chi$; it is a Laurent monomial in the frozen variables of the standard structure, as the frozen elements of $\bx_\chi(\bfi)$ pull back to the minors of the non-special end chambers and to the products $\Delta^\sigma_a\Delta^\tau_a$.
  In particular, $f$ Poisson-commutes with $\bbC(\mcG)$ for $\{\cdot,\cdot\}_{(0,0),s}$ by \cref{thm: h Poisson}.
  By \cref{lem: no frozen Casimir}, $f=1$, and $\bg=0$ because the $x_k\circ h_\chi$ are algebraically independent.
\end{proof}

\subsection{Adapted words}
\begin{definition}
  \label{def: adapted}
  A double reduced word $\bfi$ is \newword{adapted to an arrow} $a$ if $e^\tau_a(k)=0$ for every chamber~$k\neq t^\sigma_a$ and $e^\sigma_a(k)=0$ for every chamber $k\neq t^\tau_a$.
  It is \newword{adapted to $\gamma$} if it is adapted to every arrow of $\gamma$.
\end{definition}

By \cref{prop: symmetries}, $\bfi$ is adapted to an arrow $a$ of $\gamma$ if and only if $\bfi^T$ is adapted to the arrow $a$ of $\gamma^T$, and if and only if $\bfi^\iT$ is adapted to the arrow $\bar a$ of $\gamma^{-1}$.

\begin{lemma}
  \label{lem: adapted existence}
  For every simple pair $\gamma$ there exists a double reduced word adapted to $\gamma$.
  One can take~$\bfi=(-\bfj_{\rr},\bfj'_{\cc},-\bfj'_{\rr},\bfj_{\cc})$, where $(\bfj_{\rr},\bfj'_{\rr})$ and $(\bfj'_{\cc},\bfj_{\cc})$ are reduced words for $w_0$, the letters of $\bfj_{\rr}$ are the elements of $\gamma_{\rr}(\Gamma_{\rr})$, the last $|\Gamma_{\rr}|$ letters of $\bfj'_{\rr}$ are the elements of $\Gamma_{\rr}^*$, the first $|\Gamma_{\cc}|$ letters of $\bfj'_{\cc}$ are the elements of $\Gamma_{\cc}^*$, and the letters of $\bfj_{\cc}$ are the elements of $\gamma_{\cc}(\Gamma_{\cc})$.
\end{lemma}
\begin{proof}
  \emph{Existence.}
  For a set $K$ of pairwise orthogonal simple roots we let $s_K$ be the product of the commuting reflections $s_x$ for $x\in K$.
  Then, the element $w_0s_{\Gamma_{\rr}^*}$ has length $\len(w_0)-|\Gamma_{\rr}|$.
  For $j\in\gamma_{\rr}(\Gamma_{\rr})$, we have~$(w_0s_{\Gamma_{\rr}^*})^{-1}\alpha_j=-s_{\Gamma_{\rr}^*}\alpha_{j^*}<0$, since $j^*\notin\Gamma_{\rr}^*$ by (D2), so that $s_{\Gamma_{\rr}^*}\alpha_{j^*}$ is a positive root.
  Thus $s_j$ is a left descent of $w_0s_{\Gamma_{\rr}^*}$, and as the elements of $\gamma_{\rr}(\Gamma_{\rr})$ are orthogonal, removing one of these descents leaves the others.
  Consequently $\len(s_{\gamma_{\rr}(\Gamma_{\rr})}w_0s_{\Gamma_{\rr}^*})=\len(w_0)-2|\Gamma_{\rr}|$, and a word for $s_{\gamma_{\rr}(\Gamma_{\rr})}$, a reduced word for $s_{\gamma_{\rr}(\Gamma_{\rr})}w_0s_{\Gamma_{\rr}^*}$, and a word for $s_{\Gamma_{\rr}^*}$ concatenate to a reduced word $(\bfj_{\rr},\bfj'_{\rr})$ for $w_0$ as in the statement.
  Apply the same construction to $\gamma_{\cc}$ and reverse the resulting word to obtain $(\bfj'_{\cc},\bfj_{\cc})$.

  \emph{Adaptedness.}
  We check adaptedness for a row arrow $a:\alpha_i\to\alpha_j$.
  The letter $-j$ in the initial block~$-\bfj_{\rr}$ has root $\alpha_j$, the preceding letters being all at levels orthogonal to $j$; so, it is the inversion letter of~$(a,\sigma)$, at the position $p_a^\sigma$.
  For a slot~$z<p_a^\sigma$, $u_{\le z}^{-1}\alpha_j=\alpha_j$, so among the chambers with a slot $<p_a^\sigma$ the pairing~$\lambda^\rr(\alpha_j^\vee)$ is non-zero only at the level $j$, i.e.\ at $c_j(0)=t^\tau_a$; and it is $\le0$ at the chambers with a slot $\ge p_a^\sigma$ (\cref{lem: sign}).
  Thus $e^\sigma_a$ vanishes outside $t^\tau_a$.
  The letter $-i^*$ in the final block of $-\bfj'_{\rr}$ has root~$w_0s_{i^*}\alpha_{i^*}=\alpha_i$, the letters of this block being at orthogonal levels; so it is the inversion letter of~$(a,\tau)$, at the position $p_a^\tau$.
  For a slot $z\ge p_a^\tau$, $u_{\le z}^{-1}\alpha_i=-\alpha_{i^*}$, as the negative letters after $p_a^\tau$ are orthogonal to $i^*$; so among the chambers with a slot $\ge p_a^\tau$ the pairing $\lambda^\rr(\alpha_i^\vee)$ is non-zero only at the level $i^*$, i.e.\ at the chambers at the level $i^*$ to the right of $p_a^\tau$.
  There is only one, $c_{i^*}(L)=t^\sigma_a$, since by (D3) $i^*$ is not a letter of the final block $\bfj_{\cc}$.
  As the pairing is $\ge0$ at the chambers with a slot $<p_a^\tau$, $e^\tau_a$ vanishes outside $t^\sigma_a$.
  For column arrows apply the row argument to $\bfi^T$ and $\gamma^T$.
\end{proof}

For an arrow $a$ and a side $\rho$ we write $\bv^\rho_a$ and $\bd^\rho_a$ for the virtual column and the dipole of $a$ with respect to a side function with value $\rho$ at $a$.

\begin{proposition}
  \label{prop: adapted arrow}
  Let $\bfi$ be adapted to an arrow $a$.
  Define chambers $n^\tau_a$, $n^\sigma_a$ by
  \[
    n^\tau_a:=(t^\tau_a)^+,\ n^\sigma_a:=(t^\sigma_a)^-\ \text{(row arrow)},
    \qquad
    n^\tau_a:=(t^\tau_a)^-,\ n^\sigma_a:=(t^\sigma_a)^+\ \text{(column arrow)}.
  \]
  Then:
  \begin{enumerate}[(a)]
    \item $\Delta(n^\tau_a;\bfi)=\nabla^\tau_a$ and $\Delta(n^\sigma_a;\bfi)=\nabla^\sigma_a$;
    \item $\bv^\tau_a=-\bone_{t^\tau_a}+\bone_{n^\tau_a}$, $\bd^\tau_a=-\bone_{t^\sigma_a}+\bone_{n^\sigma_a}$, $\bv^\sigma_a=\bone_{t^\sigma_a}-\bone_{n^\sigma_a}$, $\bd^\sigma_a=-\bone_{n^\tau_a}+\bone_{t^\tau_a}$;
    \item the column of $t_a$ in $\tB_\chi(\bfi)$ is
      \[
        \bone_{n^\tau_a}-\bone_{t^\sigma_a}+\bone_{n^\sigma_a}\ \ \text{if }\chi(a)=\tau,
        \qquad
        -\bone_{n^\tau_a}+\bone_{t^\tau_a}-\bone_{n^\sigma_a}\ \ \text{if }\chi(a)=\sigma;
      \]
    \item the rows of $t^\tau_a$ and $t^\sigma_a$ in $\tB(\bfi)$ are $-\bone_{n^\tau_a}^T$ and $\bone_{n^\sigma_a}^T$.
  \end{enumerate}
  Moreover $n^\tau_a\neq n^\sigma_a$ are $\bfi$-exchangeable chambers.
\end{proposition}
\begin{proof}
  By \cref{prop: symmetries}(a) we may assume that $a:\alpha_i\to\alpha_j$ is a row arrow.

  Let $i_{p_a^\sigma}$ be the inversion letter of $(a,\sigma)$, at the level $y$; we know it is negative, with root $\alpha_j$.
  By \cref{lem: sign},~$e^\sigma_a(c_y(p_a^\sigma-1))=1$, so adaptedness forces $c_y(p_a^\sigma-1)=t^\tau_a=c_j(0)$: the letter $i_{p_a^\sigma}$ is the first letter at the level $j$, $n^\tau_a=c_j(p_a^\sigma)$, and $u:=u_{\le p_a^\sigma-1}$ satisfies $u\alpha_j=\alpha_j$.
  The element $u$ lies in the parabolic subgroup generated by the $s_x$, $x\neq j$, for which $-\alpha_j$ is dominant; so it lies in the stabilizer of $\alpha_j$ there, which is generated by the $s_x$ with $a_{xj}=0$ \cite[Theorem~1.12]{Hum90}.
  Hence all the negative letters before~$p_a^\sigma$ are at levels orthogonal to $j$.

  The word $\bfi^\iT$ is adapted to the row arrow $\bar a:\alpha_j\to\alpha_i$ of $\gamma^{-1}$, whose target is $i$.
  By \cref{prop: symmetries}(b),~$t^\tau_{\bar a}=(t^\sigma_a)^\iT$, hence $n^\tau_{\bar a}=(n^\sigma_a)^\iT$, as $k\mapsto k^\iT$ reverses the order of the chambers of a level.
  So, by \cref{lem: star,prop: symmetries} and \eqref{eq: iota arrows}, applying what we prove for $a$, $\bfi$ to $\bar a$, $\bfi^\iT$ gives the other side.

  (a) We have $\lambda^\rr_{n^\tau_a}=us_j\varpi_j=s_j\varpi_j$, and $\lambda^\cc_{n^\tau_a}=\lambda^\cc_{t^\tau_a}=w_0\varpi_j$; so $\Delta(n^\tau_a;\bfi)=\nabla^\tau_a$.
  In the same way,~$\Delta(n^\sigma_a;\bfi)^\iT=\nabla^\tau_{\bar a}=(\nabla^\sigma_a)^\iT$.

  (b) By definition we have $\bd^\sigma_a=\bone_{c_j(p_a^\sigma-1)}-\bone_{c_j(p_a^\sigma)}=\bone_{t^\tau_a}-\bone_{n^\tau_a}$.
  In the word $\bfi^{a}$ for $\chi(a)=\tau$, the chamber~$t^\tau_a=c_j(0)$ is bounded by the virtual letter $-j$, at the position $0$, and by $i_{p_a^\sigma}$, which by \eqref{eq: B entries} give the entries $-1$ at $\hat t_a$ and $1$ at $n^\tau_a$.
  The letters before $p_a^\sigma$ at the levels $x$ with $a_{xj}\neq0$ are positive, so~$\varphi_{xj}=-1$ on $M_{xj}\cap[0,p_a^\sigma]$ and \eqref{eq: B entries} gives no entry at the levels $x\neq j$; so $\bv^\tau_a=-\bone_{t^\tau_a}+\bone_{n^\tau_a}$.
  By what we observed on $\bar a$, $\bd^\tau_a=-\bd^\sigma_{\bar a}$ and $\bv^\sigma_a=-\bv^\tau_{\bar a}$.

  (c) By (b) and \cref{prop: extended word}, the column is $\expM^{-T}\bg$ with $\bg:=\bv^\tau_a+\bd^\tau_a=-\bone_{t^\tau_a}+\bone_{n^\tau_a}-\bone_{t^\sigma_a}+\bone_{n^\sigma_a}$ if~$\chi(a)=\tau$.
  By \eqref{eq: Q inverse}, $\expM^{-T}$ adds $-\be_a^T\bg=-e^\tau_a(t^\sigma_a)\bg(t^\sigma_a)=1$ to the entry at $t^\tau_a$, and nothing to the entries at the $t_b$, $b\neq a$, since $e_b$ vanishes on the support of $\bg$, which consists of the special chambers of $a$ and of the chambers $n^\rho_a$, carrying the minors $\nabla^\rho_a$ (\cref{lem: special minors weights}(a)).
  Similarly for $\chi(a)=\sigma$.

  (d) The row of $c_j(0)$ in $\tB(\bfi)$ has the entry $\varepsilon(i_{p_a^\sigma})=-1$ at $n^\tau_a$, and its other entries vanish, as $\varphi_{jx}=1$ on $M_{jx}\cap[1,p_a^\sigma]$ for $a_{jx}\neq0$; hence it is $-\bone_{n^\tau_a}^T$.
  Symmetrically, the row of $t^\sigma_a$ in $\tB(\bfi)$ is the opposite of the row of $t^\tau_{\bar a}$ in $\tB(\bfi^\iT)$, i.e.\ $\bone_{n^\sigma_a}^T$.

  Finally, $n^\tau_a\neq n^\sigma_a$ because by (a) they carry different minors, and they are $\bfi$-exchangeable since they are not end chambers: for the first part of the proof they are adjacent to the end chambers $t^\tau_a$ and $t^\sigma_a$ of their levels, and every level carries at least two letters, having letters of both signs.
\end{proof}

\subsection{Changing the side of an arrow}
\begin{theorem}
  \label{thm: tail mutation}
  Let $\bfi$ be a double reduced word, $a$ an arrow, and $\chi,\chi'$ side functions which differ exactly at $a$.
  \begin{enumerate}[(a)]
    \item If $\bfi$ is adapted to $a$, then the mutation of $\Sigma_\chi(\bfi)$ at $t_a$, followed by the swap of the labels $t^\tau_a$ and $t^\sigma_a$, is~$\Sigma_{\chi'}(\bfi)$.
      The new variable is $\Delta^{\overline{\chi(a)}}_a$, by the exchange relation
      \[
        \Delta^{\chi(a)}_a\,x'_{t_a}=\mcF_a+\nabla^\tau_a\nabla^\sigma_a=\Delta^\tau_a\Delta^\sigma_a .
      \]
    \item If $\bfi$ is not adapted to $a$, there is a chamber $k$, not special for $a$, with $x_\chi(k;\bfi)\neq x_{\chi'}(k;\bfi)$; so the seeds~$\Sigma_\chi(\bfi)$ and $\Sigma_{\chi'}(\bfi)$ are not related by a mutation followed by a swap of labels.
  \end{enumerate}
\end{theorem}
\begin{proof}
  (a) By \cref{prop: adapted arrow}, the column of $t_a$ has the entries $\pm1$ at $n^\tau_a$ and $n^\sigma_a$ and $\mp1$ at $\bar t_a$, and~$x_\chi(n^\rho_a;\bfi)=\nabla^\rho_a$: these minors have vanishing exponents for all arrows (\cref{lem: special minors weights}(a)), hence are $h_\chi$-invariant.
  Since $x_\chi(\bar t_a;\bfi)=\mcF_a$ and $x_\chi(t_a;\bfi)=\Delta^{\chi(a)}_a$, the exchange relation is as stated, and the new variable is $\Delta^{\overline{\chi(a)}}_a$.
  After the swap of labels, the variables at the special chambers of $a$ are those of~$\Sigma_{\chi'}(\bfi)$, namely $\Delta^{\chi'(a)}_a$ at $t^{\chi'(a)}_a$ and $\mcF_a$ at the other one.
  Let $k$ be a chamber which is not special for $a$.
  Since $\bfi$ is adapted to $a$, $e^\tau_a(k)=e^\sigma_a(k)=0$, i.e.\ both derivations $\partial^\sigma_a$ and $\partial^\tau_a$ kill $\Delta(k;\bfi)$ (\cref{lem: vector field}(a)).
  They also kill the $\Delta_b$ and $\theta_b$, $b\neq a$, and commute with the $\partial_b$; so by \cref{lem: vector field}(b), applied to $-\mcV_\chi$, the function $x_\chi(k;\bfi)=e^{-\mcV_\chi}\big(\Delta(k;\bfi)\prod_{b\neq a}\Delta_b^{e_b(k)}\big)$ does not depend on $\chi(a)$.
  So the mutated seed, with the labels swapped, and $\Sigma_{\chi'}(\bfi)$ have the same extended cluster.
  Both satisfy \eqref{eq: compatibility} for every $s\in\mcS(\gamma)$ with~$\kappa_k=-d_x$ for $k$ at level $x$, by \cref{prop: chi compatible}, as mutations preserve the $\kappa_k$ (\cref{sec: cluster conventions}) and the levels $i^*$ and $j$ of the special chambers of $a:\alpha_i\to\alpha_j$ have $d_{i^*}=d_j$.
  An arrow has distinct source and target, so $r\ge2$; then matrices agree by \cref{cor: unique matrix}.

  (b) Let $k$ be a chamber, not special for $a$, with $e^\tau_a(k)>0$ or $e^\sigma_a(k)>0$; it exists by \eqref{eq: exponents of special} for both side functions.
  By \cref{prop: toric}, $x_\chi(k;\bfi)$ and $x_{\chi'}(k;\bfi)$ are $\mcH_\gamma$-homogeneous, and, for a row arrow, their row weights differ, up to sign, by the restriction of $e^\tau_a(k)\varpi_j-e^\sigma_a(k)w_0\varpi_{i^*}=e^\tau_a(k)\varpi_j+e^\sigma_a(k)\varpi_i$; by assumption, at least one of $e^\tau_a(k)$ and $e^\sigma_a(k)$ does not vanish, hence the weight does not vanish on~$\mfh_{\gamma_{\rr}}$.
  In fact, $\mfh_{\gamma_\rr}$ contains the element $\frac12\sum_{\beta>0}\beta^\vee$, which has pairing $1$ with every simple root and moreover~$\varpi_y(\frac12\sum_{\beta>0}\beta^\vee)>0$ for all $y$.
  For a column arrow we use the same argument but applied to the column component.
  This proves that $x_\chi(k;\bfi)\neq x_{\chi'}(k;\bfi)$.
  This excludes the mutation at $t_a$, which leaves~$x_\chi(k;\bfi)$ unchanged, also after the swap of labels.
  A mutation at any other index leaves the variable~$\Delta^{\chi(a)}_a$ at $t_a$ unchanged; after the swap of labels it would have to be the variable $\Delta^{\chi'(a)}_a$ of~$\Sigma_{\chi'}(\bfi)$ at its thawed chamber, but the two are distinct by \cref{lem: special minors weights}(b).
\end{proof}

\subsection{Moves}
Let $(\by,\tB^0)$ be a seed of the standard cluster structure obtained from a seed $\Sigma(\bfi)$ by mutations at exchangeable indices; its frozen variables are the minors \eqref{eq: BFZ frozen}, among which the $\Delta_a$, at the chambers $t_a$.

\begin{proposition}
  \label{prop: monomial mutation}
  Let $(\bx,\tB)$ be a seed in $\bbC(\mcG)$ with the same index set as $(\by,\tB^0)$.
  Suppose the exchangeable indices of $\bx$ are those of $\by$ together with the $t_a$.
  Assume the following relations hold:
  \begin{enumerate}[(i)]
    \item \label{hp: variables} The variables in $\bx$ are of the form $x_k=y_k\prod_a\Delta_a^{e_a(k)}$ for some integers $e_a(k)$, $e_a(t_b)=0$, for all indices $k$ and arrows $a$, $b$.
    \item \label{hp: matrix} At every exchangeable index of $\by$, the column of $\tB$ is $\expM^{-T}$ times the corresponding column of $\tB^0$, where $\expM_{km}:=\delta_{km}+\sum_a\delta_{m,t_a}e_a(k)$.
  \end{enumerate}

  Then, simultaneous mutation of the two seeds at an exchangeable index $\ell$ of $\by$ preserves these relations, with $\expM'$ formed from the new exponents $e'_a(k)$ such that
  \begin{equation}
    \label{eq: exponent recursion}
    e'_a(k)=e_a(k) \quad \text{for}\quad k\neq\ell, \qquad \text{and}\qquad
    e'_a(\ell)=[b_{t_a\ell}]_+-[b^0_{t_a\ell}]_+ +\sum_ke_a(k)[b^0_{k\ell}]_+-e_a(\ell).
  \end{equation}
  In particular the integers $e'_a$ of an arrow $a$ only depend on $(\by,\tB^0)$, on $\ell$ and on the integers $e_a$ of the same arrow.
\end{proposition}
\begin{proof}
  By \eqref{hp: variables}, we have $x_{t_a}=y_{t_a}=\Delta_a$.
  By \eqref{hp: matrix}, for an exchangeable index $\ell$ of $\by$, the column relation gives $b_{k\ell}=b^0_{k\ell}$ if $k$ is not thawed, and $b_{t_a\ell}=b^0_{t_a\ell}-\sum_ke_a(k)b^0_{k\ell}$, as in \eqref{eq: Q inverse}.
  Given the monomial relations between the variables, algebraic independence of the $y_k$ makes the column relation equivalent to~$\hat y_m(\bx,\tB)=\hat y_m(\by,\tB^0)$ (\cref{sec: cluster conventions}) for every exchangeable index $m$ of $\by$.
  In fact,
  \[
    \hat y_m(\bx,\tB)=\prod_k\Big(y_k\prod_a\Delta_a^{e_a(k)}\Big)^{b_{km}}
    =\prod_{k\neq t_a}y_k^{b_{km}}\cdot\prod_ay_{t_a}^{b_{t_am}+\sum_k e_a(k) b_{km}}
    =\prod_{k\neq t_a}y_k^{b^0_{km}}\cdot\prod_ay_{t_a}^{b^0_{t_am}}
    =\hat y_m(\by,\tB^0).
  \]
  Conversely, if $\hat y_m(\bx,\tB)=\hat y_m(\by,\tB^0)$, then the exponent of $y_{t_a}$ is $b_{t_am}+\sum_ke_a(k)b_{km}=b^0_{t_am}$, and the exponent of $y_k$ for $k\neq t_a$ is $b_{km}=b^0_{km}$.

  We mutate both seeds in direction $\ell$ and we denote by $(\by',(\tB^0)')$, $(\bx',\tB')$ the resulting seeds.
  For~$m\neq \ell$, we have $y'_m=y_m$ and $x'_m=x_m$, while at index $\ell$ the monomials of the exchange relation in $\bx$ are
  \[
    \prod_kx_k^{[\pm b_{k\ell}]_+}=
    \prod_ky_k^{[\pm b^0_{k\ell}]_+}\cdot\prod_a\Delta_a^{[\pm b_{t_a\ell}]_+-[\pm b^0_{t_a\ell}]_++\sum_ke_a(k)[\pm b^0_{k\ell}]_+}.
  \]
  Let $N^\pm_a=[\pm b_{t_a\ell}]_+-[\pm b^0_{t_a\ell}]_++\sum_ke_a(k)[\pm b^0_{k\ell}]_+$; as $N^+_a-N_a^-=b_{t_a\ell}-b^0_{t_a\ell} +\sum_ke_a(k) b^0_{k\ell}=0$ by the column relation, we have $N^+_a=N^-_a$.
  So we denote $N_a=N^+_a=N^-_a$.
  Hence,
  \[
    x_{\ell}x'_{\ell}=\prod_kx_k^{[b_{k\ell}]_+}+\prod_kx_k^{[-b_{k\ell}]_+}=\prod_ky_k^{[b_{k\ell}^0]_+}\cdot\prod_a\Delta_a^{N_a}+\prod_ky_k^{[-b_{k\ell}^0]_+}\cdot\prod_a\Delta_a^{N_a}=y_\ell y_\ell'\prod_a\Delta_a^{N_a},
  \]
  that is $x'_\ell=y'_\ell\prod_a\Delta_a^{N_a-e_a(\ell)}$, giving the claimed monomial relation and \eqref{eq: exponent recursion}.
  The column relations after mutation follow from the mutation rule $\hat y'_m=\hat y_m\hat y_\ell^{[b_{\ell m}]_+}(1+\hat y_\ell)^{-b_{\ell m}}$ for $m\neq\ell$ and $\hat y'_\ell=\hat y_\ell^{-1}$ \cite[Proposition~1.7]{Fra16}, applied to both seeds, whose entries $b_{\ell m}=b^0_{\ell m}$ agree, as $\ell$ is not one of the $t_a$.
  This completes the proof as it follows that, at $\ell$, the column of $\tB'$ is $(\expM')^{-T}$ times the corresponding column of $(\tB^0)' $, where $\expM'_{km}=\delta_{km}+\sum_a\delta_{m,t_a}e'_a(k)$.
\end{proof}

The seeds $\Sigma^\Phi_\chi(\bfi)$ and $\Sigma(\bfi)$ satisfy the hypotheses of \cref{prop: monomial mutation}, with the exponents of \cref{sec: model}, by \cref{prop: extended word}.

\begin{theorem}
  \label{thm: moves chi}
  Let $\chi$ be a side function, and let $\bfi'$ be obtained from a double reduced word $\bfi$ by a move.
  Along the correspondence of chambers:
  \begin{enumerate}[(a)]
    \item if the move is a commutation, then $\Sigma^\Phi_{\gamma,\chi}(\bfi')=\Sigma^\Phi_{\gamma,\chi}(\bfi)$;
    \item if it is a sign swap or a braid move of length $3$, then $\Sigma^\Phi_{\gamma,\chi}(\bfi')=\mu_k(\Sigma^\Phi_{\gamma,\chi}(\bfi))$, $k$ being the replaced chamber;
    \item if it is a braid move of length $4$, then $\Sigma^\Phi_{\gamma,\chi}(\bfi')=\mu_k\mu_\ell\mu_k(\Sigma^\Phi_{\gamma,\chi}(\bfi))$, where $k$ and $\ell$ are the replaced chambers at the levels of the long and of the short root, and the replaced chambers of $\bfi'$ correspond to them by level;
    \item if it is a braid move of length $6$, then $\gamma=(0,0)$ and \cref{thm: SSVZ} applies.
  \end{enumerate}
  The same holds for $\Sigma_{\gamma,\chi}(\bfi)$ and $\Sigma_{\gamma,\chi}(\bfi')$.
\end{theorem}
\begin{proof}
  Braid moves of length $6$ only occur in type $G_2$, where the only BD pair is $(0,0)$, as the two simple roots have different lengths.
  If $\gamma=(0,0)$ the theorem is \cref{thm: SSVZ}; so we may assume $r\ge2$ and that the move is as in (a), (b) or (c).
  Let $\mu$ be the identity in (a), and the mutation or the sequence of mutations of the statement in (b) and (c).

  We treat the case of constant side functions first.
  If $\chi=\sigma$, the theorem is \cite[Theorem~3.10]{ES}, by \cref{prop: Sp seed}.
  Let $\chi=\tau$.
  By \cref{prop: symmetries}(b), $\Sigma^\Phi_{\gamma^{-1},\sigma}(\bfi^\iT)$ is obtained from $\Sigma^\Phi_{\gamma,\tau}(\bfi)$ by composing the functions with $U\mapsto U^\iT$, changing the sign of the matrix, and relabeling along $k\mapsto k^\iT$; similarly for~$\bfi'$.
  By \cref{lem: star}(d), $\bfi'^\iT$ is obtained from $\bfi^\iT$ by a move of the same kind, with corresponding replaced chambers, so $\Sigma^\Phi_{\gamma^{-1},\sigma}(\bfi'^\iT)=\mu(\Sigma^\Phi_{\gamma^{-1},\sigma}(\bfi^\iT))$ by the case already treated, applied to the simple pair $\gamma^{-1}$.
  As $f\mapsto f^\iT$ is an automorphism of $\bbC(\mcG)$, which commutes with mutations, and as changing the sign of the matrix commutes with mutations (\cref{sec: cluster conventions}), $\Sigma^\Phi_{\gamma,\tau}(\bfi')=\mu(\Sigma^\Phi_{\gamma,\tau}(\bfi))$.

  Let now $\chi$ be arbitrary.
  By \cref{thm: SSVZ,prop: monomial mutation}, the variables of $\mu(\Sigma^\Phi_{\gamma,\chi}(\bfi))$ have the form
  \[
    \Delta(k;\bfi')\prod_a\Delta_a^{e'_a(k)},
  \]
  where the $e'_a$ are obtained by applying \eqref{eq: exponent recursion} along $\mu$.
  We show that they equal the exponents $e_a$ of~$\bfi'$ along the correspondence, for every arrow $a$.
  Let $\gamma^{(a)}$ be the simple pair whose only arrow is $a$, and~$\rho:=\chi(a)$; we reduce to the previous case, as the side functions of a pair consisting of a single arrow are necessarily constant.
  The seed $\Sigma^\Phi_{\gamma^{(a)},\rho}(\bfi)$ has variables $\Delta(k;\bfi)\Delta_a^{e_a(k)}$ with the same initial exponents for $a$.
  By \cref{prop: monomial mutation}, their recursion is independent of the other arrows, so the variables of $\mu(\Sigma^\Phi_{\gamma^{(a)},\rho}(\bfi))$ are~$\Delta(k;\bfi')\Delta_a^{e'_a(k)}$.
  By the constant-side case, this seed is~$\Sigma^\Phi_{\gamma^{(a)},\rho}(\bfi')$, whose variables are $\Delta(k;\bfi')\Delta_a^{e_a(k)}$; hence $e'_a(k)=e_a(k)$.

  Composing with $h_\chi^{-1}$, which commutes with mutations, $\mu(\Sigma_{\gamma,\chi}(\bfi))$ and $\Sigma_{\gamma,\chi}(\bfi')$ have the same extended cluster.
  Both satisfy \eqref{eq: compatibility} for every $s\in\mcS(\gamma)$ with $\kappa_k=-d_x$ for a chamber $k$ at level $x$, by \cref{prop: chi compatible}, as mutations preserve the $\kappa_k$ and corresponding chambers are at the same level.
  So their matrices agree by \cref{cor: unique matrix}.
\end{proof}

\begin{remark}
  \label{rmk: Sp moves}
  By \cref{lem: E}, a braid move which contains the inversion letters of two arrows $a,b$ of one BD map with $\chi(a)=\sigma$, $\chi(b)=\tau$ reverses their order, and hence changes the interaction matrix when~$a_{i(b)j(a)}\neq0$.
\end{remark}

\subsection{The cluster structure}
\begin{theorem}
  \label{thm: all seeds}
  The seeds $\Sigma_{\gamma,\chi}(\bfi)$, for all double reduced words $\bfi$ and all side functions $\chi$, are mutation equivalent, up to relabeling.
\end{theorem}
\begin{proof}
  For a fixed $\chi$, any two double reduced words are related by moves (\cref{sec: double words}), so the seeds~$\Sigma_{\gamma,\chi}(\bfi)$ are mutation equivalent by \cref{thm: moves chi}.
  Let $\bfi_0$ be a word adapted to $\gamma$ (\cref{lem: adapted existence}).
  Any two side functions are related by changing the sides of the arrows one at a time, so the seeds $\Sigma_{\gamma,\chi}(\bfi_0)$ are mutation equivalent by \cref{thm: tail mutation}(a).
\end{proof}

\begin{definition}
  \label{def: C gamma}
  The cluster structure $\mcC_\gamma$ on $\mcG$ is the one defined by the BD word seeds $\Sigma_{\gamma,\chi}(\bfi)$.
  We write $\oA_\gamma$ for its upper cluster algebra.
\end{definition}

For $\mcG=SL_N$ and $\mcG=Sp_{2n}$ this is the cluster structure $\mcC_\gamma$ of \cite{GSV23} and of \cite{ES}, by \cref{prop: Sp seed} and \cite[Corollary~4.2 and Theorem~8.7]{ES}.

\begin{theorem}
  \label{thm: compatible}
  The cluster structure $\mcC_\gamma$ has the properties (i), (iii) and (iv) of the introduction:
  \begin{enumerate}[(i)]
    \item $\mcC_\gamma$ has $2r-|\Gamma_{\rr}|-|\Gamma_{\cc}|$ frozen variables, and its exchange matrices have full rank. \setcounter{enumi}{2}
    \item The global toric action on $\mcC_\gamma$ is generated by the action of $\mcH_\gamma$.
    \item $\mcC_\gamma$ is compatible with $\{\cdot,\cdot\}_{\gamma,s}$ for every $s\in\mcS(\gamma)$; in every extended cluster its coefficient matrix satisfies \eqref{eq: compatibility} with all $\kappa_k\neq0$.
  \end{enumerate}
\end{theorem}
\begin{proof}
  The frozen variables are counted after \cref{def: model seed}.
  Full rank and (iv) are \cref{prop: chi compatible}, by \cref{sec: cluster conventions}.
  By \cref{prop: toric}, the action of $\mcH_\gamma$ is a global toric action of rank $|\mcI_\fr|$, which is the maximal possible rank; so the columns of its weight matrix span $\ker\tB^T$, which contains the columns of the weight matrix of every global toric action.
\end{proof}

\section{Regularity and completeness}
\label{sec: regular complete}
Throughout this section $\bfi$ is a word adapted to $\gamma$ and $\chi$ a side function.
As in \cite[Section~8.2]{ES}, we obtain Laurent expressions for regular functions, here by transport from the standard structure through~$h_\chi$, and use factoriality to exclude denominators in the upper cluster algebra.

\subsection{The adjacent clusters}
By \cref{def: adapted} and \eqref{eq: exponents of special}, $\Phi_\chi(k;\bfi)=\Delta(k;\bfi)$ for every chamber $k$ different from all the $\bar t_a$, and $\Phi_\chi(\bar t_a;\bfi)=\Delta^\tau_a\Delta^\sigma_a$; so, by \cref{lem: h chi}(a) and \cref{def: model seed},
\begin{equation}
  \label{eq: adapted cluster}
  x_k=\Delta(k;\bfi)\ \text{ for }k\neq\bar t_a,
  \qquad
  x_{\bar t_a}=\mcF_a .
\end{equation}
Moreover $\be_a=\bone_{\bar t_a}$, so by \eqref{eq: Q inverse} the column of an $\bfi$-exchangeable chamber $\ell$ in $\tB_\chi(\bfi)$ differs from $\bb_\ell$ only at the chambers $t_a$, where its entry is $b_{t_a\ell}-b_{\bar t_a\ell}$.
The \newword{neighbor} of an arrow $a$ is the chamber $\bar n_a:=n^{\overline{\chi(a)}}_a$ of \cref{prop: adapted arrow}, on the side not chosen.
The neighbors are pairwise distinct, as they carry the pairwise distinct minors $\nabla^{\overline{\chi(a)}}_a$ (\cref{lem: special minors weights}(b)).
By \cref{prop: adapted arrow}(d), $b_{\bar t_a\ell}$ is non-zero only for $\ell=\bar n_a$, where it is~$\pm1$; so $\Delta(\bar t_a;\bfi)=\Delta^{\overline{\chi(a)}}_a$ occurs, with exponent one, in exactly one of the two monomials of the exchange relation of $\Sigma(\bfi)$ at $\bar n_a$, which we write as
\[
  \Delta(\bar n_a;\bfi)\,\Delta'(\bar n_a)=M_{a,0}+\Delta^{\overline{\chi(a)}}_aM_{a,1},
\]
with $M_{a,0}$, $M_{a,1}$ monomials in the other elements of the extended cluster of $\Sigma(\bfi)$, and $\Delta'(\bar n_a)$ the variable obtained by mutating $\Sigma(\bfi)$ at $\bar n_a$.
The monomials $M_{a,0}$, $M_{a,1}$ involve no $\Delta(\bar t_b;\bfi)$, as $\bar n_a\neq \bar n_b$ for $b\neq a$.

For an $\bfi$-exchangeable chamber $\ell$, $\Delta'(\ell)$ is the variable obtained by mutating $\Sigma(\bfi)$ at $\ell$.

\begin{proposition}
  \label{prop: adjacent}
  Let $x'_\ell$ be the variable obtained by mutating $\Sigma_\chi(\bfi)$ at an exchangeable chamber $\ell$.
  \begin{enumerate}[(a)]
    \item If $\ell$ is $\bfi$-exchangeable and not a neighbor, then $x'_\ell=\Delta'(\ell)$.
    \item If $\ell=\bar n_a$, then $x'_\ell=\Delta_a\Delta'(\bar n_a)-\nabla_aM_{a,1}$.
    \item If $\ell=t_a$, then $x'_\ell=\Delta^{\overline{\chi(a)}}_a$.
  \end{enumerate}
  In particular all the variables of the clusters adjacent to $\bx_\chi(\bfi)$ are regular functions on $\mcG$.
\end{proposition}
\begin{proof}
  (a) The column of $\ell$ is $\bb_\ell$ and it has no entries at the chambers $\bar t_a$, so by \eqref{eq: adapted cluster} the exchange relation is that of $\Sigma(\bfi)$.

  (b) The column of $\bar n_a$ is $\bb_{\bar n_a}-b_{\bar t_a\bar n_a}\bone_{t_a}$ (note $b_{t_a\bar n_a}=0$, since $\bar n_a$ is not the other neighbor of $a$), and~$\Delta(\bar n_a;\bfi)=\nabla^{\overline{\chi(a)}}_a$.
  So the exchange relation of $\Sigma_\chi(\bfi)$ at $\bar n_a$ is obtained from that of $\Sigma(\bfi)$ replacing~$\Delta^{\overline{\chi(a)}}_a$ with $\mcF_a$ and multiplying the other monomial by $\Delta_a$:
  \[
    \nabla^{\overline{\chi(a)}}_a\,x'_{\bar n_a}=\Delta_aM_{a,0}+\mcF_aM_{a,1}=\Delta_a\big(M_{a,0}+\Delta^{\overline{\chi(a)}}_aM_{a,1}\big)-\nabla^\tau_a\nabla^\sigma_aM_{a,1}=\nabla^{\overline{\chi(a)}}_a\big(\Delta_a\Delta'(\bar n_a)-\nabla_aM_{a,1}\big).
  \]

  (c) is \cref{thm: tail mutation}(a).

  To conclude, $\Delta'(\ell)$ is a cluster variable of the standard structure, hence regular \cite[Theorem~B.1]{QY25}; the other functions involved are minors, hence regular.
\end{proof}

\subsection{Completeness}
\begin{lemma}
  \label{lem: Laurent}
  With $\bx:=\bx_\chi(\bfi)$, we have $\bbC[\mcG]\subseteq\mcL(\bx)\cap\bigcap_{\ell\in \mcI_\ex}\mcL(\mu_\ell(\bx))$.
\end{lemma}
\begin{proof}
  We first show that, for every extended cluster $\by$ occurring in the statement, there exist a side function $\chi'$ and an extended cluster $\by_0$ of the standard structure such that
  \begin{equation}
    \label{eq: chart pullback}
    h_{\chi'}^*\mcL(\by)=\mcL(\by_0)\big[(\Delta^{\chi'(a)}_a)^{-1}\mid a\text{ an arrow}\big]
  \end{equation}
  where $\mcL(\by_0)$ refers to the frozen indices of the standard structure.
  We distinguish three cases.
  For~$\by=\bx$, take $\chi'=\chi$ and the extended cluster $\by_0$ of $\Sigma(\bfi)$: by \eqref{eq: adapted cluster} and \cref{lem: h chi}(c), the two sides of \eqref{eq: chart pullback} are generated by the same elements, except that the left one has $\Delta^\tau_a\Delta^\sigma_a$ and $\Delta_a^{\pm1}$, and the right one has~$\Delta^{\overline{\chi(a)}}_a$ and $\Delta_a^{\pm1}$.
  For $\by=\mu_\ell(\bx)$ with $\ell$ an $\bfi$-exchangeable chamber, take $\chi'=\chi$ and the extended cluster~$\by_0$ of~$\mu_\ell(\Sigma(\bfi))$: by \cref{prop: adjacent} and its proof,~$x'_\ell\circ h_\chi$ is $\Delta'(\ell)$ if $\ell$ is not a neighbor, and~$\Delta_a\Delta'(\bar n_a)$ if~$\ell=\bar n_a$, and $\Delta_a$ is a unit in both sides of \eqref{eq: chart pullback}.
  Finally, if $\ell=t_a$, then $\mu_\ell(\bx)$ is the extended cluster~$\bx_{\chi'}(\bfi)$ for the side function $\chi'$ which differs from $\chi$ at $a$ (\cref{thm: tail mutation}(a)), with different labels and the same exchangeable variables; this is the first case for $\chi'$.

  Let $R:=\bbC[\mcG]$.
  By \cref{lem: vector field}(b), $h_{\chi'}^*$ maps $R$ into $R[(\Delta^{\chi'(a)}_a)^{-1}]$, and $R\subseteq\mcL(\by_0)$ by the completeness of the standard structure \cite[Theorem~B.1]{QY25}.
  Hence $h_{\chi'}^*R\subseteq h_{\chi'}^*\mcL(\by)$ by \eqref{eq: chart pullback}, i.e.\ $R\subseteq\mcL(\by)$.
\end{proof}

\begin{lemma}
  \label{lem: coprime}
  The exchangeable elements of the seed $\bx_\chi(\bfi)$ are pairwise non-associate primes of $\bbC[\mcG]$, and~$x'_\ell/x_\ell\notin\bbC[\mcG]$ for every $\ell\in \mcI_\ex$.
\end{lemma}
\begin{proof}
  The matrix $\tB_\chi(\bfi)$ has full rank (\cref{prop: chi compatible}) and it holds $\bx_\chi(\bfi)\subseteq R\subseteq\mcL(\bx)\cap\bigcap_{\ell\in \mcI_\ex}\mcL(\mu_\ell(\bx))$ (\cref{prop: model regular,lem: Laurent}).
  Thus the result follows directly from \cite[Lemma~8.4]{ES} for $R=\bbC[\mcG]$, which is factorial with units $\bbC^*$ (\cref{sec: Lie}).
\end{proof}

\begin{theorem}
  \label{thm: complete}
  \label{thm: regular}
  The cluster structure $\mcC_\gamma$ has the property (ii) of the introduction: $\oA_\gamma=\bbC[\mcG]$; in particular, the cluster structure $\mcC_\gamma$ is regular and complete.
\end{theorem}
\begin{proof}
  Let $\bx:=\bx_\chi(\bfi)$.
  By \cref{lem: Laurent}, $\bbC[\mcG]$ is contained in the upper bound of $\Sigma_\chi(\bfi)$, which equals $\oA_\gamma$ by full rank (\cref{thm: compatible}).
  Conversely, let $f\in\oA_\gamma$, and write $f=f_1/M$ in lowest terms in the factorial ring $R=\bbC[\mcG]$, with $f_1\in R$ and $M$ a product of exchangeable variables of $\bx$, which is possible as $f\in\mcL(\bx)$ and $\bx\subseteq R$.
  Suppose that $x_\ell$ divides $M$.
  As $f\in\mcL(\mu_\ell(\bx))$, $f=f_2/M'$ with $f_2\in R$, by \cref{prop: adjacent}, and $M'$ a monomial in $x'_\ell$ and the exchangeable $x_k$, $k\neq\ell$.
  Then $f_1M'=f_2M$, and since $x_\ell$ divides $M$ but not $f_1$, the prime $x_\ell$ divides $x'_\ell$ or some $x_k$, which \cref{lem: coprime} excludes.
  So $f\in R$, that is $\oA_\gamma=\bbC[\mcG]$.
  This gives completeness.
  For regularity we just observe that every cluster variable lies in $\oA_\gamma$ by the Laurent phenomenon in geometric type \cite[Proposition~11.2]{FZ03}, which gives Laurent polynomials that are polynomial in the frozen variables, hence $\mcC_\gamma$ is regular.
\end{proof}

\section{Compatible Poisson brackets}
\label{sec: uniqueness}
We deduce property (v) from \cite[Theorem~9.1]{ES}, which classifies the Poisson brackets compatible with a cluster structure on an arbitrary simply connected simple group $\mcG$, for an arbitrary BD pair $\gamma$, under three hypotheses on one of its seeds.

For $\xi=(\xi_{\rr},\xi_{\cc})\in\mfh_\gamma$ let $\partial_\xi:=\partial^\rr_{\xi_{\rr}}+\partial^\cc_{\xi_{\cc}}$, the infinitesimal action of $\mcH_\gamma$.
For $\Xi=\sum_u\xi_u\otimes\eta_u\in\bigwedge^2\mfh_\gamma$, let~$\toric_\Xi(f,g):=\sum_u\partial_{\xi_u}f\,\partial_{\eta_u}g$, and write $\Xi=\Xi_{\mathrm{rr}}+\Xi_{\mathrm{rc}}+\Xi_{\mathrm{cc}}$ with $\Xi_{\mathrm{rr}}\in\bigwedge^2\mfh_{\gamma_{\rr}}$, $\Xi_{\mathrm{rc}}\in\mfh_{\gamma_{\rr}}\otimes\mfh_{\gamma_{\cc}}$, and~$\Xi_{\mathrm{cc}}\in\bigwedge^2\mfh_{\gamma_{\cc}}$, where $\mfh_{\gamma_{\rr}}\otimes\mfh_{\gamma_{\cc}}$ is embedded by $\zeta\otimes\zeta'\mapsto(\zeta,0)\wedge(0,\zeta')$.

\begin{lemma}
  \label{lem: connected}
  The principal parts of the exchange matrices of $\mcC_\gamma$ are block-indecomposable.
\end{lemma}
\begin{proof}
  This is \cite[Lemma~3.17]{ES} for the seed $\Sigma_{\gamma,\sigma}(\bfi)$ (\cref{prop: Sp seed}), and block-indecomposability is a mutation invariant (\cref{sec: cluster conventions}).
\end{proof}

\begin{theorem}
  \label{thm: uniqueness}
  Property (v) holds for $\mcC_\gamma$: a Poisson bracket on $\bbC(\mcG)$ is compatible with $\mcC_\gamma$ if and only if it is of the form
  \[
    q\{\cdot,\cdot\}_{\gamma,s}+\toric_\Xi,
    \qquad
    q\in\bbC,\quad s\in\mcS(\gamma),\quad \Xi\in\textstyle\bigwedge^2\mfh_\gamma.
  \]
  If $q\neq0$, then the bracket is equal to $q\{\cdot,\cdot\}_{\gamma,s'}+\toric_{\Xi_{\mathrm{rc}}}$ with $s'=(s_{\rr}-q^{-1}\Xi_{\mathrm{rr}},\,s_{\cc}-q^{-1}\Xi_{\mathrm{cc}})\in\mcS(\gamma)$, where~$\Xi_{\mathrm{rr}}\in\bigwedge^2\mfh_{\gamma_{\rr}}\subseteq\mfh\wedge\mfh$ and similarly for $\Xi_{\mathrm{cc}}$.
  So it is a multiple of a bracket $\{\cdot,\cdot\}_{\gamma,s''}$, $s''\in\mcS(\gamma)$, if and only if~$\Xi_{\mathrm{rc}}=0$.
\end{theorem}
\begin{proof}
  For every $s_0\in\mcS(\gamma)$, the bracket $\{\cdot,\cdot\}_{\gamma,s_0}$ is compatible with $\mcC_\gamma$ and its coefficient matrix in $\Sigma_{\gamma,\chi}(\bfi)$ satisfies \eqref{eq: compatibility} with all $\kappa_\ell\neq 0$ by \cref{thm: compatible}(iv).
  The elements of $\bx_\chi(\bfi)$ are $\mcH_\gamma$-homogeneous with weights spanning $\mfh_\gamma^*$, of dimension $|\mcI_\fr|$, and the action of $\mcH_\gamma$ is a global toric action by \cref{prop: toric}, so every cluster variable of $\mcC_\gamma$ is $\mcH_\gamma$-homogeneous.
  Finally, the principal parts of the exchange matrices are block-indecomposable by \cref{lem: connected}.
  So, the claim is \cite[Theorem~9.1]{ES} for $\mcC_\gamma$ and a seed $\Sigma_{\gamma,\chi}(\bfi)$.
\end{proof}

\begin{remark}
  \label{rmk: v}
  By the proof of \cref{thm: uniqueness}, \cite[Remark~9.3]{ES} applies to $\mcC_\gamma$; in particular, a compatible Poisson--Lie bracket with $q\neq0$ requires $\gamma_{\cc}=\gamma_{\rr}^{-1}$.
  For a simple pair $\gamma$, the pair $(\gamma_{\rr},\gamma_{\rr}^{-1})$ is simple if and only if $\Gamma_{\rr}^*\cap\Gamma_{\rr}=\gamma_{\rr}(\Gamma_{\rr})^*\cap\gamma_{\rr}(\Gamma_{\rr})=\emptyset$, by (D3); for instance $(\{1\to2\},\{2\to1\})$ is simple in type $A_4$.
  When $w_0=-1$, in particular in type $F_4$, no aperiodic pair with $\gamma_{\cc}=\gamma_{\rr}^{-1}\neq0$ exists.
\end{remark}

\section{Type \texorpdfstring{$F_4$}{F4}}
\label{sec: F4 application}
In type $F_4$, $w_0=-1$, so $i^*=i$.
We use the labeling of \cite{Bou02}, for which
\[
  (a_{ij})=\begin{pmatrix}2&-1&0&0\\-1&2&-1&0\\0&-2&2&-1\\0&0&-1&2\end{pmatrix},
\]
so that $\alpha_1,\alpha_2$ are long and $\alpha_3,\alpha_4$ short.

\begin{proposition}
  \label{prop: F4 pairs}
  \begin{enumerate}[(a)]
    \item There are seven BD maps of type $F_4$: $0$, $\{1\to2\}$, $\{2\to1\}$, $\{3\to4\}$, $\{4\to3\}$, $\{1\to2,3\to4\}$, $\{2\to1,4\to3\}$.
    \item A BD pair is aperiodic if and only if on each of the blocks $\{1,2\}$ and $\{3,4\}$ the maps $\gamma_{\rr}$ and $\gamma_{\cc}$ do not have opposite arrows; $35$ of the $49$ BD pairs are aperiodic, and $21$ up to transposition.
    \item Every aperiodic BD pair is simple.
  \end{enumerate}
\end{proposition}
\begin{proof}
  (a) An isometry preserves root lengths, so it preserves the blocks $\{\alpha_1,\alpha_2\}$ and $\{\alpha_3,\alpha_4\}$; by nilpotency it has at most one arrow in each block.
  With one arrow in each block, the isometry condition holds for $\{1\to2,3\to4\}$ and $\{2\to1,4\to3\}$ ($\alpha_1\perp\alpha_3$, $\alpha_2\perp\alpha_4$) and fails for $\{1\to2,4\to3\}$ and~$\{2\to1,3\to4\}$, as $\alpha_1\perp\alpha_4$ but $\Kil{\alpha_2}{\alpha_3}\neq0$.

  (b) Both $\gamma_{\rr}$ and $\gamma_{\cc}$ preserve the blocks and send a root of a block to the other one, so a path of the alternating map starting at $i^\rr$ is periodic exactly when $\gamma_{\cc}(\gamma_{\rr}(i))=i$, i.e.\ when the arrows of $\gamma_{\rr}$ and $\gamma_{\cc}$ on the block of $i$ are opposite; otherwise it stops after at most two steps.
  Encoding a BD map by its arrows on the two blocks, exactly $2\cdot2\cdot2=8$ pairs have opposite arrows on the first block, $8$ on the second, and~$2$ on both; so $14$ pairs are periodic and $35$ aperiodic.
  The $7$ pairs with $\gamma_{\rr}=\gamma_{\cc}$ are fixed by transposition, and the remaining $28$ form $14$ orbits.

  (c) (D1) holds by (a) (the roots of a domain or of an image lie in different blocks), and (D2) because each BD map sends a root of a block to the other root of the same block and has at most one arrow per block.
  If $i\in\Gamma_{\rr}$ and $\gamma_{\rr}(i)\in\Gamma_{\cc}$, then $\gamma_{\cc}(\gamma_{\rr}(i))$ is the other root of the block, i.e.\ $i$, and the pair is periodic by (b); similarly for columns; so (D3) holds.
\end{proof}

\Cref{cor: F4} follows from \cref{thm: main} and \cref{prop: F4 pairs}(c); moreover, for every aperiodic BD pair of type $F_4$, every double reduced word and every side function give a seed of $\mcC_\gamma$, with the mutation rules of \cref{thm: moves chi,thm: tail mutation}.

\begin{example}
  \label{ex: F4 words}
  The words $(1,3,2,4)^6$ and $(2,4,1,3)^6$ are reduced words for $w_0$, the sixth power of a bipartite Coxeter element.
  By \cref{prop: F4 pairs}(a), $\Gamma_{\rr}$ is contained in $\{1,3\}$ or in $\{2,4\}$, and $\gamma_{\rr}(\Gamma_{\rr})$ in the other set; similarly for $\Gamma_{\cc}$.
  Let $\bfj:=(1,3,2,4)^6$ if $\Gamma_{\rr}\subseteq\{2,4\}$ and $\bfj:=(2,4,1,3)^6$ otherwise, and~$\bfj':=(1,3,2,4)^6$ if $\Gamma_{\cc}\subseteq\{1,3\}$ and $\bfj':=(2,4,1,3)^6$ otherwise, exchanging the first two and the last two (commuting) letters if necessary, so that $\bfj$ starts with the elements of $\gamma_{\rr}(\Gamma_{\rr})$ and ends with those of~$\Gamma_{\rr}$, and $\bfj'$ starts with the elements of $\Gamma_{\cc}$ and ends with those of $\gamma_{\cc}(\Gamma_{\cc})$.
  Writing $\bfj=(\bfj_{\rr},\bfj'_{\rr})$ and $\bfj'=(\bfj'_{\cc},\bfj_{\cc})$ with $\bfj_{\rr}$ of length $|\Gamma_{\rr}|$ and $\bfj_{\cc}$ of length $|\Gamma_{\cc}|$, the word $\bfi:=(-\bfj_{\rr},\bfj'_{\cc},-\bfj'_{\rr},\bfj_{\cc})$ is adapted to $\gamma$ (\cref{lem: adapted existence}).
  Since $w_0=-1$, for a row arrow $a:\alpha_i\to\alpha_j$
  \[
    \mcF_a=\Delta_{-\varpi_i,\varpi_i}\Delta_{\varpi_j,-\varpi_j}-\Delta_{-\varpi_i+\alpha_i,\varpi_i}\Delta_{\varpi_j-\alpha_j,-\varpi_j},
  \]
  and for a column arrow the two weights of each minor are exchanged.
  By \eqref{eq: adapted cluster}, the extended cluster $\bx_\chi(\bfi)$ consists of the minors $\Delta(k;\bfi)$, except that $\mcF_a$ replaces the frozen minor $\Delta^{\overline{\chi(a)}}_a$, and by \cref{prop: adapted arrow}(c) the column of each thawed chamber has exactly three non-zero entries.
  For instance, for $\gamma=(\{2\to1\},0)$ one gets $\bfj_{\rr}=(1)$, $\bfj$ equal to $(1,3,2,4)^6$ with its last two letters exchanged, and $\bfj'=(1,3,2,4)^6$.
\end{example}

\bibliographystyle{amsalpha}
\bibliography{references}

\end{document}